\documentclass[12pt, a4paper]{amsart}
\usepackage[utf8]{inputenc}
\usepackage[english]{babel}
\usepackage[usenames,dvipsnames]{color}
\usepackage{mathtools, amsmath, amssymb, enumitem, bbm, mathrsfs, amsthm, bm}	
\usepackage{graphicx}
\usepackage{cite}
\usepackage{tikz-cd}
\usepackage{verbatim}
\usepackage{xcolor}
\usetikzlibrary{arrows,arrows.meta}
\usepackage{wrapfig}
\usepackage[normalem]{ulem}
\usepackage[left=1in, right=1in, bottom=1.5in, top=1.5in]{geometry}
\usepackage{setspace}
\usepackage{aliascnt}
\usepackage[hidelinks]{hyperref}
\usepackage[nameinlink]{cleveref}

\tikzcdset{arrow style=tikz, diagrams={>=stealth'}}
\numberwithin{equation}{section}
\counterwithin{figure}{section}
\graphicspath{ {Images/} }

\newcommand{\op}{\operatorname}

\newcommand{\exampleqed}{\nobreak \ifhmode \par \fi \hfill $\blacksquare$}

\theoremstyle{plain}
\newtheorem{theorem}{Theorem}[section]

\newaliascnt{proposition}{theorem}
\newtheorem{proposition}[proposition]{Proposition}
\aliascntresetthe{proposition}

\newaliascnt{lemma}{theorem}
\newtheorem{lemma}[lemma]{Lemma}
\aliascntresetthe{lemma}

\newaliascnt{corollary}{theorem}
\newtheorem{corollary}[corollary]{Corollary}
\aliascntresetthe{corollary}

\theoremstyle{definition}
\newaliascnt{definition}{theorem}
\newtheorem{definition}[definition]{Definition}
\aliascntresetthe{definition}
\newaliascnt{example}{theorem}

\aliascntresetthe{example}
\newaliascnt{remark}{theorem}
\newtheorem{remark}[remark]{Remark}
\aliascntresetthe{remark}

\crefname{theorem}{theorem}{theorems}
\Crefname{theorem}{Theorem}{Theorems}
\crefname{proposition}{proposition}{propositions}
\Crefname{proposition}{Proposition}{Propositions}
\crefname{lemma}{lemma}{lemmas}
\Crefname{lemma}{Lemma}{Lemmas}
\crefname{corollary}{corollary}{corollaries}
\Crefname{corollary}{Corollary}{Corollaries}
\crefname{definition}{definition}{definitions}
\Crefname{definition}{Definition}{Definitions}
\crefname{example}{example}{examples}
\Crefname{example}{Example}{Examples}
\crefname{remark}{remark}{remarks}
\Crefname{remark}{Remark}{Remarks}

\theoremstyle{plain}\newtheorem*{repeatmaintheorem}{\Cref{thm:main_theorem}}
\newtheorem*{repeatconnectednessproposition}{\Cref{prop:graph_of_multicurve_spines_is_connected}}
\newtheorem*{repeatcorollarytropicalhurwitzspacedescription}{\Cref{cor:tropical_hurwitz_space_description}}

\begin{document}

\title[Boundary stratifications of Hurwitz spaces with arbitrary target genus]{Boundary stratifications of Hurwitz spaces\\with arbitrary target genus}
\author{Darragh Glynn}
\address{Department of Mathematics\\University of Michigan}

\begin{abstract}
Let $\mathcal{H}$ be a Hurwitz space. Abramovich, Corti and Vistoli, building on work of Harris and Mumford, describe a smooth compactification $\overline{\mathcal{H}}$ whose boundary decomposes into locally closed, connected \textit{strata}. We show that the strata are in bijection with combinatorial objects called \textit{$P$-decorated graphs} (up to a suitable equivalence relation) and that containment of closures of strata corresponds to edge contraction of $P$-decorated graphs. This extends previous work of the author on Hurwitz spaces of maps to $\mathbb{P}^1$; to allow for positive genus, we introduce new graph-theoretic objects called \textit{multicurve spines}, which are hybrids of stable graphs and ribbon graphs, and study their embeddings on surfaces. Our description of the strata leads to a natural definition of a tropical Hurwitz space $\overline{\mathcal{H}}^\text{trop}$ which we identify with the skeleton of the Berkovich analytification of $\overline{\mathcal{H}}$. The tropical Hurwitz space that we obtain is a refinement of a version defined by Cavalieri, Markwig and Ranganathan.
\end{abstract}

\maketitle

\section{Introduction}\label{sec:introduction}
\noindent A Hurwitz space $\mathcal{H}$ is a moduli space parametrising holomorphic maps of compact Riemann surfaces with prescribed discrete data; the degree, the genera of the source and target, the number of branch points, and the branch profile above each branch point are fixed.

These moduli spaces date back to Hurwitz, who observed that their geometry is governed by rich combinatorics \cite{hurwitz1891}. They have historically been used to study the moduli space $\mathcal{M}_{g,n}$ of genus-$g$, $n$-marked Riemann surfaces, via the forgetful maps $\mathcal{H} \rightarrow \mathcal{M}_{g,n}$ that take a holomorphic map to its source or target \cite{severi1921, fulton69}. While this connection remains prominent, Hurwitz spaces have become ubiquitous in recent decades; applications range from complex dynamics \cite{koch2013, ramadas2024moduli} to the inverse Galois problem \cite{fried1977fields, fried1991inverse, matzat1991zopfe} to arithmetic statistics \cite{ellenberg2016homological, landesman2025homological}, and the rich enumerative geometry of Hurwitz spaces has been studied via Hurwitz numbers \cite{ekedahl2001hurwitz} and connections to Gromov--Witten theory \cite{okounkov2009gromov}.

For the same reasons that $\mathcal{M}_{g,n}$ is not compact, Hurwitz spaces are not compact: the objects parametrised by $\mathcal{H}$ can degenerate. For maps near the boundary of $\mathcal{H}$, for one, branch points can come arbitrarily close but are not allowed to collide. Harris and Mumford introduced a compactification of $\mathcal{H}$ by \textit{admissible covers}, which are `degenerate' maps between Riemann surfaces with nodal singularities, to show that $\mathcal{M}_g := \mathcal{M}_{g,0}$ is of general type for $g \geq 24$ \cite{harris1982kodaira}. The admissible covers compactification has singularities that are not well-suited to most applications, but its normalisation $\overline{\mathcal{H}}$ is smooth. In 2003, Abramovich, Corti and Vistoli gave a moduli interpretation to $\overline{\mathcal{H}}$ as a space of \textit{balanced twisted covers} \cite{abramovich2003twisted}. The compactification is a smooth complex orbifold (or smooth Deligne--Mumford stack) and its boundary $\overline{\mathcal{H}} \smallsetminus \mathcal{H}$ is normal crossings; this induces a natural decomposition of $\overline{\mathcal{H}}$ into locally closed, connected and irreducible subsets called \textit{strata}. Within a stratum, covers share common combinatorics.

\begin{sloppypar}
The compactification $\overline{\mathcal{H}}$ resembles the Deligne--Mumford compactification $\overline{\mathcal{M}}_{g,n}$, the moduli space of stable nodal Riemann surfaces \cite{deligne1969irreducibility}. In particular, $\overline{\mathcal{M}}_{g,n}$ also has a natural stratification induced by its normal crossings boundary, and the target map extends to the compactifications $\pi_{\text{tgt}}: \overline{\mathcal{H}} \rightarrow \overline{\mathcal{M}}_{g,n}$, taking a stratum of $\overline{\mathcal{H}}$ to a stratum of $\overline{\mathcal{M}}_{g,n}$. The strata of $\overline{\mathcal{M}}_{g,n}$ are well understood: they are in bijection with the set $\op{Stab}_{g,n}$ of \textit{\mbox{genus-$g$}, $n$-marked stable graphs} (\Cref{def:stable_graph}). Informally, a stable graph captures a `combinatorial type' of degeneration of Riemann surfaces in $\mathcal{M}_{g,n}$. One stratum is contained in the closure of another if and only if the stable graph of the first contracts to the stable graph of the second. 
\end{sloppypar}

The strata of $\overline{\mathcal{H}}$ should, similarly, correspond to the different `combinatorial types' of degenerations of maps in $\mathcal{H}$. However, identifying the correct notion of combinatorial type has proved subtle. One natural candidate is the \textit{combinatorial admissible cover}: a point of $\overline{\mathcal{H}}$ includes the data of a map of nodal Riemann surfaces, and a combinatorial admissible cover encodes the stable graphs dual to the source and target and the induced morphism between them, together with certain local degrees \cite{cavalieri2016tropicalizing}. Points in the same stratum of $\overline{\mathcal{H}}$ have a common combinatorial admissible cover. However, these objects turn out to be too coarse: multiple distinct strata of $\overline{\mathcal{H}}$ can share the same combinatorial admissible cover (see \cite[Example 1.3]{glynn2025boundary}).

There are broad applications for a precise description of the stratification of $\overline{\mathcal{H}}$. For one, the stratification determines the \textit{boundary complex} of $\overline{\mathcal{H}}$, from which certain cohomology invariants of $\mathcal{H}$ can be computed \cite{chan2021tropical, brandt2024weight}. Related to this, the \textit{tropicalisation} of $\mathcal{H} \subset \overline{\mathcal{H}}$ is determined by the stratification of $\overline{\mathcal{H}}$ \cite{abramovich2015tropicalization}. We discuss this in \Cref{sec:tropical_hurwitz_space}.

In this paper, we provide a combinatorial type describing the strata of $\overline{\mathcal{H}}$, and containment of closures of strata, exactly. The discrete data determining $\mathcal{H}$ (including degree, genera, etc.) is encoded in a tuple called a \textit{portrait} (\Cref{def:portrait}). For $P$ a portrait, we define combinatorial objects called \textit{$P$-decorated graphs} (\Cref{def:decorated_graphs}) and a combinatorial notion of equivalence on $P$-decorated graphs called \textit{Hurwitz equivalence} (\Cref{def:hurwitz_equivalence_of_P_decorated_graphs}).

A $P$-decorated graph encodes the monodromy and surface topological information necessary to construct an orientation-preserving topological branched cover with portrait $P$, together with a \textit{multicurve} (\Cref{def:multicurve}) on the target surface. In our proof strategy, \Cref{subsec:proof_strategy}, we will discuss how this topological data allows us to recover a stratum of $\overline{\mathcal{H}}$. Two $P$-decorated graphs determine the same stratum if and only if they are Hurwitz equivalent.

\begin{sloppypar}
\begin{theorem}\label{thm:main_theorem}
Let $\mathcal{H}(P)$ be the Hurwitz space with defining portrait $P$, parametrising maps to genus-$g$, $n$-marked Riemann surfaces. There is a bijection
$$\op{Stab}_{g,n}(P) \longleftrightarrow \op{Strata}(\overline{\mathcal{H}}(P)),$$
where $\op{Stab}_{g,n}(P)$ is the set of Hurwitz equivalence classes of $P$-decorated graphs. Furthermore, contraction of $P$-decorated graphs corresponds to containment of closures of strata. 
\end{theorem}
\end{sloppypar}

$P$-decorated graphs and their Hurwitz equivalence classes can be computed explicitly. Thus, \Cref{thm:main_theorem} provides a method for computing the stratification of $\overline{\mathcal{H}}(P)$ explicitly. We now briefly describe these objects, before giving the proof strategy and presenting examples.

\subsection{\texorpdfstring{\boldmath $P$}{P}-decorated graphs}
In the case that $\mathcal{H}(P)$ is a Hurwitz space parametrising maps to $\mathbb{P}^1$, the author has previously introduced a combinatorial type describing the strata of $\overline{\mathcal{H}}(P)$ exactly -- namely, the \textit{$P$-decorated tree}, up to an analogous notion of Hurwitz equivalence \cite{glynn2025boundary}. A $P$-decorated tree is an $n$-marked stable tree, together with a ribbon graph structure and certain monodromy decorations on the half-edges. In this paper, we generalise to Hurwitz spaces parametrising maps with \textit{arbitrary} target genus $g \geq 0$. In light of the genus-zero case, a natural candidate for the general combinatorial type is a genus-$g$, $n$-marked stable graph, together with a ribbon graph structure and similar monodromy decorations on the half-edges. This does not uniquely recover a stratum of $\overline{\mathcal{H}}(P)$, however. The issue, we will see, is that a stable graph does not model enough information about the fundamental group of the target surface.

\begin{figure}[ht]
\centering
\includegraphics[scale=1]{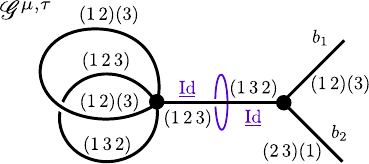}
\caption[$P$-decorated graph example]{A $P$-decorated graph $\mathscr{G}^{\mu, \tau}$, with transition permutations underlined.}
\label{fig:P_decorated_graph_example_intro}
\end{figure}

The solution involves adding \textit{extra} loops to the stable graph before giving it a ribbon graph structure, resulting in an intermediate object called a \textit{multicurve spine} (\Cref{sec:multicurve_spines}). A $P$-decorated graph $\mathscr{G}^{\mu, \tau}$ is a multicurve spine $\mathscr{G}$ together with a decoration of every half-edge $h$ by a monodromy permutation $\mu(h)$ and possibly a \textit{transition permutation} $\tau(h)$ (\Cref{def:transition_permutation}). \Cref{fig:P_decorated_graph_example_intro} shows an example for the Hurwitz space $\mathcal{H}(P)$ parametrising degree-$3$ maps with source genus $2$, target genus $1$ and two branch points, each with branch profile $(2,1)$.

\begin{sloppypar}
\end{sloppypar}

\begin{sloppypar}
In \Cref{subsec:P_decorated_graphs_to_branched_covers}, we show that a $P$-decorated graph encodes a branched cover ${f: X \rightarrow Y}$ realising the portrait $P$. In particular, we will associate to $\mathscr{G}^{\mu, \tau}$ a collection of polygons, and interpret $\mathscr{G}^{\mu, \tau}$ as directions for gluing their sides together to form $X$ and $Y$. 
\end{sloppypar}

\subsection{Proof strategy}\label{subsec:proof_strategy}
\begin{sloppypar}
As set-up, we recall some topological definitions: a \textit{multicurve} $\Delta$ on a genus-$g$, \mbox{$n$-marked} surface $Y$ is a disjoint union of simple closed curves, such that no component of $Y \smallsetminus \Delta$ is a disk with one or zero marked points, or an annulus with zero marked points. The \textit{dual graph} $\op{dual}_{\, Y}(\Delta)$ has one vertex per component of $Y \smallsetminus \Delta$, with a genus weight, one leg per marked point, and one edge per curve of $\Delta$ (\Cref{def:dual_graph_of_multicurve}). Precisely by the defining condition on multicurves, $\op{dual}_{\,Y}(\Delta)$ is a stable graph.

Now, let $\mathcal{H}(P)$ be a Hurwitz space parametrising maps to \mbox{genus-$g$}, $n$-marked Riemann surfaces, with its defining branching data encoded in the portrait $P$. (By definition, all branch points must be marked, though some non-branch points may also be marked.) We approach the proof of \mbox{\Cref{thm:main_theorem}} in three steps.
\end{sloppypar}

\subsubsection*{Step 1: Topological description of the strata of $\overline{\mathcal{H}}(P)$}
For context, we recall that there is a topological description of the strata of $\overline{\mathcal{M}}_{g,n}$: a stratum is determined by a multicurve $\Delta$ on a \mbox{genus-$g$}, $n$-marked surface $Y$, as it induces a dual graph \mbox{$\op{dual}_{\,Y}(\Delta) \in \op{Stab}_{g,n}$}. Two choices $\Delta \subset Y$ and $\Delta' \subset Y'$ determine the same stratum of $\overline{\mathcal{M}}_{g,n}$ if and only if they induce the same dual graph, if and only if they are `topologically equivalent', meaning there exists a homeomorphism $\phi: Y \rightarrow Y'$ (preserving the marked points) so that $\phi(\Delta) = \Delta'$.

\begin{sloppypar}
There is an analogous topological description of the strata of $\overline{\mathcal{H}}(P)$, which follows from work of Hinich and Vaintrob \cite{hinich2010augmented}. A stratum of $\overline{\mathcal{H}}(P)$ is determined by a multicurve $\Delta$ on a genus-$g$, $n$-marked surface $Y$, \textit{plus}\footnote{For extra context, the branched cover $f$ implicitly records which connected component of $\overline{\mathcal{H}}(P)$ contains the stratum; also, by pinching each curve of $\Delta$ and $f^{-1}(\Delta)$ to a node, we see a `degenerate' branched cover associated to the stratum. Observe that the data $f:X \rightarrow Y \supset \Delta$ remembers a distinguished `unpinching' of this degenerate picture. Such unpinching data is necessary to recover a stratum of $\overline{\mathcal{H}}(P)$. This contrasts with the situation for the Harris--Mumford compactification by admissible covers. A boundary stratum of that compactification also comes with a degenerate branched cover, but does \textit{not} remember a distinguished unpinching. As a result, a single stratum may live in the boundary of multiple different connected components of the open Hurwitz space $\mathcal{H}(P)$. Roughly speaking, this is why the admissible covers compactification is not in general smooth, but $\overline{\mathcal{H}}(P)$ is.} an orientation-preserving branched cover $f: X \rightarrow Y$ with portrait $P$ (\Cref{prop:augteich_quotient}). We denote this stratum by $\alpha_f(\Delta)$. Two choices ${f: X \rightarrow Y \supset \Delta}$ and ${f':X' \rightarrow Y' \supset \Delta'}$ determine the same stratum ${\alpha_f(\Delta) = \alpha_{f'}(\Delta')}$ if and only if they are `topologically equivalent', in the sense that there exist homeomorphisms $\widetilde{\phi}: X \rightarrow X'$ and $\phi: Y \rightarrow Y'$ (preserving the marked points) so that $\phi(\Delta) = \Delta'$ and $f' = \phi \circ f \circ \widetilde{\phi}^{-1}$ (\Cref{prop:relating_the_bijections_to_strata_of_H}).
\end{sloppypar}

\subsubsection*{Step 2: $P$-decorated graphs}
\begin{sloppypar}
In light of the topological description of the strata of $\overline{\mathcal{H}}(P)$ just described, we aim to find a combinatorial object that encodes a choice of branched cover $f: X\rightarrow Y$ with portrait $P$, plus a multicurve $\Delta \subset Y$.
\end{sloppypar}

\begin{sloppypar}
A choice of multicurve $\Delta \subset Y$ can be recovered from a stable graph in $\op{Stab}_{g,n}$. A branched cover $f: X \rightarrow Y$ can be recovered from a choice of $2g+n$ \textit{monodromy permutations}, one for each standard generator of the fundamental group $\pi_1(Y \smallsetminus B)$, where $B$ is a subset of $n$ points chosen to be branch points. In order to record all the necessary information in one combinatorial object, we introduce an intermediate graph-theoretic object called a \textit{multicurve spine}. It is a hybrid of a stable graph and a ribbon graph: we first add extra loops to a stable graph (two loops at a vertex for every one unit of genus weight at that vertex), and then choose a cyclic ordering of the half-edges around each vertex, subject to some combinatorial conditions (\Cref{def:multicurve_spine}).

To obtain a $P$-decorated graph, we decorate the half-edges of the multicurve spine with monodromy permutations -- again, subject to some combinatorial conditions (\Cref{def:decorated_graphs}). In \Cref{subsec:P_decorated_graphs_to_branched_covers}, we explain how a $P$-decorated graph determines a multicurve $\Delta \subset Y$ plus a branched cover $f: X \rightarrow Y$ with portrait $P$. 
\end{sloppypar}

\subsubsection*{Step 3: Hurwitz equivalence of $P$-decorated graphs}
\begin{sloppypar}
In general, two different $P$-decorated graphs may determine topologically equivalent data ${f: X \rightarrow Y \supset \Delta}$, and thus determine the same stratum of $\overline{\mathcal{H}}(P)$. For instance, if we transform a $P$-decorated graph by certain simple combinatorial transformations (a \textit{local conjugation} or a \textit{slide move}, \Cref{subsec:Hurwitz_equivalence_of_P_decorated_graphs}), then the resulting $P$-decorated graph determines the same stratum of $\overline{\mathcal{H}}(P)$. 
\end{sloppypar}

We show that a converse holds: if two $P$-decorated graphs determine the same stratum of $\overline{\mathcal{H}}(P)$, then they differ by a sequence of these simple transformations (\Cref{prop:topologically_equivalent_branched_covers_and_multicurves_give_hurwitz_equivalent_P_decorated_graphs}). Thus, the strata of $\overline{\mathcal{H}}(P)$ are in bijection with the set of $P$-decorated graphs, up to sequences of these simple combinatorial transformations -- this is the notion of \textit{Hurwitz equivalence}.

To prove the converse, we require some surface topology involving slide moves and \textit{embeddings} of multicurve spines. This work is carried out in \Cref{sec:graph_of_multicurve_spines_is_connected}. Slide moves resemble \textit{flips} of surface triangulations \cite{hatcher1991triangulations}, and our converse resembles the result that the \textit{flip graph} of a surface is connected (\Cref{rk:embspine_and_flip_graph}). Indeed, our proof follows the same strategy as Disarlo and Parlier's proof of connectedness for flip graphs \cite{disarlo2019geometry}.

\subsection{Example}\label{example:introduction}
Let $\mathcal{H}(P)$ be the Hurwitz space parametrising degree-$3$ holomorphic maps from a genus-$4$ Riemann surface to a genus-$2$ Riemann surface, with no branch points. This is a description in words of a portrait $P$.

\begin{figure}[ht]
\centering
\includegraphics[scale=1]{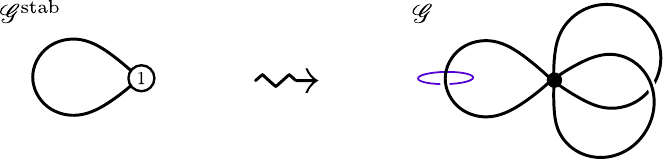}
\caption{A stable graph $\mathscr{G}^{\op{stab}}$ `completed' to a multicurve spine $\mathscr{G}$.}
\label{fig:introduction_stable_graph_to_multicurve_spine}
\end{figure}

Consider the genus-2 stable graph $\mathscr{G}^{\op{stab}}$ in \Cref{fig:introduction_stable_graph_to_multicurve_spine} (left). We may `complete' it to a multicurve spine $\mathscr{G}$, \Cref{fig:introduction_stable_graph_to_multicurve_spine} (right), by attaching a \textit{vertebra} (purple) to the existing edge, adding two loops, and choosing a cyclic ordering of the half-edges around the vertex.

\begin{figure}[ht]
\centering
\includegraphics[scale=1]{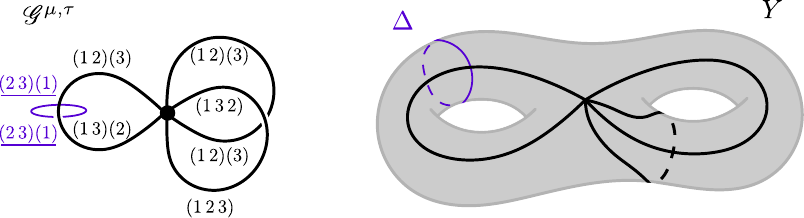}
\caption{The $P$-decorated graph $\mathscr{G}^{\mu, \tau}$ encodes a genus-$2$ surface $Y$ with a distinguished multicurve $\Delta$, together with a branched cover to $Y$.}
\label{fig:P_decorated_graph_example_introduction}
\end{figure}

To obtain a $P$-decorated graph, we decorate each half-edge $h$ of $\mathscr{G}$ with a monodromy permutation $\mu(h)$. The half-edges incident with the vertebra also receive a \textit{transition permutation} $\tau(h)$. The multicurve spine $\mathscr{G}$ encodes a multicurve $\Delta$ on a genus-2 surface $Y$, and the permutations encode a branched cover $f: X \rightarrow Y$ from a genus-4 surface with portrait $P$. Combinatorial conditions on the decorations ensure that the branched cover is well defined and has the correct portrait. By the topological description of the strata presented in \Cref{subsec:proof_strategy}, the $P$-decorated graph determines a stratum $\alpha_f(\Delta)$. A $P$-decorated graph $\mathscr{G}^{\mu, \tau}$ is shown in \Cref{fig:P_decorated_graph_example_introduction}.

\begin{figure}[ht]
\centering
\includegraphics[scale=1]{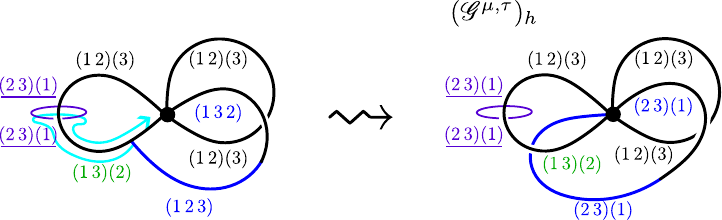}
\caption{`Sliding' the blue half-edge of $\mathscr{G}^{\mu, \tau}$ along the graph -- and updating the permutations in a specified way -- yields a new $P$-decorated graph $(\mathscr{G}^{\mu, \tau})_h$. This transformation is called a \textit{slide move}.}
\label{fig:slide_move_example_introduction}
\end{figure}

\begin{sloppypar}
If we apply a slide move to a \mbox{$P$-decorated} graph (\Cref{def:slide_moves_of_P_decorated_graphs}), then the resulting \mbox{$P$-decorated} graph determines the same stratum of $\overline{\mathcal{H}}(P)$. This transformation is depicted in \Cref{fig:slide_move_example_introduction}. As mentioned, a converse is true: if $\mathscr{G}^{\mu, \tau}$ and $\mathscr{G}'^{\,\mu',\tau'}$ determine the same stratum, then they differ by a sequence of simple combinatorial transformations (meaning slide moves and local conjugations). This motivates the definition of Hurwitz equivalence.
\end{sloppypar}

\subsection{Tropical Hurwitz space}\label{sec:tropical_hurwitz_space_introduction}
The stratification of $\overline{\mathcal{H}}(P)$ determines the structure of its \textit{tropicalisation}. To explain, we first give a brief review of tropicalisation constructions in algebraic geometry.

\begin{sloppypar}
Suppose $X$ is a subvariety of the algebraic torus $(K^*)^n$, for $K$ a valued field. Classical tropical geometry explains how to associate to $X$ a piecewise affine subspace ${\op{trop}(X) \subset \mathbb{R}^n}$ -- the \textit{tropicalisation} of $X$ -- using the coordinate-wise valuation map. The tropicalisation is a `combinatorial shadow' of $X$ that reflects its geometry \cite{maclagan2015}.
\end{sloppypar}

\begin{sloppypar}
There are several related constructions associating a real polyhedral space to an algebro-geometric object that we may also interpret as tropicalisations, as outlined by Abramovich, Caporaso and Payne \cite[Section 1.3]{abramovich2015tropicalization}. In increasing generality: a toric variety $X$ yields an embedded cone complex $\Sigma(X)$ called its \textit{fan}, a toroidal embedding of schemes $U \subset X$ without self-intersections yields a cone complex $\Sigma(X)$ \cite{kempf2006toroidal}, and a toroidal embedding of schemes $U \subset X$ with self-intersections yields a generalised\footnote{\textit{Generalised} means we may take quotients of cones by automorphisms.} cone complex $\Sigma(X)$ \cite{thuillier2007geometrie}.
\end{sloppypar}

The last case generalises straightforwardly to the case of a toroidal embedding $\mathcal{U} \subset \mathcal{X}$ of Deligne--Mumford stacks, also yielding a generalised cone complex $\Sigma(\mathcal{X})$ \cite{abramovich2015tropicalization}. It is natural to consider the associated extended\footnote{\textit{Extended} means cone coordinates are allowed to equal $\infty$.} generalised cone complex $\overline{\Sigma}(\mathcal{X})$, called the \textit{skeleton} of $\mathcal{X}$, which lives naturally inside the \textit{Berkovich analytification} of the coarse space of $\mathcal{X}$ as the image of a canonical retraction map. The skeleton $\overline{\Sigma}(\mathcal{X})$ decomposes into generalised extended cones according to the natural stratification of $\mathcal{X}$ \cite[Proposition 6.2.6]{abramovich2015tropicalization}. For instance, the inclusion $\mathcal{M}_{g,n} \subset \overline{\mathcal{M}}_{g,n}$ is a toroidal embedding of Deligne--Mumford stacks, and the decomposition result yields a description of $\overline{\Sigma}(\overline{\mathcal{M}}_{g,n})$ in terms of genus-$g$, $n$-marked stable graphs \cite[Theorem 1.2.1]{abramovich2015tropicalization}.

The inclusion $\mathcal{H}(P) \subset \overline{\mathcal{H}}(P)$ is also a toroidal embedding of Deligne--Mumford stacks. Combining \Cref{thm:main_theorem} with the decomposition result for the skeleton and analysis carried out by Cavalieri, Markwig and Ranganathan for the case of $\overline{\mathcal{H}}(P)$ \cite[Section 4]{cavalieri2016tropicalizing}, we provide a description of the skeleton $\overline{\Sigma}(\overline{\mathcal{H}}(P))$ in terms of $P$-decorated graphs. In particular, we define a generalised extended cone complex $\overline{\mathcal{H}}(P)^{\op{trop}}$ whose points are metrisations of the vertebra edges (the edges corresponding to nodes on the target surface) of a $P$-decorated graph, up to Hurwitz equivalence, and we identify $\overline{\mathcal{H}}(P)^{\op{trop}}$ with the skeleton.

\begin{corollary}\label{cor:tropical_hurwitz_space_description}
Let $\mathcal{H}(P)$ be the Hurwitz space with defining portrait $P$. Then 
$$\overline{\mathcal{H}}(P)^{\op{trop}} \cong \overline{\Sigma}(\overline{\mathcal{H}}(P))$$
as generalised extended cone complexes with integral structure.
\end{corollary}

When $\mathcal{H}(P)$ parametrises maps to $\mathbb{P}^1$, the boundary $\overline{\mathcal{H}}(P) \smallsetminus \mathcal{H}(P)$ is actually \textit{simple} normal crossings, and as a result the skeleton is an extended cone complex rather than a \textit{generalised} extended cone complex. In that case, $\overline{\mathcal{H}}(P)^{\op{trop}}$ was originally constructed and identified with the skeleton in \cite{glynn2025boundary}.

\begin{sloppypar}
Cavalieri, Markwig and Ranganathan compare $\overline{\Sigma}(\overline{\mathcal{H}}(P))$ with the moduli space of \textit{tropical admissible covers}. This is a generalised extended cone complex, which we denote by $\overline{\mathcal{H}}(P)^{\op{trop}}_{\op{CMR}}$, whose cones are in bijection with combinatorial admissible covers. They obtain a surjection ${\overline{\Sigma}(\overline{\mathcal{H}}(P)) \rightarrow \overline{\mathcal{H}}(P)^{\op{trop}}_{\op{CMR}}}$, which we describe explicitly in terms of \mbox{$P$-decorated} graphs in \Cref{sec:tropical_hurwitz_space}. 
\end{sloppypar}

\subsection{Previous work}
Cavalieri, Markwig and Ranganathan \cite{cavalieri2016tropicalizing} also study \textit{tropical Hurwitz numbers}, and recover the equality between Hurwitz numbers (which are weighted counts of holomorphic maps with fixed portrait and branch locus) and tropical Hurwitz numbers \cite{cavalieri2010tropical, bertrand2011tropical}.

In \Cref{sec:multicurve_spines}, we introduce ribbon graph-theoretic objects called \textit{multicurve spines}, and in \Cref{sec:graph_of_multicurve_spines_is_connected}, we study their embeddings on surfaces. There is a rich history of ribbon graphs in the study of the moduli spaces $\mathcal{M}_{g,n}$ (including cell decompositions \cite{penner1987decorated}, the Euler characteristic \cite{harer1986euler} and intersection theory \cite{kontsevich1992intersection}) and Hurwitz spaces (including Hurwitz numbers and dessins d'enfants \cite{lando2003graphs}).

\Cref{thm:main_theorem} describes the \textit{boundary complex} of $\overline{\mathcal{H}}(P)$. Several recent papers have studied the boundary complex of the moduli space of \textit{admissible $G$-covers}, for $G$ an abelian group, which is closely connected to the study of Hurwitz spaces \cite{brandt2024weight, len2024abelian}. In these cases, because $G$ is an abelian group, the topological subtleties that we must engage with (via multicurve spines and slide moves) do not appear.

\subsection{Organisation} 
\begin{description}[leftmargin=1.5em]
\item[\S \ref{sec:background}] Background on marked surfaces, Teichm\"uller space, moduli space, multicurves, stable graphs, tropical moduli space, branched covers, monodromy and ribbon graphs.

\item[\S \ref{sec:hurwitz_spaces}] Hurwitz spaces and their compactifications, and the topological description of the strata.

\item[\S \ref{sec:multicurve_spines}] Definition of multicurve spines, spine surfaces and slide moves.

\item[\S \ref{sec:graph_of_multicurve_spines_is_connected}] Topological proof explaining when one embedded multicurve spine can be transformed to another by slide moves.

\item[\S \ref{sec:decorated_graphs}] Definition of $P$-decorated graphs, the associated branched covers and Hurwitz equivalence.

\item[\S \ref{sec:proof_of_main_theorem}] Definition of the bijection $\op{Stab}_{g,n}(P) \rightarrow \op{Strata}(\overline{\mathcal{H}}(P))$ and proof of \Cref{thm:main_theorem}.

\item[\S \ref{sec:tropical_hurwitz_space}] Construction of the tropical Hurwitz space and connection to tropical geometry. 
\end{description}

\subsection{Conventions}
We work over $\mathbb{C}$ and study compactified Hurwitz spaces as complex orbifolds, rather than as smooth Deligne--Mumford stacks, in order to apply the results of Hinich and Vaintrob \cite{hinich2010augmented}.

In keeping with tropical geometry terminology, we allow graphs in this paper to have unpaired half-edges called \textit{legs}.

We use a non-standard convention and write concatenation of paths from right-to-left, to match function composition.

We assume throughout that surfaces are orientated, and that branched covers of surfaces are orientation-preserving.

\subsection{Acknowledgements}
I am deeply grateful to my PhD supervisor, Rohini Ramadas, for suggesting this project and for valuable feedback and guidance throughout. I would also like to thank Saul Schleimer and Robert Tang for helpful conversations about surface topology and flip graphs, and my thesis examiners, Navid Nabijou and John Smillie, for their careful reading and helpful comments. The author was supported by the Warwick Mathematics Institute Centre for Doctoral Training, and gratefully acknowledges funding from the University of Warwick.

\newpage
\section{Background}\label{sec:background}
\noindent The basic topological objects of this paper are \textit{marked surfaces}. After recalling the definition, we discuss two important spaces associated to a marked surface: its \textit{Teichm\"uller space} and its \textit{moduli space}.

We also recall how to enlarge these two spaces to the \textit{augmented Teichm\"uller space} and the \textit{Deligne--Mumford compactification}. These spaces come with natural stratifications indexed by \textit{multicurves} and \textit{stable graphs}, respectively; we recall the definitions of these objects. We then discuss the \textit{moduli space of tropical curves}, which is a real polyhedral space built from stable graphs, and its relation to the \textit{skeleton} of the Deligne--Mumford compactification.

Next, we discuss \textit{branched covers} to marked surfaces and their \textit{monodromy}. We conclude with a discussion of \textit{ribbon graphs}, which serve as our basic tools for constructing marked surfaces.

\subsection{Marked surfaces}
\begin{sloppypar}
\begin{definition}\label{def:marked_surface}
Let $B$ be a finite set. A \textit{$B$-marked surface} is a pair ${(Y,\,\iota: B \hookrightarrow Y)}$, where $Y$ is a surface. Homeomorphisms of $B$-marked surfaces are required to preserve the marking pointwise. 
\end{definition}
\end{sloppypar}

In an abuse of notation, we often write $(Y,B)$ for the pair, viewing $B$ as a subset of $Y$. We will only work with $B$-marked surfaces $(Y,B)$ for which $Y$ is compact, connected and oriented, and $Y \smallsetminus B$ is \textit{hyperbolic} (meaning $2 - 2g - |B| < 0$, where $g$ is the genus of $Y$). Also, we assume that all homeomorphisms of marked surfaces are orientation-preserving.

\subsection{Teichm\"uller space and moduli space}\label{subsec:teichmuller_space_and_moduli_space}
\begin{sloppypar}
Associated to a marked surface $(Y,B)$ is its \textit{Teichm\"uller space} -- which parametrises complex structures on $(Y,B)$, up to isotopy -- and its \textit{moduli space} -- which parametrises the marked Riemann surfaces homeomorphic to $(Y,B)$.
\end{sloppypar}

\subsubsection{Teichm\"uller space}\label{subsubsec:Teichmuller_space}
\begin{sloppypar}
For our purposes, a \textit{complex structure}\footnote{This definition is equivalent to the usual atlas-of-charts definition of complex structures.} on a surface $Y$ is a homeomorphism ${\varphi: Y \xrightarrow{\cong} \mathcal{Y}}$ to a Riemann surface $\mathcal{Y}$, up to postcomposition with isomorphisms. The \textit{Teichm\"uller space} $\mathcal{T}_{(Y,B)}$ associated to a $B$-marked surface $(Y,B)$ is the collection of complex structures on $Y$ up to isotopy $\op{rel. } B$. As a set,
$$\mathcal{T}_{(Y,B)} = \{ \varphi: Y \xlongrightarrow{\cong} \mathcal{Y}\} \big/ \sim, $$
where $\varphi:Y \rightarrow \mathcal{Y} \,\sim\, \varphi': Y \rightarrow \mathcal{Y}'$ if and only if there exists an isomorphism $\mu: \mathcal{Y} \rightarrow \mathcal{Y}'$ such that $\varphi'$ is isotopic to $\mu \circ \varphi$ rel. $B$. The Teichm\"uller space $\mathcal{T}_{(Y,B)}$ is a simply connected complex manifold of dimension $3g+|B|-3$ \cite{farb2012primer}.
\end{sloppypar}

\subsubsection{Moduli space}\label{subsubsec:moduli_space}
\begin{sloppypar} 
The \textit{moduli space} $\mathcal{M}_{(Y,B)}$ is closely related. It is the collection of injections ${\iota: B \hookrightarrow \mathcal{Y}}$ to a Riemann surface homeomorphic to $Y$, up to postcomposition with isomorphisms. We call these injections \textit{markings}. As a set,
$$\mathcal{M}_{(Y,B)} = \left\{\iota: B \hookrightarrow \mathcal{Y}\mid  \mathcal{Y} \cong Y \right\} / \sim,$$
where ${\iota: B \hookrightarrow \mathcal{Y} \,\sim\, \iota': B \hookrightarrow \mathcal{Y}'}$ if and only if there exists an isomorphism ${\mu: \mathcal{Y} \rightarrow \mathcal{Y}'}$ such that ${\iota' = \mu \circ \iota}$. The moduli space is a quasiprojective variety of dimension $3g + |B|-3$, and is smooth when considered as a Deligne--Mumford stack. For $g=0$, $\mathcal{M}_{0,B}$ is in fact a complex manifold. 
\end{sloppypar}

There is a straightforward map from $\mathcal{T}_{(Y,B)}$ to $\mathcal{M}_{(Y,B)}$ given by restricting complex structures to the set $B$:
\begin{align*}
\pi: \mathcal{T}_{(Y,B)} &\longrightarrow \mathcal{M}_{(Y,B)}\\
\left[\varphi\right] &\longmapsto \left[\varphi|_B\right].
\end{align*}
This is an orbifold covering map and realises Teichm\"uller space as the orbifold universal cover of moduli space.

\begin{sloppypar}
The group of deck transformations of $\pi$ can be identified with the \textit{pure mapping class group} $\op{PMod}_{(Y,B)}$. This is the group of self-homeomorphisms of $Y$ that fix $B$ pointwise, up to isotopy $\op{rel. } B$: 
$$\op{PMod}_{(Y,B)} = \left\{\phi: Y \xlongrightarrow{\cong} Y \mid \phi(b) = b \text{ for all } b \in B\right\} / \sim$$
where ${\phi \sim \phi'}$ if and only if $\phi'$ is isotopic to $\phi$ rel. $B$. The pure mapping class group acts on Teichm\"uller space by precomposition: if ${\left[\varphi: Y \rightarrow \mathcal{Y} \right]} \in \mathcal{T}_{(Y,B)}$ and ${{\left[\phi:Y \rightarrow Y\right]} \in \op{PMod}_{(Y,B)}}$, then $\left[\phi\right] \cdot \left[\varphi\right] := \left[\varphi \circ \phi^{-1} \right].$ 
\end{sloppypar}

\subsection{Multicurves and stable graphs}\label{subsec:multicurves_and_stable_graphs}
We will soon enlarge $\mathcal{T}_{(Y,B)}$ and $\mathcal{M}_{(Y,B)}$ by adding in degenerate complex structures and degenerate markings, respectively. The resulting spaces come with natural stratifications indexed by \textit{multicurves} and \textit{stable graphs}, which we now define.

\subsubsection{Multicurves}
\begin{sloppypar} 
\begin{definition}\label{def:multicurve}
A \textit{multicurve} on a $B$-marked surface $(Y,B)$ is a union $\Delta$ of pairwise disjoint simple closed curves in $Y \smallsetminus B$ so that no connected component of $Y \smallsetminus \Delta$ is homeomorphic to a disk with one or zero marked points, or an annulus with zero marked points. Two multicurves $\Delta$ and $\Delta'$ are \textit{isotopic} if there is a bijection $\Delta \rightarrow \Delta'$ that takes each curve in $\Delta$ to an isotopic curve in $\Delta'$, with isotopy taken rel. $B$. We write $\op{Mult}_{(Y,B)}$ for the set of multicurves on $(Y,B)$ up to isotopy.
\end{definition}
\end{sloppypar}

We often suppress whether we are talking about a multicurve or its isotopy class, writing for instance $\Delta \subset \Delta'$ if there is an injection $\Delta \hookrightarrow \Delta'$ taking each curve in $\Delta$ to an isotopic curve in $\Delta'$.

\subsubsection{Stable graphs}
We allow graphs to have unpaired half-edges called \textit{legs}, using tropical geometry terminology. It will be convenient to mark some subset of legs, and to allow weights on the vertices.

\begin{sloppypar}
\begin{definition}
A \textit{$B$-marked graph} is a graph together with an injection from $B$ to the set of legs. A \textit{vertex-weighted} graph comes with an assignment of a non-negative integer \textit{genus weight} to each vertex; the \textit{genus} of a vertex-weighted graph is the sum of the vertex weights plus the topological genus of the graph. An \textit{isomorphism} of vertex-weighted \mbox{$B$-marked} graphs must preserve the marking and genus weights. 
\end{definition}
\end{sloppypar}

In diagrams, unlabelled vertices have genus weight equal to zero. Otherwise, vertices are labelled with their genus weight. In this paper, we will focus mostly on connected vertex-weighted $B$-marked graphs satisfying the following stability condition.

\begin{definition}\label{def:stable_graph}
A vertex-weighted $B$-marked graph is \textit{stable} if all vertices of weight zero have valence at least three. We write $\op{Stab}_{g,B}$ for the set of isomorphism classes of connected vertex-weighted $B$-marked stable graphs of genus $g$ with exactly $|B|$ legs.
\end{definition}

The graphs in $\op{Stab}_{g,B}$ are precisely the ones arising as \textit{dual graphs} of multicurves on a genus-$g$, $B$-marked surface $(Y,B)$.

\begin{definition}\label{def:dual_graph_of_multicurve}
Let $(Y,B)$ be a $B$-marked surface of genus $g$. Define
\begin{align*}
\op{dual}_{(Y,B)}: \op{Mult}_{(Y,B)} &\longrightarrow \op{Stab}_{g,B}\\
\Delta &\longmapsto \op{dual}_{(Y,B)}(\Delta),
\end{align*}
where $\op{dual}_{(Y,B)}(\Delta)$ is the vertex-weighted $B$-marked \textit{dual graph} of $\Delta$: a connected component $C$ of $Y \smallsetminus \Delta$ determines a vertex $v_C$ (weighted according to the genus of $C$, after capping off its boundary components with disks); a marked point $b$ in $C$ determines a leg marked $b$ at $v_C$; and a curve of $\Delta$ incident with components $C$ and $C'$ (possibly equal) determines an edge incident with $v_C$ and $v_{C'}$.
\end{definition}

\begin{figure}[ht]
\centering
\includegraphics[scale=1]{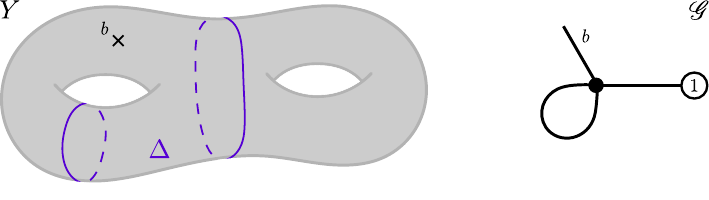}
\caption[Multicurve and dual stable graph]{A multicurve $\Delta$ on a marked surface $(Y,\{b\})$ and its dual stable graph \mbox{$\mathscr{G} = \op{dual}_{(Y,B)}(\Delta)$} in $\op{Stab}_{2, \{b\}}$.}
\label{fig:multicurve_and_dual_stable_graph}
\end{figure}

The dual graph is stable precisely by the defining condition on multicurves. An example is shown in \Cref{fig:multicurve_and_dual_stable_graph}.

Forgetting a curve of $\Delta$ corresponds to contracting an edge of its dual graph. That is, for $\delta \in \Delta$,
$$\op{dual}_{(Y,B)}(\Delta \smallsetminus \delta) = \op{dual}_{(Y,B)}(\Delta) / e_{\delta},$$
where $e_\delta$ is the edge determined by $\delta$ and the right-hand side is contraction (and contracting a loop edge adds one to the genus weight at that vertex).

Given a non-stable genus-$g$, $B$-marked graph $\mathscr{G}$, there exists a canonical stable \mbox{genus-$g$}, $B$-marked graph called its \textit{stabilisation}.

\begin{definition}\label{def:stabilisation_of_graph}
Let $\mathscr{G}$ be a $B$-marked graph. Its \textit{stabilisation} is the stable $B$-marked graph $\overline{\mathscr{G}}$ obtained by contracting every weight-zero valence-one vertex into its neighbouring vertex, and absorbing every weight-zero valence-two vertex into an edge or leg.
\end{definition}

\begin{figure}[ht]
\centering
\includegraphics[scale=1]{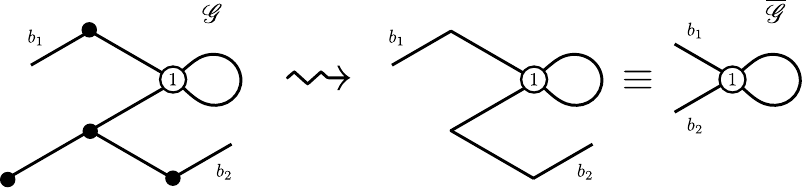}
\caption[Stabilisation of a marked graph]{The non-stable \mbox{genus-$2$} $B$-marked graph $\mathscr{G}$ stabilises to $\overline{\mathscr{G}}$.}
\label{fig:stabilisation}
\end{figure}

An example is shown in \Cref{fig:stabilisation}.

\subsection{\texorpdfstring{\sloppy Augmented Teichm\"uller space and the Deligne--Mumford compactification}{Augmented Teichm\"uller space and the Deligne--Mumford compactification}}
We may enlarge Teichm\"uller space and moduli space by allowing certain natural degenerations -- in particular, \textit{nodal} Riemann surfaces. This results in Bers' \textit{augmented Teichm\"uller space} and the \textit{Deligne--Mumford compactification} of moduli space, respectively.

Recall that a nodal Riemann surface is a complex analytic space $\mathcal{Y}$ with a subset $\op{nodes}(\mathcal{Y})$ of \textit{nodes} for which $\mathcal{Y} \smallsetminus \op{nodes}(\mathcal{Y})$ is a (non-nodal) Riemann surface and every node has a neighbourhood isomorphic to a neighbourhood of the origin in the space defined by $xy=0$ in $\mathbb{C}^2$.

\subsubsection{Augmented Teichm\"uller space}\label{subsubsec:augmented_teichmuller_space}
\begin{sloppypar}
A \textit{nodal complex structure} on $Y$ is a continuous `pinching' map $\varphi: Y \rightarrow \mathcal{Y}$ to a compact connected nodal Riemann surface, where the preimage of $\op{nodes}(\mathcal{Y})$ is a multicurve $\Delta$ in $(Y,B)$, and the restriction of $\varphi$ to $Y \smallsetminus \Delta$ is a homeomorphism onto $\mathcal{Y} \smallsetminus \op{nodes}(\mathcal{Y})$. The \textit{augmented Teichm\"uller space} associated to a marked surface $(Y,B)$ is the collection of nodal complex structures up to isotopy $\op{rel. } B$. As a set,
$$\overline{\mathcal{T}}_{(Y,B)} = \left\{\varphi: Y \rightarrow \mathcal{Y} \text{ a nodal complex structure} \right\} \big/ \sim$$
where ${\varphi: Y \rightarrow \mathcal{Y}} \,\sim\, {\varphi': Y \rightarrow \mathcal{Y}'}$ if and only if there exists an isomorphism ${\mu: \mathcal{Y} \rightarrow \mathcal{Y}'}$ such that $\varphi'$ and $\mu \circ \varphi$ are isotopic rel. $B$. The augmented Teichm\"uller space is not a manifold, and is not compact or even locally compact \cite{bers1974spaces}.
\end{sloppypar}

\begin{sloppypar}
$\overline{\mathcal{T}}_{(Y,B)}$ decomposes into locally closed, connected strata that are indexed by $\op{Mult}_{(Y,B)}$: the point ${\left[\varphi:Y \rightarrow \mathcal{Y}\right]}$ is in the stratum indexed by $\Delta$ if $\varphi$ collapses precisely a multicurve isotopic to $\Delta$. Containment of strata is given by reverse containment of multicurves: the stratum indexed by $\Delta$ is contained in the closure of the stratum indexed by $\Delta'$ if and only if $\Delta' \subset \Delta$. Observe that the stratum indexed by $\Delta = \emptyset$ is the non-augmented Teichm\"uller space $\mathcal{T}_{(Y,B)}$. 
\end{sloppypar}

\subsubsection{The Deligne--Mumford compactification}\label{subsubsec:deligne_mumford_compactification}
\begin{sloppypar}
A \textit{nodal marking} is an injection ${\iota: B \hookrightarrow \mathcal{Y}}$ to a compact connected nodal Riemann surface such that $\iota(B)$ does not intersect $\op{nodes}(\mathcal{Y})$. Similar to \Cref{def:dual_graph_of_multicurve}, the nodal marking also induces a vertex-weighted $B$-marked \textit{dual graph}: an irreducible component $C$ of $\mathcal{Y}$ determines a vertex $v_C$ (weighted by the genus of $C$), a marked point $b \in C$ determines a leg at $v_C$, and a node connecting $C$ and $C'$ determines an edge connecting $v_C$ and $v_{C'}$.

The \textit{Deligne--Mumford compactification} $\overline{\mathcal{M}}_{(Y,B)}$ is the collection of nodal markings with dual graph in $\op{Stab}_{g,B}$, where $g$ is the genus of $Y$, up to isomorphism. As a set,
$$\overline{\mathcal{M}}_{(Y,B)} = \left\{ \iota: B \hookrightarrow \mathcal{Y} \text{ a nodal marking with dual graph in  } \op{Stab}_{g,B} \right\} \big/ \sim$$
where ${\iota: B \hookrightarrow \mathcal{Y}} \,\sim\, {\iota': B \hookrightarrow \mathcal{Y}'}$ if and only if there exists an isomorphism ${\mu: \mathcal{Y} \rightarrow \mathcal{Y}'}$ such that ${\iota' = \mu \circ \iota}$. The compactification is a projective variety \cite{deligne1969irreducibility}, and is smooth when considered as a Deligne--Mumford stack. 
\end{sloppypar}

\begin{sloppypar}
$\overline{\mathcal{M}}_{(Y,B)}$ decomposes into locally closed, irreducible strata that are indexed by $\op{Stab}_{g,B}$: the point ${[\iota: B \hookrightarrow \mathcal{Y}]}$ is in the stratum indexed by $\mathscr{G}$ if its dual graph is isomorphic to $\mathscr{G}$. Containment of strata is given by edge contraction of stable graphs: the stratum indexed by $\mathscr{G}$ is contained in the closure of the stratum indexed by $\mathscr{G}'$ if and only if $\mathscr{G}$ contracts to $\mathscr{G}'$. Observe that the stratum indexed by the one-vertex, zero-edge graph is the non-compactified moduli space $\mathcal{M}_{(Y,B)}$. 
\end{sloppypar}

\begin{sloppypar}
The action of $\op{PMod}_{(Y,B)}$ on $\mathcal{T}_{(Y,B)}$ extends straightforwardly to $\overline{\mathcal{T}}_{(Y,B)}$. In particular, \mbox{$[\phi] \in \op{PMod}_{(Y,B)}$} takes the stratum indexed by $\Delta$ to the stratum indexed by $\phi(\Delta)$. The quotient (when given the correct complex analytic structure) is $\overline{\mathcal{M}}_{(Y,B)}$, and the strata of $\overline{\mathcal{M}}_{(Y,B)}$ are thus in bijection with $\op{PMod}_{(Y,B)}$-orbits of multicurves \cite{hubbard2014analytic}.

\begin{proposition}\label{prop:Mgnbar_as_augteich_quotient}
There is an isomorphism $\overline{\mathcal{T}}_{(Y,B)} / \op{PMod}_{(Y,B)} \cong \overline{\mathcal{M}}_{(Y,B)}$ of complex analytic spaces. It identifies the $\op{PMod}_{(Y,B)}$-orbit of the multicurve $\Delta$ with the stratum $\op{dual}_{(Y,B)}(\Delta)$ of $\overline{\mathcal{M}}_{(Y,B)}$. Furthermore, containment of closures of strata descends from the reverse containment of multicurves. 
\end{proposition}
\end{sloppypar}

We will prove \Cref{thm:main_theorem} in analogy with this proposition. Given a Hurwitz space $\mathcal{H}$, every connected component of the compactification $\overline{\mathcal{H}}$ is a quotient of $\overline{\mathcal{T}}_{(Y,B)}$ by a \textit{subgroup} $\op{LMod}_f \leq \op{PMod}_{(Y,B)}$ (\Cref{prop:augteich_quotient}). This identifies the strata of the connected component with $\op{LMod}_f$-orbits of multicurves. Essentially, we will show that the $\op{LMod}_f$-orbits of multicurves are indexed by Hurwitz equivalence classes of $P$-decorated graphs, just as the $\op{PMod}_{(Y,B)}$-orbits of multicurves are indexed by stable graphs.

\subsection{Tropicalising moduli space}\label{subsec:tropicalising_moduli_space}
The \textit{moduli space of tropical curves} is a real polyhedral space that shares many similarities with the Deligne--Mumford compactification (including stratification, dimension and certain homology invariants). These similarities are developed into a functorial correspondence by Abramovich, Caporaso and Payne, who identify the moduli space of tropical curves with the \textit{skeleton} of the Deligne--Mumford compactification \cite{abramovich2015tropicalization}. We now give an outline of their work. Later, in  \Cref{sec:tropical_hurwitz_space}, we will analogously construct a tropical Hurwitz space and identify it with the skeleton of the compactification. Set $\mathcal{M}_{g,n}:= \mathcal{M}_{(Y,B)}$, where $Y$ is any genus-$g$ surface and $|B|=n$, and $\op{Stab}_{g,n}:= \op{Stab}_{g,B}$.

\subsubsection{The moduli space of tropical curves}\label{subsec:moduli_space_of_tropical_curves}
\begin{sloppypar}
The moduli space of tropical curves parametrises \textit{metrisations} of stable graphs. 
\end{sloppypar}

\begin{definition}
\begin{sloppypar}
A \textit{metrisation} of a stable graph $\mathscr{G} \in \op{Stab}_{g,n}$ is an assignment of a length ${\ell(e) \in \mathbb{R}_{\geq 0} \cup \{\infty\}}$ to each edge $e$. A \textit{tropical curve} is a stable graph together with a metrisation. An \textit{isomorphism} of tropical curves is an isomorphism of stable graphs that preserves the metrisation. 
\end{sloppypar}
\end{definition}

The collection of metrisations of a stable graph $\mathscr{G}$ forms an extended cone
$$\overline{\sigma}_{\mathscr{G}} := (\mathbb{R}_{\geq 0} \cup \{\infty\})^{\op{E}(\mathscr{G})},$$
where $\op{E}(\mathscr{G})$ is the set of edges of $\mathscr{G}$. \textit{Extended} means cone coordinates can take the value $\infty$. The cone inherits an \textit{integral structure} from the lattice of integers. We refer to \cite[Section 2]{abramovich2015tropicalization} for standard cone complex definitions. In the rest of the section, \textit{cone} means \textit{extended cone with integral structure}, and cone morphisms must respect integral structures.

An isomorphism of stable graphs induces an isomorphism of the corresponding cones. Also, a contraction of stable graphs induces an inclusion of cones (in the reverse direction) by setting lengths of contracted edges to zero. The moduli space of tropical curves $\overline{\mathcal{M}}_{g,n}^{\op{trop}}$ is obtained by gluing all such cones along all such morphisms. Formally, it is the colimit of a diagram of cones and cone morphisms.

\begin{definition}
The \textit{moduli space of tropical curves} is the colimit
$$\overline{\mathcal{M}}_{g,n}^{\op{trop}} := \underset{\longrightarrow}{\lim}\,\, \overline{\sigma}_{\mathscr{G}},$$
where $\mathscr{G}$ ranges over all genus-$g$, $n$-marked stable graphs and the cone morphisms are induced by isomorphisms and contractions of stable graphs. 
\end{definition}

$\overline{\mathcal{M}}_{g,n}^{\op{trop}}$ is not in general an extended cone complex, meaning a gluing of cones along strict \textit{inclusions} of faces. This is because an automorphism of a stable graph $\mathscr{G}$ induces a gluing of the cone $\overline{\sigma}_{\mathscr{G}}$ to itself. Instead, the colimit is a gluing of \textit{quotients} of cones -- in other words, it is a \textit{generalised} extended cone complex. The next proposition describes this gluing precisely \cite[Section 4.3]{abramovich2015tropicalization}.

\begin{proposition}
The moduli space of tropical curves decomposes as a union
$$\overline{\mathcal{M}}_{g,n}^{\op{trop}} = \bigsqcup_{\mathscr{G} \in \op{Stab}_{g,n}} \overline{\sigma}^\circ_{\mathscr{G}} / \op{Aut}(\mathscr{G}),$$
where $\overline{\sigma}^\circ_{\mathscr{G}}$ is the relative interior of the cone and containment of faces is given by contraction. 
\end{proposition}

\subsubsection{The skeleton of \texorpdfstring{$\overline{\mathcal{M}}_{g,n}$}{moduli space}}\label{subsec:skeleton_of_Mgnbar}
\begin{sloppypar}
Considering $\mathcal{M}_{g,n}$ and $\overline{\mathcal{M}}_{g,n}$ as stacks for a moment, the inclusion ${\mathcal{M}_{g,n} \subset \overline{\mathcal{M}}_{g,n}}$ is a \textit{toroidal embedding of Deligne--Mumford stacks} \cite{abramovich2015tropicalization}. The inclusion induces a retraction map $p_{\overline{\mathcal{M}}_{g,n}}: \overline{\mathcal{M}}_{g,n}^{\op{an}} \rightarrow \overline{\mathcal{M}}_{g,n}^{\op{an}}$ on the \textit{Berkovich analytification} $\overline{\mathcal{M}}_{g,n}^{\op{an}}$ associated to $\overline{\mathcal{M}}_{g,n}$, whose points parametrise families of objects in $\overline{\mathcal{M}}_{g,n}$ over valued field extensions of $\mathbb{C}$ (up to taking further extensions).
\end{sloppypar}

The image of the retraction, denoted by $\overline{\Sigma}(\overline{\mathcal{M}}_{g,n})$, is called the \textit{skeleton} and has the structure of a generalised extended cone complex. Abramovich, Caporaso and Payne interpret the skeleton as the \textit{tropicalisation} of $\mathcal{M}_{g,n} \subset \overline{\mathcal{M}}_{g,n}$, and they develop tools for studying the skeleton in terms of the stratification of $\overline{\mathcal{M}}_{g,n}$. In particular, \cite[Proposition 6.2.6]{abramovich2015tropicalization} provides a decomposition of the skeleton:
$$\overline{\Sigma}(\overline{\mathcal{M}}_{g,n}) = \bigsqcup_{W \in \op{Strata}(\overline{\mathcal{M}}_{g,n})} \overline{\sigma}_W^\circ / H_W,$$
where $\overline{\sigma}_W$ is a cone associated to the stratum $W$ (and $\overline{\sigma}_W^\circ$ is its relative interior), and $H_W$ is the \textit{stratum monodromy group} associated to $W$.

The cone $\overline{\sigma}_W$ and the group $H_W$ have the following interpretation. Let $W$ be the stratum determined by the stable graph $\mathscr{G}$, and let $w$ be a point of $W$. Suppose $w$ is represented by a nodal marking to a nodal Riemann surface $\mathcal{Y}$, and label the nodes $y_1, \ldots, y_s$. Let $W_1, \ldots, W_s$ be the loci in a neighbourhood of $w$ where the $i$th node persists. $W_i$ is a branch of a boundary divisor. The cone $\overline{\sigma}_W$ is identified with the $s$-dimensional cone $\prod_{i=1}^s (\mathbb{R}_{\geq 0} \cup \{\infty\})$. Because the nodes of $\mathcal{Y}$ are in bijection with the edges of $\mathscr{G}$, there is an identification $\overline{\sigma}_W \equiv \overline{\sigma}_{\mathscr{G}}$.

Some $W_i$ may belong to the same divisor, and walking a loop in $W$ based at $w$ may permute the labelling of the $W_i$. This induces an action of $\pi_1^{\op{et}}(W,w)$ on $\overline{\sigma}_W$. The \textit{stratum monodromy group} $H_W$ is the image of the action in $\op{Aut}(\overline{\sigma}_W)$. By \cite[Proposition 7.2.1]{abramovich2015tropicalization}, the group $H_W$ is the full image of $\op{Aut}(\mathscr{G})$ in $\op{Aut}(\overline{\sigma}_{\mathscr{G}})$. Thus,
$$\overline{\Sigma}(\overline{\mathcal{M}}_{g,n}) \cong \bigsqcup_{\mathscr{G} \in \op{Stab}_{g,n}} \overline{\sigma}_{\mathscr{G}}^\circ / \op{Aut}(\mathscr{G}) \,\,=\,\, \overline{\mathcal{M}}_{g,n}^{\op{trop}}$$
as generalised extended cone complexes with integral structure.

The tools developed by Abramovich, Caporaso and Payne apply more generally: given a toroidal embedding $\mathcal{U} \subset \mathcal{X}$ of Deligne--Mumford stacks, they  provide a decomposition of the skeleton $\overline{\Sigma}(\mathcal{X})$ in terms of the stratification of $\mathcal{X}$. The inclusion $\mathcal{H} \subset \overline{\mathcal{H}}$ of a Hurwitz space in its compactification is a toroidal embedding of Deligne--Mumford stacks, and in \Cref{sec:tropical_hurwitz_space} we will define a tropical Hurwitz space $\overline{\mathcal{H}}^{\op{trop}}$ and use the results of \cite{abramovich2015tropicalization} to identify it as $\overline{\Sigma}(\overline{\mathcal{H}})$.

\subsection{Branched covers}
\begin{sloppypar}
A branched cover of compact surfaces is a continuous map ${f: X \rightarrow Y}$ for which there exists a finite subset $B \subset Y$ such that $f^{-1}(B)$ is finite and the restriction ${f: X \smallsetminus f^{-1}(B) \rightarrow Y \smallsetminus B}$ is an orientation-preserving covering map of finite degree. The \textit{degree} $\op{deg}(f)$ of $f$ is the degree of the cover.
\end{sloppypar}

At every point $x \in X$, there exists an open neighbourhood $U$ and local complex coordinates $\psi: U \rightarrow \mathbb{D}$, $\varphi: f(U) \rightarrow \mathbb{D}$ taking $x$, $f(x)$ to $0$, respectively, such that $\varphi \circ f \circ \psi^{-1}(z) = z^k$, for some $k \in \mathbb{Z}_{>0}$. That is, the map $f$ looks locally like $z \mapsto z^k$. The integer $k$ is uniquely determined by $x$, and is called the \textit{ramification} (or \textit{local degree}) of $f$ at $x$, denoted by $\op{ram}_f(x)$. If $k > 1$, then $x$ is called a \textit{ramification point}.

At every point $y \in Y$, the multiset $\op{br}_f(y) := (\op{ram}_f(x))_{x \in f^{-1}(y)}$ of ramifications at preimages of $y$ is a partition of the degree $\op{deg}(f)$. It is called the \textit{branch profile} of $f$ at $y$. If $\op{br}_f(y) \neq (1, \ldots, 1)$, meaning $f^{-1}(y)$ contains a ramification point, then $y$ is called a \textit{branch point} of $f$.

It will be convenient for us to work with branched covers between \textit{marked} surfaces.

\begin{sloppypar}
\begin{definition}
An \textit{$(A,B)$-marked branched cover} ${f: (X,A) \rightarrow (Y,B)}$ is a branched cover ${f: X \rightarrow Y}$ from an $A$-marked surface $(X,A)$ to a $B$-marked surface $(Y,B)$ for which $B$ contains all the branch points of $f$ and $A \subset f^{-1}(B)$.
\end{definition} 
\end{sloppypar}

We often say `branched cover' to mean `$(A,B)$-marked branched cover'. We will sometimes consider $(A,B)$-marked branched covers up to the notion of \textit{topological equivalence}. This equivalence will be essential later for understanding the connected components of a Hurwitz space.

\begin{definition}\label{def:topological_equivalence_of_branched_covers}
\begin{sloppypar}
Two $(A,B)$-marked branched covers ${f: (X,A) \rightarrow (Y,B)}$ and ${f': (X',A) \rightarrow (Y', B)}$ are \textit{topologically equivalent} if there exist homeomorphisms ${\phi: (Y,B) \rightarrow (Y',B)}$ and ${\widetilde{\phi}: (X,A) \rightarrow (X',A)}$ (preserving the markings pointwise) so that the following diagram commutes.
\begin{equation*}
\begin{tikzcd}
(X,A) \arrow[d,"f"] \arrow[r,"\widetilde{\phi}"] & (X',A) \arrow[d,"f'"]\\
(Y,B) \arrow[r, "\phi"] & (Y',B)
\end{tikzcd}
\end{equation*}
In that case, we say $f, f'$ are topologically equivalent \textit{via $\phi, \widetilde{\phi}$}. 
\end{sloppypar}
\end{definition}

\begin{sloppypar}
Note that topologically equivalent branched covers have the same ramifications (${\op{ram}_f(a)=\op{ram}_{f'}(a)}$, for all $a \in A$) and the same branch profiles ($\op{br}_f(b)=\op{br}_{f'}(b)$, for all $b \in B$). If $f$ is topologically equivalent to itself via homeomorphisms $\phi$, $\widetilde{\phi}$, then we call the homeomorphism $\phi$ \textit{liftable}. 
\end{sloppypar}

\begin{definition}\label{def:liftable_homeomorphisms}
\begin{sloppypar}
A homeomorphism $\phi: (Y,B) \rightarrow (Y,B)$ fixing $B$ pointwise is \textit{liftable} under the branched cover $f: (X, A) \rightarrow (Y,B)$ if there exists a homeomorphism ${\widetilde{\phi}: (X,A) \rightarrow (X,A)}$ fixing $A$ pointwise such that $\phi \circ f = f \circ \widetilde{\phi}$.
\end{sloppypar} 
\end{definition}

The next proposition follows from the isotopy lifting property of the covering map $f: X \smallsetminus f^{-1}(B) \rightarrow Y \smallsetminus B$.

\begin{proposition}
Suppose $\phi$ is liftable under the branched cover $f:(X,A) \rightarrow (Y,B)$. If $\phi$ is isotopic rel. $B$ to $\phi'$, then $\phi'$ is also liftable under $f$. 
\end{proposition}

By the previous proposition, the set of homeomorphisms that are liftable under $f$ descends to a subgroup $\op{LMod}_f \leq \op{PMod}_{(Y,B)}$ -- the \textit{liftable mapping class group} of $f$.

\subsection{Monodromy} 
\begin{sloppypar}
We now explain the concept of \textit{monodromy}, which gives us a meaningful way of extracting the combinatorics of a branched cover. For this section, fix an $(A,B)$-marked branched cover ${f: (X,A) \rightarrow (Y,B)}$ of degree $d$, and let $v \in Y \smallsetminus B$ be a point with preimage labelled ${f^{-1}(v) = \{v_1, \ldots, v_d\}}$.
\end{sloppypar}

Note that, as a covering map, the restriction $f:X \smallsetminus f^{-1}(B) \rightarrow Y \smallsetminus B$ has the path-lifting property: for any $1 \leq i \leq d$, a loop based at $v$ lifts to a well-defined path beginning at $v_i$.

\begin{definition}\label{def:monodromy_permutation}
Let $\alpha$ be a loop in $Y \smallsetminus B$ based at $v$. Suppose, for each $1 \leq i \leq d$, the lift of $\alpha$ to $v_i$ ends at $v_{\sigma(i)}$. The function $\sigma$ is a permutation in $S_d$, called the \textit{monodromy permutation} of $\alpha$. 
\end{definition}

With the given choice of basepoint $v$ and labelling of $f^{-1}(v) = \{v_1, \ldots, v_d\}$, the monodromy permutation of $\alpha$ depends only on its homotopy class. Thus, we obtain a homomorphism
$$\Sigma: \pi_1(Y \smallsetminus B,\, v) \longrightarrow S_d$$
called the \textit{monodromy representation} of $f$. Its image $\op{Mon}_f \leq S_d$ is called the \textit{monodromy group} of $f$; this subgroup depends on the choice of basepoint $v$ and the labelling of its preimage, but different choices result in a conjugate subgroup.

More generally, a path between two points with labelled preimages induces a permutation, which we call its \textit{transition permutation.}

\begin{definition}\label{def:transition_permutation}
\begin{sloppypar}
Let $w \in Y \smallsetminus B$ be a point and choose a labelling of its preimage ${f^{-1}(w) = \{w_1, \ldots, w_d\}}$. Let $\beta$ be a path in $Y \smallsetminus B$ from $v$ to $w$. Suppose, for each $1 \leq i \leq d$, the lift of $\beta$ to $v_i$ ends at $w_{\tau(i)}$. Then $\tau$ is a permutation in $S_d$, called the \textit{transition permutation} of $\beta$. 
\end{sloppypar}
\end{definition}

\subsubsection{Properties of monodromy permutations}
We will use the following facts connecting properties of $f:(X,A) \rightarrow (Y,B)$ with its monodromy representation \cite[Section 7]{cavalieri2016}.

\begin{proposition}\label{prop:source_connected_iff_monodromy_group_transitive}
The source surface $X$ is connected if and only if the monodromy group $\op{Mon}_f$ acts transitively on $\{1, \ldots, d\}$.
\end{proposition}

\begin{figure}[ht]
\centering
\includegraphics[scale=1]{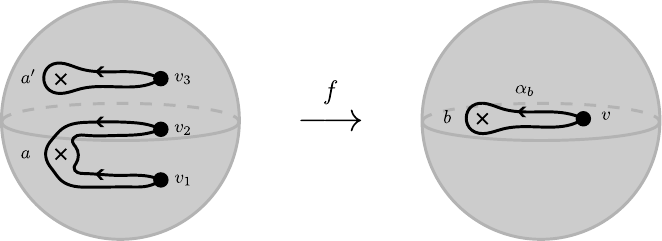}
\caption[Monodromy of a keyhole loop]{The keyhole loop $\alpha_b$ induces the monodromy permutation $(1\,2)(3)$. The cycles \mbox{$\op{cyc}_{\alpha_b}(a) = (1\,2)$} and \mbox{$\op{cyc}_{\alpha_b}(a') = (3)$} have length $\op{ram}_f(a)=2$ and $\op{ram}_f(a')=1$, respectively.}
\label{fig:monodromy_explainer}
\end{figure}

The branching behaviour of $f$ (meaning $\op{ram}_f$ and $\op{br}_f$) is encoded in its monodromy permutations. In particular, $\op{br}_f(b)$ is encoded in the monodromy permutation of a \textit{keyhole loop} about $b$. This is a simple loop that bounds on its left a disk containing $b$ and no other marked points. \Cref{fig:monodromy_explainer} shows an example, and gives an idea of the proof of the following proposition.

\begin{proposition}\label{prop:keyhole_loop_monodromy}
Let $\alpha_b$ be a keyhole loop about $b \in B$, based at $v$. Then
\begin{enumerate}[label={(\arabic*)}]
\item there is a canonical bijection 
$$\op{cyc}_{\alpha_b}: f^{-1}(b) \longrightarrow \op{Cycles}(\Sigma(\alpha_b))$$
between $f^{-1}(b)$ and the disjoint cycles of the monodromy permutation, and
\item under the bijection, $\op{cyc}_{\alpha_b}(a)$ is a cycle of length $\op{ram}_f(a)$.  
\end{enumerate}
In particular, the cycle type of $\Sigma(\alpha_b)$ is $\op{br}_f(b)$. 
\end{proposition}

\subsection{Ribbon graphs}\label{subsec:ribbon_graphs}
There are several definitions of \textit{ribbon graphs} (or \textit{fat graphs}, or \textit{combinatorial maps}, or \textit{rotation systems}) in the literature. Some authors define a ribbon graph to be a graph together with a choice of cyclic ordering of the half-edges around each vertex, with isomorphisms required to preserve the cyclic ordering.

\begin{sloppypar}
Formally, we use the following related definition \cite[Definition 1.3.23]{lando2003graphs}. It models the data of a graph with such an ordering by keeping track of its set of half-edges $H$, the involution $i:H \rightarrow H$ describing how half-edges pair off to form edges, and a permutation ${j: H \rightarrow H}$ describing the cyclic ordering of the half-edges (the half-edge one step anticlockwise from $h$ at its vertex is $j(h)$). 
\end{sloppypar}

\begin{definition}
A \textit{ribbon graph} is a pair $\mathscr{G} =  (i:H \rightarrow H,\, j:H \rightarrow H)$ where $H$ is a finite set (the \textit{half-edges}), $i$ is an involution with no fixed points, and $j$ is a permutation.

An \textit{edge} of $\mathscr{G}$ is a 2-cycle of $i$. A \textit{vertex} is a cycle of $j$. A \textit{face}\footnote{This terminology is motivated by \Cref{def:standard_construction_of_ribbon_surface}.} is a cycle of $(j \circ i)$. An \textit{isomorphism} of ribbon graphs $(i,j :H \rightarrow H) \rightarrow (i', j': H' \rightarrow H')$ is a bijection ${\alpha: H \rightarrow H'}$ such that $\alpha \circ i = i' \circ \alpha$ and $\alpha \circ j = j' \circ \alpha$.
\end{definition}

\begin{figure}[ht]
\centering
\includegraphics[scale=1]{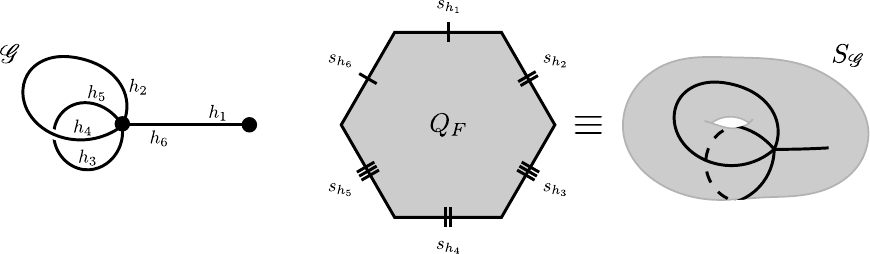}
\caption[Ribbon graph and induced ribbon surface]{The ribbon graph $\mathscr{G} = (i,j: H \rightarrow H)$ has half-edges ${H=\{h_1, \ldots, h_6\}}$ and permutations ${i=(h_1\, h_6)(h_2\,h_4)(h_5 \, h_3)}$ and ${j=(h_1)(h_2 \, h_5 \, h_4 \, h_3 \, h_6)}$. It has one face, as \mbox{$(j\circ i) = (h_1\, h_2 \, h_3 \, h_4 \, h_5 \, h_6)$}.}
\label{fig:standard_ribbon_graph_and_surface}
\end{figure}

\begin{remark}\label{rk:reading_ribbon_graph_structure}
We often represent a ribbon graph by drawing its topological realisation immersed in the plane, respecting the cyclic ordering, as in \Cref{fig:standard_ribbon_graph_and_surface} (left). The permutations $i$ and $j$ are easy to read from such a representation. It is also easy to read off $(j \circ i)$: start walking along the graph, always keeping it on your left; the \textit{outgoing} half-edges hit, in order, form a cycle of $(j \circ i)$. The ribbon graph $\mathscr{G}$ in \Cref{fig:standard_ribbon_graph_and_surface} for instance has one face, $(j \circ i) = (h_1\, h_2\, h_3\, h_4\, h_5\, h_6)$.
\end{remark}

Crucially, a ribbon graph $\mathscr{G}$ determines a closed oriented surface $S_{\mathscr{G}}$ called its \textit{ribbon surface} \cite[Construction 1.3.20]{lando2003graphs}. We repeat the construction here.

\begin{definition}\label{def:standard_construction_of_ribbon_surface}
Let $\mathscr{G} = (i, j: H \rightarrow H)$ be a ribbon graph. Its \textit{ribbon surface} $S_{\mathscr{G}}$ is constructed as follows. 
\begin{enumerate}[label={(\arabic*)}]
\item For each face $F = (h_1 \, \ldots \, h_k)$ of $\mathscr{G}$, let $Q_F$ be a closed regular oriented $k$-gon with unit side lengths\footnote{We use regular unit polygons in this construction and in related constructions for convenience -- the metric plays no role.}, and sides labelled $s_{h_1}, s_{h_2}, \ldots, s_{h_k}$ going clockwise. 

\item Subdivide $s_h$ into two equal-length intervals, $s_{h,\op{out}}$, $s_{h, \op{in}}$ going clockwise.

\item For each half-edge $h \in H$, glue $s_{h, \op{out}} \sim s_{i(h), \op{in}}$ by an orientation-reversing isometry.
\end{enumerate}
\end{definition}

\newpage
\section{Hurwitz spaces}\label{sec:hurwitz_spaces}
\noindent We now introduce Hurwitz spaces and their compactifications by \textit{balanced twisted covers} \cite{abramovich2003twisted}. The compactifications decompose naturally into strata, and we give a topological description of the strata by exploiting a connection to Teichm\"uller space.

\subsection{Portraits}
The discrete data determining a Hurwitz space is encoded in a \textit{portrait}, defined as follows (modifying notation from \cite{ramadas2017}).

\begin{definition}\label{def:portrait}
\begin{sloppypar}
A \textit{portrait} \mbox{$P=(g, h, d, F:A \rightarrow B, \op{ram}, \op{br})$} is a tuple containing the following data: 
\begin{itemize}
\item $g$ is a non-negative integer (the \textit{target genus})
\item $h$ is a non-negative integer (the \textit{source genus})
\item $d$ is a positive integer (the \textit{degree})
\item $A$ is a finite set (the \textit{source marks})
\item $B$ is a finite set (the \textit{target marks})
\item $F: A \rightarrow B$ is a function (the \textit{map} on the source marks)
\item $\op{ram}: A \rightarrow \mathbb{Z}_{> 0}$ is a function ($a \in A$ has \textit{ramification}, or \textit{local degree}, $\op{ram}(a)$)
\item $\op{br}: B \rightarrow \Pi(d)$ is a function to the partitions of $d$ ($b \in B$ has \textit{branch profile} $\op{br}(b)$)
\end{itemize}
satisfying $2-2g-|B|<0$ and the following two conditions:
\begin{enumerate}[label=(\arabic*)]
\item $2h - 2 = d(2g - 2) + \sum_{b \in B}(d - \op{len}(\op{br}(b)))$ (the \textit{Riemann--Hurwitz formula})
\item for each $b\in B$, $(\op{ram}(a))_{a \in F^{-1}(b)}$ is a sub-multiset of $\op{br}(b)$
\end{enumerate}
\end{sloppypar}
\end{definition}

\begin{sloppypar}
An $(A,B)$-marked branched cover $f: (X,A) \rightarrow (Y,B)$ induces a portrait $P(f)$ with target genus $g = \op{genus}(Y)$, source genus $h=\op{genus}(X)$, degree $d=\op{deg}(f)$, map ${F=f|_A:A \rightarrow B}$, ramifications $\op{ram}=\op{ram}_f$, and branch profiles $\op{br} = \op{br}_f$. Topologically equivalent branched covers induce the same portrait.
\end{sloppypar}

\begin{remark}
In the literature, the set of source marks is often implicitly taken to be $A=\emptyset$ or the entire preimage $f^{-1}(B)$. Observe that in the definition above, we allow an \textit{arbitrary} subset of $f^{-1}(B)$ to be marked by the set of source marks $A$. Including this flexibility in the definition is useful for dynamical applications, for instance, where one might consider the case $A=B$.
\end{remark}

\subsection{Hurwitz spaces}
A Hurwitz space parametrises the holomorphic maps with a given portrait $P$. The following definitions make this precise.

\begin{sloppypar}
\begin{definition}
An \textit{$(A,B)$-marked holomorphic map} is an $(A,B)$-marked branched cover ${F: (\mathcal{X},A) \rightarrow (\mathcal{Y}, B)}$ where $\mathcal{X}$ and $\mathcal{Y}$ are Riemann surfaces and $F$ is holomorphic. An \textit{isomorphism} of $(A,B)$-marked holomorphic maps from ${F: (\mathcal{X},A) \rightarrow (\mathcal{Y}, B)}$ to ${F': (\mathcal{X}',A) \rightarrow (\mathcal{Y}', B)}$ is a pair of isomorphisms ${\nu: \mathcal{Y} \rightarrow \mathcal{Y}'}$ and ${\widetilde{\nu}: \mathcal{X} \rightarrow \mathcal{X}'}$ (preserving the marks pointwise) so that ${\nu \circ F = F' \circ \widetilde{\nu}}$. 
\end{definition}
\end{sloppypar}

\begin{sloppypar}
As an $(A,B)$-marked branched cover, $F: (\mathcal{X},A) \rightarrow (\mathcal{Y}, B)$ induces a portrait $P(F)$. Isomorphic $(A,B)$-marked holomorphic maps $F$ and $F'$ are in particular topologically equivalent (via $\nu$, $\widetilde{\nu}$), and thus induce the same portrait. The \textit{Hurwitz space} $\mathcal{H}(P)$ parametrises isomorphism classes of $(A,B)$-marked holomorphic maps with portrait $P$.  
\end{sloppypar}

\begin{definition}
Let $P$ be a portrait. The \textit{Hurwitz space} $\mathcal{H}(P)$ is the moduli space of marked holomorphic maps with portrait $P$, up to isomorphism. As a set,
$$\mathcal{H}(P) = \{F: (\mathcal{X},A) \rightarrow (\mathcal{Y}, B) \mid P(F) = P\}\big/ \sim.$$
\end{definition}

$\mathcal{H}(P)$ has the structure of a complex orbifold of dimension $3g + |B| - 3$, if it is non-empty\footnote{The problem of classifying the portraits $P$ for which $\mathcal{H}(P)$ is empty is known as the \textit{Hurwitz existence problem}, and has been open in some form since 1891 \cite{hurwitz1891}; for any fixed portrait $P$, it can be determined whether $\mathcal{H}(P)$ is empty by a finite monodromy computation, but, outside of certain special families of portraits \cite{edmonds1984, pakovich2009}, no general `simple' classification is known.}, where $g$ is the target genus of $P$ and $B$ is the set of target marks. It comes with a \textit{target map} $\pi_{\op{tgt}}: \mathcal{H}(P) \longrightarrow \mathcal{M}_{(Y,B)}$ and (if $2-2h-|A|<0$) a \textit{source map} $\pi_{\op{src}}: \mathcal{H}(P) \longrightarrow \mathcal{M}_{(X,A)}$, which respectively remember just the target and source (with $(Y,B)$ a genus-$g$, $B$-marked surface and $(X,A)$ a genus-$h$, $A$-marked surface).

\subsection{Hurwitz space and Teichm\"uller space}\label{subsec:hurwitz_space_and_teichmuller_space}
Just as there is an orbifold covering map from Teichm\"uller space to moduli space, there are orbifold covering maps from Teichm\"uller space to each connected component of a given Hurwitz space $\mathcal{H}(P)$.

\begin{sloppypar}
To set up the definition of these covering maps, recall the Riemann Existence Theorem: given a branched cover $f:X \rightarrow Y$ and a complex structure $\varphi:Y \rightarrow \mathcal{Y}$ on the target, there exists a unique complex structure $\widetilde{\varphi}:X \rightarrow \mathcal{X}$ on the source, up to isomorphism, for which the induced map of Riemann surfaces $\varphi \circ f \circ \widetilde{\varphi}^{-1}: \mathcal{X} \rightarrow \mathcal{Y}$ is holomorphic \cite[Theorem 6.2.2]{cavalieri2016}. 
\end{sloppypar}

\begin{definition}\label{def:pi_f}
Let $f: (X,A) \rightarrow (Y,B)$ be an $(A,B)$-marked branched cover with portrait $P$. Define the map
\begin{align*}
\pi_f: \mathcal{T}_{(Y,B)} &\longrightarrow \mathcal{H}(P)\\
[\varphi: Y \rightarrow \mathcal{Y}] &\longmapsto [F:(\mathcal{X}, A) \rightarrow (\mathcal{Y}, B)]
\end{align*}
where $F:\mathcal{X}\rightarrow \mathcal{Y}$ is a holomorphic map induced by the Riemann Existence Theorem. Set $\mathcal{H}_f := \pi_f(\mathcal{T}_{(Y,B)})$ to be the image. 
\end{definition}

The map is well defined and holomorphic \cite{koch2013}. The next proposition asserts that $\mathcal{H}_f$ is a connected component.

\begin{proposition}
Let $f$ be an $(A,B)$-marked branched cover with portrait $P$. Then $\mathcal{H}_f$ is a connected component of $\mathcal{H}(P)$, and contains all $(A,B)$-marked holomorphic maps topologically equivalent to $f$.
\end{proposition}

\begin{proof}
\begin{sloppypar}
$\pi_f$ is holomorphic and $\mathcal{T}_{(Y,B)}$ is connected, so $\mathcal{H}_f$ is connected. If $F$ is an \mbox{$(A,B)$-marked} holomorphic map topologically equivalent to $f$ via $\phi$, $\widetilde{\phi}$, then ${\pi_f([\phi]) = [F]}$ by definition. 
\qedhere
\end{sloppypar}
\end{proof}

\begin{sloppypar}
It follows that the connected components of $\mathcal{H}(P)$ are in bijection with topological equivalence classes of marked branched covers with portrait $P$. That is, ${[F:(\mathcal{X},A) \rightarrow (\mathcal{Y},B)]}$ and ${[F': (\mathcal{X}',A) \rightarrow (\mathcal{Y}', B)]}$ are in the same connected component of $\mathcal{H}(P)$ if and only if they are topologically equivalent \cite[Corollary 2.7]{koch2013}.
\end{sloppypar}

\begin{proposition}\label{prop:deck_group_of_pi_f_is_LMod}
Let $f:(X,A) \rightarrow (Y,B)$ be a branched cover. Then the deck group of $\pi_f$ is $\op{LMod}_f$, and thus $\mathcal{H}_f\cong \mathcal{T}_{(Y,B)}/\op{LMod}_f$.
\end{proposition}

\begin{proof}
\begin{sloppypar}
\cite[Theorem 2.6]{koch2013} proves this for the case $X=Y=S^2$, and the proof adapts straightforwardly to the case of general $X$ and $Y$. First, suppose $$\pi_f([\varphi: (Y,B) \rightarrow (\mathcal{Y},B)]) = \pi_f([\varphi': (Y,B) \rightarrow (\mathcal{Y}',B)]).$$ Consider the diagram below, where the dashed lines are induced by the Riemann Existence Theorem. By assumption, there exist $\nu: (\mathcal{Y},B) \rightarrow (\mathcal{Y}',B)$, $\widetilde{\nu}: (\mathcal{X},A) \rightarrow (\mathcal{X}',A)$ with $\nu \circ F = F' \circ \widetilde{\nu}$. Then $\phi^{-1}:=\varphi^{-1} \circ \nu^{-1} \circ \varphi'$ lifts to $\widetilde{\phi}^{-1} = \widetilde{\varphi}^{-1} \circ \widetilde{\nu}^{-1} \circ \widetilde{\varphi}'$, and so $[\phi] \in \op{LMod}_f$ satisfies $[\phi]\cdot [\varphi] := [\varphi \circ \phi^{-1}] \equiv [\nu \circ \varphi \circ \phi^{-1}] = [\varphi']$.
\begin{equation*}
\begin{tikzcd}
(\mathcal{X},A) \arrow[d,"F", dashed] & (X,A) \arrow[r,"\widetilde{\varphi'}", dashed] \arrow[d,"f"] \arrow[l,"\widetilde{\varphi}", dashed, swap] & (\mathcal{X}',A) \arrow[d,"F'", dashed]\\
(\mathcal{Y},B) & (Y,B) \arrow[l,"\varphi", swap] \arrow[r,"\varphi'"]  & (\mathcal{Y}',B)
\end{tikzcd}
\end{equation*}
\end{sloppypar}

Conversely, suppose $\phi: (Y,B) \rightarrow (Y,B)$ lifts under $f$ to $\widetilde{\phi}: (X,A) \rightarrow (X,A)$ and let $\varphi:(Y,B) \rightarrow (\mathcal{Y},B)$. Then, by the diagram below, $\pi_f([\phi] \cdot [\varphi]) := \pi_f([\varphi \circ \phi^{-1}])$ and $\pi_f([\varphi])$ are both equal to $[F:(\mathcal{X},A) \rightarrow (\mathcal{Y},B)]$.

\begin{equation*}
\begin{tikzcd}
(X,A) \arrow[r,"\widetilde{\phi}^{-1}"]  \arrow[d,"f"] & (X,A) \arrow[d,"f"] \arrow[r,"\widetilde{\varphi}", dashed] & (\mathcal{X},A) \arrow[d,"F", dashed]\\
(Y,B) \arrow[r,"\phi^{-1}"] & (Y,B)  \arrow[r,"\varphi"]  & (\mathcal{Y},B)
\end{tikzcd}
\end{equation*}

$\op{LMod}_f$ acts by holomorphic maps on $\mathcal{T}_{(Y,B)}$. The isomorphism $\mathcal{H}_f \cong \mathcal{T}_{(Y,B)} / \op{LMod}_f$ follows. 
\qedhere
\end{proof}

For topologically equivalent $f$ and $f'$, the maps $\pi_f$ and $\pi_{f'}$ are related by the next proposition, which is a slight generalisation of \cite[Lemma 2.5]{koch2013}.

\begin{proposition}\label{prop:relating_maps_pi_f}
\begin{sloppypar}
Let $f:(X,A) \rightarrow (Y,B)$ and $f': (X',A) \rightarrow (Y',B)$ be \mbox{$(A,B)$-marked} branched covers, and suppose $f$ and $f'$ are topologically equivalent via $\phi$, $\widetilde{\phi}$. Let ${[\phi]: \mathcal{T}_{(Y,B)} \rightarrow \mathcal{T}_{(Y',B)}}$ be the homeomorphism defined by $[\phi] \cdot [\varphi] := [\varphi \circ \phi^{-1}]$. Then
$$\pi_f = \pi_{f'} \circ [\phi] : \mathcal{T}_{(Y,B)} \rightarrow \mathcal{H}_f.$$ 
\end{sloppypar}
\end{proposition}

\begin{proof}
Consider the following commutative diagram, with dashed lines induced by the Riemann Existence Theorem.

\begin{equation*}
\begin{tikzcd}
(X',A) \arrow[r,"\widetilde{\phi}^{-1}"]  \arrow[d,"f'"] & (X,A) \arrow[d,"f"] \arrow[r,"\widetilde{\varphi}", dashed] & (\mathcal{X},A) \arrow[d,"F", dashed]\\
(Y',B) \arrow[r,"\phi^{-1}"] & (Y,B)  \arrow[r,"\varphi"]  & (\mathcal{Y},B)
\end{tikzcd}
\end{equation*}
$\pi_f([\varphi])$ and $\pi_{f'}([\phi] \cdot [\varphi]):=\pi_{f'}([\varphi \circ \phi^{-1}])$ are both equal to $[F:(\mathcal{X},A) \rightarrow (\mathcal{Y},B)]$. 
\qedhere
\end{proof}

\subsection{The compactification and its stratification}
Let $\mathcal{H}(P)$ be the Hurwitz space with defining portrait $P$. Abramovich, Corti and Vistoli introduced a smooth compactification $\overline{\mathcal{H}}(P)$ by a space of \textit{balanced twisted covers}. It is the normalisation of the Harris--Mumford compactification $\overline{\mathcal{H}}(P)^\text{HM}$ of $\mathcal{H}(P)$ by \textit{admissible covers} \cite{abramovich2003twisted, harris1982kodaira}.

\begin{sloppypar}
The compactification $\overline{\mathcal{H}}(P)$ has normal crossings boundary, meaning $\overline{\mathcal{H}}(P) \smallsetminus \mathcal{H}(P)$ is a union of codimension-1 suborbifolds meeting at normal crossings. It thus inherits a natural stratification: a codimension-$k$ stratum is a $k$-fold intersection of branches of boundary divisors. The target map extends to $\pi_{\op{tgt}}: \overline{\mathcal{H}}(P) \rightarrow \overline{\mathcal{M}}_{(Y,B)}$ and takes a stratum of $\overline{\mathcal{H}}(P)$ to a stratum of $\overline{\mathcal{M}}_{(Y,B)}$. Moreover, a stratum of $\overline{\mathcal{H}}(P)$ is a connected component of the preimage of a stratum of $\overline{\mathcal{M}}_{(Y,B)}$ under $\pi_{\op{tgt}}$. 
\end{sloppypar}

\begin{sloppypar}
We now present a topological perspective on the strata, which follows from work of Hinich and Vaintrob \cite{hinich2010augmented}. Let $\overline{\mathcal{H}}_f$ be the connected component of $\overline{\mathcal{H}}(P)$ containing $\mathcal{H}_f$, for \mbox{$f:(X,A) \rightarrow (Y,B)$} an \mbox{$(A,B)$-marked} branched cover with portrait $P$. We claim that, just as $\overline{\mathcal{M}}_{(Y,B)}$ is isomorphic to the quotient $\overline{\mathcal{T}}_{(Y,B)}/\op{PMod}_{(Y,B)}$ (\Cref{prop:Mgnbar_as_augteich_quotient}), $\overline{\mathcal{H}}_f$ is isomorphic to the quotient $\overline{\mathcal{T}}_{(Y,B)}/\op{LMod}_f$. This follows from \cite[Theorem 6.1.1]{hinich2010augmented}. Also, just as the isomorphism $\overline{\mathcal{M}}_{(Y,B)} \cong \overline{\mathcal{T}}_{(Y,B)}/\op{PMod}_{(Y,B)}$ identifies the strata of $\overline{\mathcal{M}}_{(Y,B)}$ with $\op{PMod}_{(Y,B)}$-orbits of multicurves, the isomorphism $\overline{\mathcal{H}}_f \cong \overline{\mathcal{T}}_{(Y,B)}/\op{LMod}_f$ identifies the strata of $\overline{\mathcal{H}}_f$ with $\op{LMod}_f$-orbits of multicurves. This was shown for the case of target genus $g=0$ in \cite[Proposition 2.9]{glynn2025boundary}, and the argument generalises straightforwardly.
\end{sloppypar}

\begin{proposition}\label{prop:augteich_quotient}
There is an isomorphism ${\overline{\mathcal{T}}_{(Y,B)} \big/ \op{LMod}_f \rightarrow \overline{\mathcal{H}}_f}$ of complex analytic spaces. It identifies the $\op{LMod}_f$-orbit of a multicurve on $(Y,B)$ with a stratum of $\overline{\mathcal{H}}_f$. Furthermore, containment of closures of strata descends from the reverse containment of multicurves.  
\end{proposition}

\begin{proof}
\begin{sloppypar}
By \cite[Theorem 6.1.1]{hinich2010augmented}, the quotient $\overline{\mathcal{T}}_{(Y,B)} / \op{LMod}_f$ has the structure of a complex orbifold and a normal complex analytic space. In Section 8.1.1, Hinich and Vaintrob describe a morphism of coarse complex analytic spaces ${\nu_{\rho}: \overline{\mathcal{T}}_{(Y,B)} / \op{LMod}_f \rightarrow \overline{\mathcal{H}}^\text{HM}}$ to the Harris--Mumford space of admissible covers. On the level of points, the morphism takes a nodal complex structure to an admissible cover by pulling back complex structures on each component. This morphism realises $\overline{\mathcal{T}}_{(Y,B)} / \op{LMod}_f$ as the normalisation of the compactification of $\mathcal{H}_f$ in the Harris--Mumford space of admissible covers, and by uniqueness of the normalisation, $\overline{\mathcal{T}}_{(Y,B)} / \op{LMod}_f \cong \overline{\mathcal{H}}_f$ as complex analytic spaces.

We write $\pi_f: \overline{\mathcal{T}}_{(Y,B)} \rightarrow \overline{\mathcal{T}}_{(Y,B)} / \op{LMod}_f \cong \overline{\mathcal{H}}_f$ for the map from augmented Teichm\"uller space, as it extends the map $\pi_f$ from \Cref{def:pi_f}. Let $\overline{\mathcal{T}}_{(Y,B)}^\Delta$ be the stratum indexed by the multicurve $\Delta$. The image $\pi_f(\overline{\mathcal{T}}_{(Y,B)}^\Delta)$ is connected, as the image of a connected set under a continuous map, and by the description of the morphism on the level of points, $\pi_f(\overline{\mathcal{T}}_{(Y,B)}^\Delta)$ is a connected component of the preimage under $\pi_{\op{tgt}}$ of the stratum of $\overline{\mathcal{M}}_{(Y,B)}$ indexed by $\op{dual}_{(Y,B)}(\Delta)$. Thus, $\pi_f(\overline{\mathcal{T}}_{(Y,B)}^\Delta)$ is a stratum of $\overline{\mathcal{T}}_{(Y,B)} / \op{LMod}_f \cong \overline{\mathcal{H}}_f$. 
\qedhere
\end{sloppypar}
\end{proof}

Because the strata of $\overline{\mathcal{T}}_{(Y,B)}$ are identified with the set of multicurves on $(Y,B)$, the isomorphism induces a function from $\op{Mult}_{(Y,B)}$ to the set of strata of $\overline{\mathcal{H}}_f$.

\begin{definition}\label{def:function_from_multicurves_to_strata}
For $f: (X,A) \rightarrow (Y,B)$ a branched cover, let 
$$\alpha_f: \op{Mult}_{(Y,B)} \longrightarrow \op{Strata}(\overline{\mathcal{H}}_f)$$
be the function on strata induced by the isomorphism of \Cref{prop:augteich_quotient}. 
\end{definition}

We emphasise that \Cref{prop:augteich_quotient} allows us to understand the strata of $\overline{\mathcal{H}}(P)$ topologically. In particular, an \mbox{$(A,B)$-marked} branched cover $f: (X,A) \rightarrow (Y,B)$ with portrait $P$, together with a multicurve $\Delta$ on $(Y,B)$, determines a stratum $\alpha_f(\Delta)$ of $\overline{\mathcal{H}}(P)$. The next proposition relates the functions $\alpha_f$ and $\alpha_{f'}$ for topologically equivalent $f$ and $f'$, and follows from \Cref{prop:augteich_quotient} and \Cref{prop:relating_maps_pi_f}.

\begin{proposition}\label{prop:relating_the_bijections_to_strata_of_H}
\begin{sloppypar}
Let $f: (X,A) \rightarrow (Y,B)$ and $f': (X',A) \rightarrow (Y', B)$ be branched covers. Then
$$\alpha_f(\Delta) = \alpha_{f'}(\Delta')$$
if and only if $f$ and $f'$ are topologically equivalent via homeomorphisms $\phi$, $\widetilde{\phi}$ satisfying ${\phi(\Delta) = \Delta'}$.
\end{sloppypar}
\end{proposition}

\begin{proof}
Suppose first that $f, f'$ are topologically equivalent via $\phi, \widetilde{\phi}$ with $\phi(\Delta) = \Delta'$. The homeomorphism $[\phi]$ in \Cref{prop:relating_maps_pi_f} extends to $[\phi]: \overline{\mathcal{T}}_{(Y,B)} \rightarrow \overline{\mathcal{T}}_{(Y',B)}$ and takes the stratum $\overline{\mathcal{T}}_{(Y,B)}^\Delta$ to $\overline{\mathcal{T}}_{(Y',B)}^{\phi(\Delta)}$. The map $[\phi]$ also satisfies $\pi_f = \pi_{f'} \circ [\phi]$ by \Cref{prop:relating_maps_pi_f}. Thus, $\pi_f(\overline{\mathcal{T}}_{(Y,B)}^\Delta) = \pi_{f'}(\overline{\mathcal{T}}_{(Y',B)}^{\Delta'})$ and $\alpha_f(\Delta) = \alpha_{f'}(\Delta')$.

Suppose next that $\alpha_f(\Delta) = \alpha_{f'}(\Delta')$. Take some $\phi_0, \widetilde{\phi}_0$ for which $f, f'$ are topologically equivalent via $\phi_0, \widetilde{\phi}_0$ (which must exist since $\mathcal{H}_f = \mathcal{H}_{f'}$). Then $\pi_f(\overline{\mathcal{T}}_{(Y,B)}^\Delta) = \pi_{f'}(\overline{\mathcal{T}}_{(Y',B)}^{\phi_0(\Delta)})$ is equal to $\pi_{f'}(\overline{\mathcal{T}}_{(Y',B)}^{\Delta'})$. Therefore, there is some $\phi_1 \in \op{LMod}_{f'}$ with $\phi_1(\phi_0(\Delta)) = \Delta'$. Then $\phi:=\phi_1 \circ \phi_0$ and $\widetilde{\phi} := \widetilde{\phi}_1 \circ \widetilde{\phi}_0$ are the desired homeomorphisms. 
\end{proof}

\Cref{prop:augteich_quotient} also allows us to understand \textit{containment} of strata topologically. The next proposition follows immediately.

\begin{proposition}\label{prop:containment_of_strata_in_H_topological_statement}
Let $f: (X,A) \rightarrow (Y,B)$ and $f': (X',A) \rightarrow (Y',B)$ be branched covers. Then the closure of the stratum $\alpha_f(\Delta)$ contains the stratum $\alpha_{f'}(\Delta')$ if and only if $f$ and $f'$ are topologically equivalent via homeomorphisms $\phi$, $\widetilde{\phi}$ satisfying $\phi(\Delta) \subset \Delta'$.
\end{proposition}

\newpage
\section{Multicurve spines}\label{sec:multicurve_spines}
\noindent We devote this section to graph-theoretic objects called \textit{multicurve spines}, which are hybrids of ribbon graphs and stable graphs. Like a ribbon graph, a multicurve spine $\mathscr{G}$ records a cyclic ordering of the half-edges around each of its vertices. Like a stable graph, $\mathscr{G}$ encodes a surface $Y_{\mathscr{G}}$ with a distinguished multicurve $\Delta_{\mathscr{G}} \subset Y_{\mathscr{G}}$; the key difference is that the multicurve spine has extra loops and its topological realisation comes with a natural embedding $\op{top}(\mathscr{G}) \subset Y_{\mathscr{G}}$ that cuts $Y_{\mathscr{G}}$ into disks. In \Cref{sec:decorated_graphs}, we will show that a multicurve spine with appropriate monodromy decorations encodes a stratum of $\overline{\mathcal{H}}(P)$.

\begin{figure}[ht]
\centering
\includegraphics[scale=1]{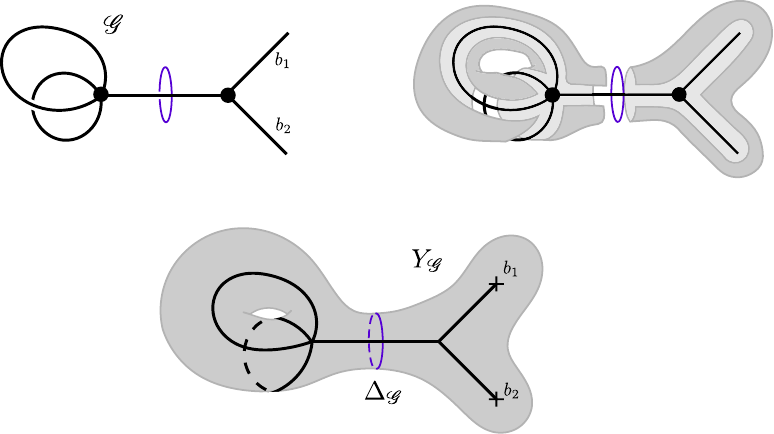}
\caption[Multicurve spine and induced surface with multicurve]{The multicurve spine $\mathscr{G}$ has legs $b_1, b_2$ and one vertebra (purple). By gluing disks onto $\mathscr{G}$, we obtain a surface $Y_{\mathscr{G}}$ with marked points $b_1, b_2$ and a multicurve $\Delta_{\mathscr{G}}$.}
\label{fig:multicurve_spine_to_surface_with_genus}
\end{figure}

The first part of this section is spent carefully defining multicurve spines and their associated \textit{spine surfaces} and \textit{spine multicurves}. Briefly, a multicurve spine $\mathscr{G}$ is a ribbon graph with legs (\Cref{def:ribbon_graph_with_legs}) together with small loops called \textit{vertebrae} attached at the midpoints of certain edges, subject to some conditions. By gluing disks onto $\mathscr{G}$ -- one disk per vertex -- in a manner prescribed by the ribbon graph structure, we produce a closed surface $Y_{\mathscr{G}}$. The vertebrae form a multicurve $\Delta_{\mathscr{G}}$ in the surface. This construction is closely related to the ribbon surface construction (\Cref{def:standard_construction_of_ribbon_surface}). For motivation, an example is shown in \Cref{fig:multicurve_spine_to_surface_with_genus}.

We then define combinatorial operations on multicurve spines, namely contractions and \textit{slide moves}, which induce homeomorphisms of the corresponding spine surfaces.

\subsection{Ribbon graphs with legs}\label{subsec:ribbon_graphs_with_legs}
In order to work with surfaces with marked points and boundary components, we generalise the notion of a ribbon graph (\Cref{subsec:ribbon_graphs}) slightly. We define a \textit{ribbon graph with legs} to be a ribbon graph that is also allowed to have unpaired half-edges, called \textit{legs}. To update the definition, we simply allow the involution $i$ to have fixed points.

\begin{sloppypar}
\begin{definition}\label{def:ribbon_graph_with_legs}
A \textit{ribbon graph with legs} is a pair $\mathscr{G} = (i, j: H \rightarrow H)$, where $H$ is a finite set, $i$ is an involution, and $j$ is a permutation.

A \textit{leg} is a 1-cycle of $i$. An \textit{edge} is a 2-cycle of $i$. A \textit{vertex} is a cycle of $j$. A \textit{face} is a cycle of $(j \circ i)$. An \textit{isomorphism} of ribbon graphs with legs $(i, j: H \rightarrow H) \rightarrow (i', j': H' \rightarrow H')$ is a bijection ${\alpha: H \rightarrow H'}$ so that $\alpha \circ i = i' \circ \alpha$ and $\alpha \circ j = j' \circ \alpha$. 
\end{definition}
\end{sloppypar}

When we construct the associated ribbon surface (\Cref{def:ribbon_surface_with_legs}), we would like certain legs to give rise to marked points, and others to give rise to boundary components. This inspires the following definition.

\begin{definition}
A \textit{$B$-marked} ribbon graph with legs is a ribbon graph with legs together with an injection $\iota: B \hookrightarrow H$ to the set of legs. A \textit{marked leg} is a leg in $\iota(B)$, and a \textit{boundary leg} is a leg not in $\iota(B)$. An \textit{isomorphism} of \mbox{$B$-marked} ribbon graphs with legs must preserve the marking. 
\end{definition}

\begin{figure}[ht]
\centering
\includegraphics[scale=1]{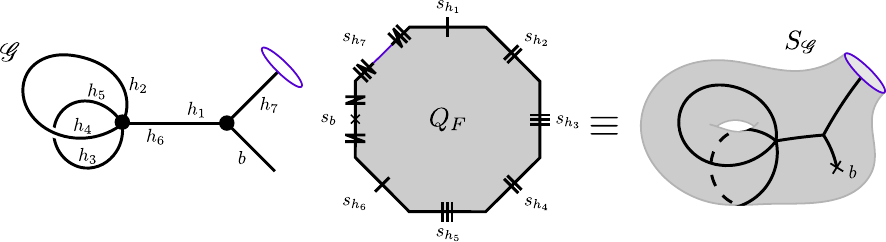}
\caption[$B$-marked ribbon surface construction]{The ribbon graph $\mathscr{G}$ has one face, ${(h_1 \, h_2 \, h_3 \, h_4 \, h_5 \, h_6 \,\, b \,\, h_7)}$. Thus, $(S_{\mathscr{G}}, B)$ is constructed by identifying sides of an octagon as outlined in \Cref{def:ribbon_surface_with_legs}.}
\label{fig:ribbon_graph_to_ribbon_surface_with_boundary_example}
\end{figure}

In an abuse of notation, we usually view $B$ as a subset of $H$. Also, we often write simply `ribbon graph' to mean `ribbon graph with legs' or `$B$-marked ribbon graph with legs'. In diagrams, boundary legs end in a loop. See \Cref{fig:ribbon_graph_to_ribbon_surface_with_boundary_example} (left) for an example.

\begin{sloppypar}
A $B$-marked ribbon graph with legs $\mathscr{G}$ determines a $B$-marked surface with boundary, called its \textit{ribbon surface}. The construction is a generalisation of \Cref{def:standard_construction_of_ribbon_surface}. A marked leg gives rise to a marked point, and a boundary leg gives rise to a boundary component. 
\end{sloppypar}

\begin{definition}\label{def:ribbon_surface_with_legs}
Let $\mathscr{G} = (i, j: H \rightarrow H)$ be a $B$-marked ribbon graph with legs. Its $B$-marked \textit{ribbon surface} $(S_{\mathscr{G}}, B)$ is constructed as follows. 
\begin{enumerate}[label={(\arabic*)}]
\item For each face $F = (h_1 \, \ldots \, h_k)$ of $\mathscr{G}$, let $Q_F$ be a closed regular oriented $k$-gon with unit side lengths, and sides labelled $s_{h_1}, s_{h_2}, \ldots, s_{h_k}$ going clockwise.

\item For every boundary leg $h$, subdivide $s_h$ into three equal-length intervals, $s_{h,\op{out}}$, $s_{h, \delta}$, $s_{h, \op{in}}$ going clockwise. For every other half-edge $h$, subdivide $s_h$ into two equal-length intervals, $s_{h,\op{out}}$, $s_{h, \op{in}}$.

\item For every half-edge $h$, glue $s_{h, \op{out}} \sim s_{i(h), \op{in}}$ by an orientation-reversing isometry.

\item Let $b \in B$ mark the midpoint of $s_b$ on $S_{\mathscr{G}}$, which is fixed by the gluing.
\end{enumerate}
\end{definition}

An example of the construction is shown in \Cref{fig:ribbon_graph_to_ribbon_surface_with_boundary_example}.

\subsection{Multicurve spines}\label{subsec:multicurve_spines}
\begin{figure}[ht]
\centering
\includegraphics[scale=1]{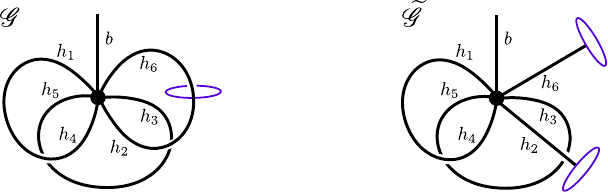}
\caption[Splitting vertebra edges of a multicurve spine]{$\mathscr{G}$ is a multicurve spine with ${k=(h_2\, h_6)(h_1)(h_3)(h_4)(h_5)(b)}$ and one vertebra edge, $(h_2 \, h_6)$. Because ${j \circ (k \circ i) = (b\,\,h_1\,h_2\,h_3\,h_4\,h_5\,h_6)}$, it has one face. Splitting $\mathscr{G}$ at the vertebra edge yields the ribbon graph $\widetilde{\mathscr{G}}$.}
\label{fig:multicurve_spine_example_with_splitting}
\end{figure}

\begin{figure}[ht]
\centering
\includegraphics[scale=1]{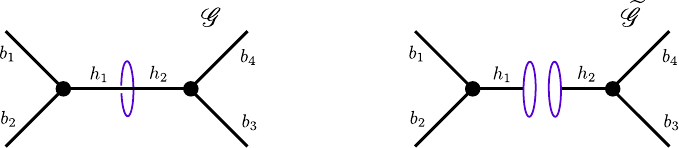}
\caption[Splitting vertebra edges of a multicurve spine]{The multicurve spine $\mathscr{G}$ has a single vertebra edge $(h_1\, h_2)$. It has two faces, as $j \circ (k \circ i) = (b_1 \, b_2 \, h_1)(b_3 \, b_4 \, h_2)$. Splitting $\mathscr{G}$ at the vertebra edge yields the disconnected ribbon graph $\widetilde{\mathscr{G}}$.}
\label{fig:splitting_a_multicurve_spine}
\end{figure}

\begin{figure}[ht]
\centering
\includegraphics[scale=1]{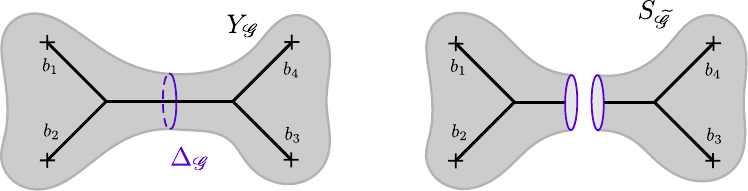}
\caption[Spine surface construction]{The multicurve spine $\mathscr{G}$ in \Cref{fig:splitting_a_multicurve_spine} yields the spine surface $Y_{\mathscr{G}}$, by gluing the pair of boundary components of $S_{\widetilde{\mathscr{G}}}$.}
\label{fig:gluing_ribbon_surfaces_to_multicurve_spine}
\end{figure}

We introduce \textit{multicurve spines} in order to work with closed $B$-marked surfaces containing a distinguished multicurve. Informally, we obtain a multicurve spine $\mathscr{G}$ by taking a ribbon graph with legs $\widetilde{\mathscr{G}}$ and gluing all its boundary legs in pairs, forming distinguished edges called \textit{vertebra edges}, as in \Cref{fig:multicurve_spine_example_with_splitting,fig:splitting_a_multicurve_spine}. The ribbon surface $S_{\widetilde{\mathscr{G}}}$ has a boundary component for each boundary leg of $\widetilde{\mathscr{G}}$, and we obtain the \textit{spine surface} $Y_{\mathscr{G}}$ by gluing the corresponding pairs of boundary components, as in \Cref{fig:gluing_ribbon_surfaces_to_multicurve_spine}. Under the gluing, the boundary components become a union of curves $\Delta$. By placing some conditions on $\widetilde{\mathscr{G}}$ (namely, every connected component of $\widetilde{\mathscr{G}}$ must contain exactly one face and one vertex\footnote{Strictly speaking, we could relax this \textit{one-face-one-vertex} condition and still end up with a valid combinatorial type describing the strata of Hurwitz spaces. The key feature is that the spine surface is formed by gluing \textit{disks} onto the multicurve spine -- not necessarily limited to one per vertex. However, enforcing this condition ensures that our combinatorial type is `minimally complicated'.}, and each vertex must have valence at least three), we ensure that $\Delta$ is a multicurve.

\begin{sloppypar}
In order to formalise this idea in a definition, we first make an observation: if ${(i,j: H \rightarrow H)}$ is a ribbon graph and $k$ is an edge (meaning a 2-cycle of $i$), then ${(k \circ i,\, j: H \rightarrow H)}$ is the ribbon graph obtained by splitting the edge into two boundary legs.  Similarly, if $k$ is a \textit{product} of edges (meaning a product of 2-cycles of $i$), then ${(k \circ i,\, j: H \rightarrow H)}$ is the ribbon graph obtained by splitting \textit{each} of those edges into two boundary legs. 
\end{sloppypar}

\begin{sloppypar}
\begin{definition}\label{def:multicurve_spine}
A $B$-marked \textit{multicurve spine} is a triple $\mathscr{G} = {(i, j, k: H \rightarrow H)}$ where
\begin{itemize}
\item ${(i, j: H \rightarrow H)}$ is a connected $B$-marked ribbon graph with no boundary legs,
\item $k: H \rightarrow H$ is a product of edges of $\mathscr{G}$ (which, recall, are 2-cycles of $i$),
\end{itemize}
such that every connected component of the ribbon graph $\widetilde{\mathscr{G}} = (k \circ i,\, j: H \rightarrow H)$ has exactly one face and one vertex (we call this the \textit{one-face-one-vertex} condition), and every vertex has valence at least three.

The 2-cycles of $k$ are called \textit{vertebra edges}. A \textit{face} of $\mathscr{G}$ is a face of the ribbon graph $\widetilde{\mathscr{G}}$. Two $B$-marked multicurve spines ${\mathscr{G} = (i, j, k: H \rightarrow H)}$ and ${\mathscr{G}' = (i', j', k': H' \rightarrow H')}$ are \textit{isomorphic} if there is a bijection $\alpha: H \rightarrow H'$ so that $\alpha$ fixes $B$ pointwise, $\alpha \circ i = i' \circ \alpha$,\, $\alpha \circ j = j' \circ \alpha$ and $\alpha \circ k = k' \circ \alpha$.
\end{definition}
\end{sloppypar}

We often write `multicurve spine' when we mean `$B$-marked multicurve spine'. In diagrams, a vertebra edge is indicated by attaching a small loop (a \textit{vertebra}) at the edge's midpoint, as in \Cref{fig:multicurve_spine_example_with_splitting,fig:splitting_a_multicurve_spine}.

A $B$-marked multicurve spine determines a $B$-marked surface with a distinguished multicurve, as described above.

\begin{definition}
\begin{sloppypar}
Let $\mathscr{G} = (i,j,k: H \rightarrow H)$ be a $B$-marked multicurve spine, and let ${\widetilde{\mathscr{G}} = (k\circ i \, , j)}$. The \textit{spine surface} $Y_{\mathscr{G}}$ is $S_{\widetilde{\mathscr{G}}} / \sim$ where (in the notation of \Cref{def:ribbon_surface_with_legs}) for every boundary leg $h$ of $\widetilde{\mathscr{G}}$, we glue $s_{h, \delta} \sim s_{k(h), \delta}$ by an orientation-reversing isometry. The \textit{spine multicurve} $\Delta_{\mathscr{G}}$ on $Y_{\mathscr{G}}$ is the image of the boundary components of $S_{\widetilde{\mathscr{G}}}$ under the gluing. We write $\op{Spine}_{g,B}$ for the set of isomorphism classes of $B$-marked multicurve spines for which $Y_\mathscr{G}$ has genus $g$.
\end{sloppypar}
\end{definition}

\begin{figure}[ht]
\centering
\includegraphics[scale=1]{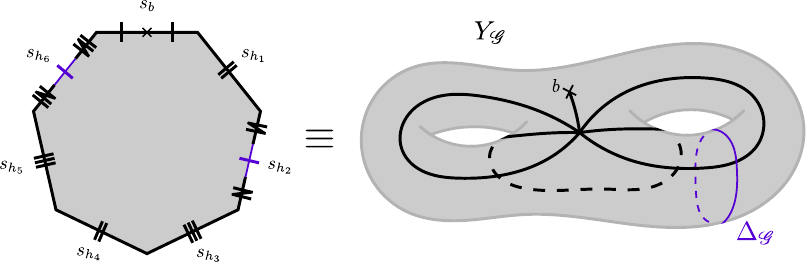}
\caption[Spine surface construction]{The multicurve spine $\mathscr{G}$ in \Cref{fig:multicurve_spine_example_with_splitting} yields the spine surface $Y_{\mathscr{G}}$ with multicurve $\Delta_{\mathscr{G}}$.}
\label{fig:multicurve_spine_to_surface_with_multicurve_1}
\end{figure}

\Cref{fig:multicurve_spine_to_surface_with_multicurve_1} illustrates the spine surface construction for the multicurve spine in \Cref{fig:multicurve_spine_example_with_splitting}. The topological realisation of a multicurve spine $\mathscr{G}$ (which we define to include the vertebrae) embeds naturally in $Y_{\mathscr{G}}$.

\begin{definition}\label{def:topological_realisation_of_multicurve_spine}
The \textit{topological realisation} $\op{top}(\mathscr{G})$ of a multicurve spine $\mathscr{G}$ is the topological realisation of $\mathscr{G}$ as a graph, together with a small loop (a \textit{vertebra}) attached at the midpoint of every vertebra edge. It comes with a natural embedding $\op{top}(\mathscr{G}) \subset Y_{\mathscr{G}}$. 
\end{definition}

As indicated in \Cref{sec:introduction}, multicurve spines are closely related to stable graphs.

\begin{definition}\label{def:stable_graph_of_multicurve_spine}
Let $\mathscr{G}$ be a $B$-marked multicurve spine. Define its \textit{stable graph} to be
$$\mathscr{G}^{\text{stab}} := \op{dual}_{(Y_{\mathscr{G}}, B)}(\Delta_{\mathscr{G}}).$$
\end{definition}

\begin{figure}[ht]
\centering
\includegraphics[scale=1]{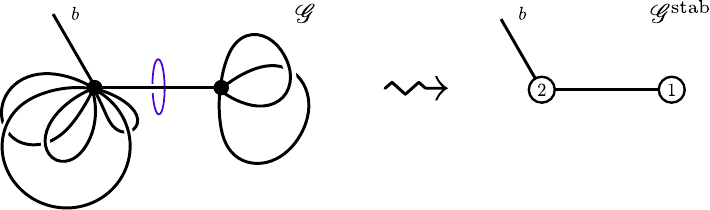}
\caption{A multicurve spine $\mathscr{G}$ and its associated stable graph $\mathscr{G}^{\text{stab}}$.}
\label{fig:multicurve_spine_to_stable_graph}
\end{figure}

There is a purely combinatorial construction for transforming $\mathscr{G}$ to $\mathscr{G}^{\text{stab}}$, as follows. First note that every vertex $v$ of $\mathscr{G}$ is incident with an even number of non-vertebra edges (by Euler's formula at the corresponding component of $S_{\widetilde{\mathscr{G}}}$). For each vertex $v$, if $v$ is incident with $2g_v$ \mbox{non-vertebra} edges, then delete these $2g_v$ edges and assign a weight of $g_v$ to $v$. The result is $\mathscr{G}^{\text{stab}}$. An example is shown in \Cref{fig:multicurve_spine_to_stable_graph}.

\subsection{Slide moves of multicurve spines}\label{subsec:slide_moves_of_multicurve_spines}
Let $\mathscr{G}$ be a $B$-marked multicurve spine. In general, there are many $B$-marked multicurve spines $\mathscr{G}'$ that yield the same topological picture as $\mathscr{G}$, in the sense that there is a homeomorphism $\phi: (Y_{\mathscr{G}},B) \rightarrow (Y_{\mathscr{G}'},B)$ with $\phi(\Delta_{\mathscr{G}}) = \Delta_{\mathscr{G}'}$.

\begin{figure}[ht]
\centering
\includegraphics[scale=1]{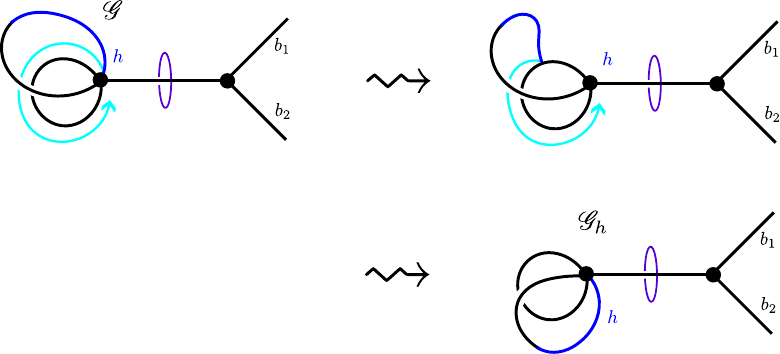}
\caption{An anticlockwise slide move of the multicurve spine $\mathscr{G}$ at the half-edge $h$ yields $\mathscr{G}_h$.}
\label{fig:slide_move_illustration}
\end{figure}

\begin{figure}[ht]
\centering
\includegraphics[scale=1]{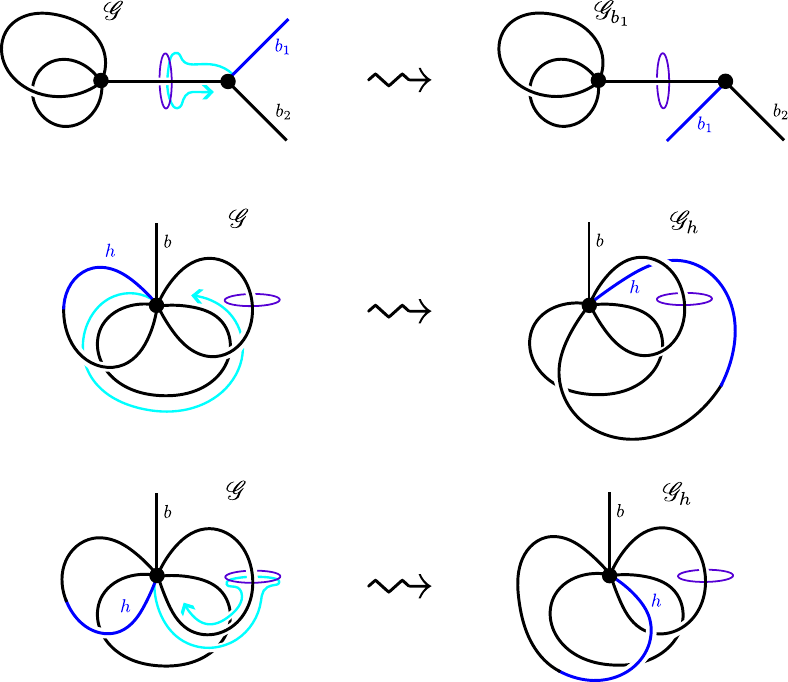}
\caption{Examples of anticlockwise slide moves of multicurve spines at the half-edges indicated.}
\label{fig:slide_moves_of_multicurve_spines_examples}
\end{figure}

One transformation of $\mathscr{G}$ that preserves the topological picture is a \textit{slide move}. Let $h$ be a half-edge. If we slide the base of $h$ along the graph, as in \Cref{fig:slide_move_illustration,fig:slide_moves_of_multicurve_spines_examples} (out along $j(h)$, next along the vertebra if $j(h)$ is a vertebra half-edge, and back along $(k \circ i) \circ j (h)$), then the result is a new multicurve spine $\mathscr{G}_h$. After sliding, $h$ will be incident with its original base vertex.

The cyclic ordering changes from
$$j = (\underline{h} \quad j(h) \quad \ldots \quad (k \circ i) \circ j(h) \quad \ldots\,)\quad \ldots$$
to 
$$j_h = (j(h) \quad \ldots \quad (k \circ i) \circ j(h) \quad \underline{h} \quad \ldots) \quad \ldots \, ,$$
shifting just the underlined index along in its cycle.

Specifically, the operation just described is an \textit{anticlockwise} slide move, because we start sliding $h$ along $j(h)$, the half-edge one step anticlockwise from $h$. A \textit{clockwise} slide move is defined similarly; we start sliding $h$ along $j^{-1}(h)$, the half-edge one step clockwise from $h$. Slide moves are captured by the following formal definition; it is straightforward to verify that the below formula for $j_h$ changes the cyclic ordering as described.

\begin{sloppypar}
\begin{definition}\label{def:slide_moves_of_multicurve_spines}
Let $\mathscr{G} = (i,j,k: H \rightarrow H)$ be a $B$-marked multicurve spine, and let $h \in H$ be a half-edge. Set 
$${j_h = (h \quad j(h)) \,\circ\, j  \,\circ\,  (h\quad (k \circ i) \circ j(h))},$$ 
and define $\mathscr{G}_h := (i, j_h, k: H \rightarrow H)$. We say that $\mathscr{G}_h$ is obtained by an \textit{anticlockwise slide move} of $\mathscr{G}$ at $h$. We may write $\mathscr{G}_{h^+}$ to emphasise that this slide move is anticlockwise.

We write $\mathscr{G}_{h^-}$ for the multicurve spine obtained from a \textit{clockwise slide move} of $\mathscr{G}$ at $h$, defined similarly. We omit the formula. If $h_1, \ldots, h_k \in H$, then we write $\mathscr{G}_{h_1^\pm, \ldots, h_k^\pm}$ for the multicurve spine $(\ldots (\mathscr{G}_{h_1^\pm})_{h_2^\pm} \ldots )_{h_k^\pm}$ obtained by a sequence of slide moves of those edges, anticlockwise or clockwise as indicated.
\end{definition}
\end{sloppypar}

We claim that the result of a slide move is again a multicurve spine. All we need to carefully check is that every connected component of $\widetilde{\mathscr{G}}_h$ still has one face. Indeed, it follows from the formula for $j_h$ that an anticlockwise slide move of $h$ takes 
$$j \circ (k \circ i) = (h \quad j \circ (k \circ i)(h) \quad \ldots \quad (k \circ i)(h) \quad \underline{j(h)} \quad \ldots \, ) \quad \ldots$$
to
\begin{equation}\label{eq:effect_of_slide_move_on_cyclic_ordering}
j_h \circ (k \circ i) = (\underline{j(h)} \quad h \quad j \circ (k \circ i)(h) \quad \ldots \quad (k \circ i)(h) \quad \ldots \, ) \quad \ldots\, ,
\end{equation}
shifting just the underlined half-edge along in its cycle and preserving the number of faces.

\begin{definition}\label{def:slide_equivalence_of_multicurve_spines}
Two multicurve spines $\mathscr{G}$ and $\mathscr{G}'$ are \textit{slide equivalent} if there exist half-edges $h_1, \ldots, h_k$ so that $\mathscr{G}_{h_1^\pm, \ldots, h_k^\pm}$ is isomorphic to $\mathscr{G}'$. 
\end{definition}

The observation that $\mathscr{G}$ and $\mathscr{G}_h$ (and thus any slide-equivalent multicurve spine $\mathscr{G}'$) yield the same topological picture is captured by the following proposition.

\begin{proposition}\label{prop:homeomorphic_spine_surfaces_and_multicurves_implies_slide_equivalent}
Let $\mathscr{G}$ be a multicurve spine and $h$ a half-edge. Then there is a homeomorphism $\phi_h: (Y_{\mathscr{G}},B) \rightarrow (Y_{\mathscr{G}_h},B)$ such that $\phi_h(\Delta_{\mathscr{G}}) = \Delta_{\mathscr{G}_h}$. We may also write $\phi_{h^+}$ to indicate that this is the homeomorphism associated to an anticlockwise slide move. 
\end{proposition}

\begin{proof}
We start with the intuitive picture: if we perform the slide move on $\mathscr{G}$ as it sits embedded in $Y_{\mathscr{G}}$ (\Cref{fig:embedded_slide_move_example}), then we obtain an embedding of $\mathscr{G}_h$ in $Y_{\mathscr{G}}$. The complement $Y_{\mathscr{G}} \smallsetminus \mathscr{G}_h$ consists of polygons glued along sides according to the same gluing instructions as $Y_{\mathscr{G}_h}$, thus realising $Y_{\mathscr{G}} \cong Y_{\mathscr{G}_h}$.

\begin{figure}[ht]
\centering
\includegraphics[scale=1]{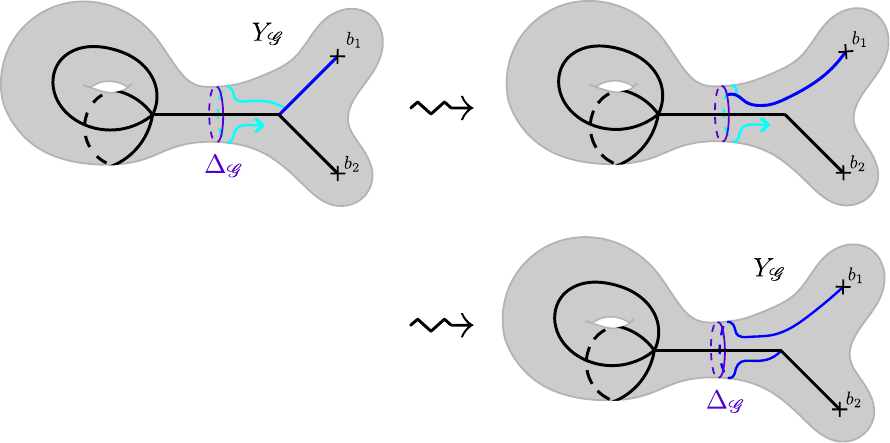}
\caption{Performing a slide move of $\mathscr{G}$ as it lies embedded in $Y_{\mathscr{G}}$ yields an embedding of $\mathscr{G}_h$ in $Y_{\mathscr{G}}$.}
\label{fig:embedded_slide_move_example}
\end{figure}

To make this precise, we use the language of \Cref{def:ribbon_surface_with_legs}. Recall that a face of $\mathscr{G} = (i,j,k: H \rightarrow H)$ is a cycle $F$ of $(j \circ (k \circ i))$. If $F$ does not contain $h$, then $F$ is preserved by the slide move, by \labelcref{eq:effect_of_slide_move_on_cyclic_ordering}; we define $\phi_h$ to map $Q_F \subset Y_{\mathscr{G}}$ to $Q_F \subset Y_{\mathscr{G}_h}$ by the identity. If $F$ is the face containing $h$, then the slide move transforms $F$ to $F_h$ according to \labelcref{eq:effect_of_slide_move_on_cyclic_ordering}; we define $\phi_h$ to map $Q_F \subset Y_{\mathscr{G}}$ to $Q_{F_h} \subset Y_{\mathscr{G}_h}$ as in \Cref{fig:slide_move_homeomorphism_all_cases}, which covers separately the cases that $h$ is a marked leg, a vertebra half-edge, or a non-leg non-vertebra half-edge. 
\qedhere

\begin{figure}
\centering
\includegraphics[scale=1]{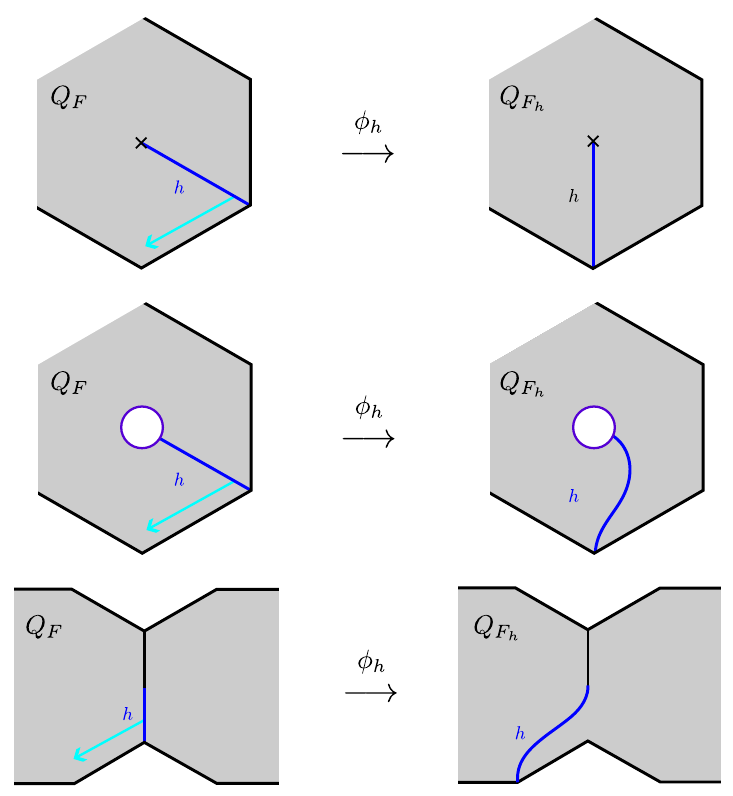}
\caption{The homeomorphism $\phi_h: Y_{\mathscr{G}} \rightarrow Y_{\mathscr{G}_h}$ on the polygon $Q_F \subset Y_{\mathscr{G}}$, where $F$ is the face containing $h$, for $h$ a marked leg (top), a vertebra half-edge (middle), or a non-leg non-vertebra half-edge (bottom). In each case, $\phi_h$ is the identity from the left picture to the right. The polygons $Q_F$ and $Q_{F_h}$ are shown partially glued for clarity. Note that the sides of $Q_{F_h}$ are ordered as prescribed by \labelcref{eq:effect_of_slide_move_on_cyclic_ordering}. Also note that $\phi_h(\Delta_{\mathscr{G}}) = \Delta_{\mathscr{G}_h}$.}
\label{fig:slide_move_homeomorphism_all_cases}
\end{figure}
\end{proof}

The analogous statement holds for clockwise slide moves, with the corresponding homeomorphism being
$$\phi_{h^-}:= \phi_{h^+}^{-1}: (Y_{\mathscr{G}}, B) = (Y_{(\mathscr{G}_{h^-})_{h^+}}, B) \rightarrow (Y_{\mathscr{G}_{h^-}}, B).$$ We write $\phi_{h_1^\pm,\, \ldots,\, h_k^\pm}$ for the composition $\phi_{h_k^\pm} \circ \ldots \circ \phi_{h_1^\pm}: Y_{\mathscr{G}} \rightarrow Y_{\mathscr{G}_{h_1^\pm,\, \ldots,\, h_k^\pm}}$. Strictly speaking, our notation $\phi_h$ should involve the multicurve spine in question, as $\phi_h: Y_{\mathscr{G}} \rightarrow Y_{\mathscr{G}_h}$ and $\phi_h: Y_{\mathscr{G}_h} \rightarrow Y_{\mathscr{G}_{h,\,h}}$ are different maps with different domains, but the multicurve spine should always be unambiguous from the context.

A converse of \Cref{prop:homeomorphic_spine_surfaces_and_multicurves_implies_slide_equivalent} is also true.

\begin{sloppypar}
\begin{proposition}
Let $\mathscr{G}$ and $\mathscr{G}'$ be multicurve spines. If there is a homeomorphism ${\phi: (Y_{\mathscr{G}}, B) \rightarrow (Y_{\mathscr{G}'}, B)}$ such that $\phi(\Delta_{\mathscr{G}}) = \Delta_{\mathscr{G}'}$, then $\mathscr{G}$ and $\mathscr{G}'$ are slide equivalent.
\end{proposition}
\end{sloppypar}

In fact, a stronger statement is true: for such multicurve spines, there exists a sequence of slide moves transforming $\mathscr{G}$ to $\mathscr{G}'$ that \textit{respects the identification} $\phi$. More specifically, let $G$ and $G'$ be the embedded multicurve spines $\op{top}(\mathscr{G})$ and $\phi^{-1}(\op{top}(\mathscr{G}'))$, respectively -- both subsets of $Y_{\mathscr{G}}$. As suggested by the `embedded slide move' depicted in \Cref{fig:embedded_slide_move_example}, there is a natural embedding of $\op{top}(\mathscr{G}_{h})$ in $Y_{\mathscr{G}}$, and more generally there is a natural embedding of $\op{top}(\mathscr{G}_{h_1^\pm, \ldots, h_l^\pm})$ in $Y_{\mathscr{G}}$, which we write $G_{h_1^\pm, \ldots, h_k^\pm}$. The next proposition asserts that there is a sequence of half-edges $h_1, \ldots, h_k$ so that $G_{h_1^\pm, \ldots, h_k^\pm}$ is \textit{isotopic} to $G'$, rel. $B$. We devote \Cref{sec:graph_of_multicurve_spines_is_connected} to this result and its proof. It is crucial to our proof of \Cref{thm:main_theorem}.

\begin{proposition}\label{prop:graph_of_multicurve_spines_is_connected}
Let $\mathscr{G}$ and $\mathscr{G}'$ be multicurve spines. If there is a homeomorphism ${\phi: (Y_{\mathscr{G}}, B) \rightarrow (Y_{\mathscr{G}'}, B)}$ satisfying $\phi(\Delta_{\mathscr{G}}) = \Delta_{\mathscr{G}'}$, then there exists a sequence of half-edges $h_1, \ldots, h_k$ such that (in the above notation) $G_{h_1^\pm, \ldots, h_k^\pm}$ is isotopic to $G'$ in $Y_{\mathscr{G}}$, rel. $B$. 
\end{proposition}

\subsection{Contracting vertebra edges}
\begin{sloppypar}
Let $\Delta$ be a multicurve on a marked surface $(Y,B)$, and consider its stable dual graph $\op{dual}_{(Y,B)}(\Delta)$. As noted in \Cref{subsec:multicurves_and_stable_graphs}, forgetting a curve $\delta$ from $\Delta$ corresponds to contracting an edge. That is, ${{\op{dual}_{(Y,B)}(\Delta \smallsetminus \{\delta\})} = \op{dual}_{(Y,B)} (\Delta)/ e_\delta}$, where $e_\delta$ is the edge dual to $\delta$ and the right-hand side is the contraction along $e_\delta$. 
\end{sloppypar}

Now, suppose $\mathscr{G}$ is a multicurve spine. Contracting a vertebra edge of $\mathscr{G}$ should also correspond to forgetting one of the curves in $\Delta_{\mathscr{G}}$. In particular, we should have
$$(\mathscr{G} / e)^\text{stab} = \mathscr{G}^{\text{stab}}/e$$ for $e$ a vertebra edge. However, naive edge contraction does not always produce a multicurve spine -- this happens precisely when the vertebra edge is a loop. We now define a notion of contraction for multicurve spines to correct this.

\begin{sloppypar}
\begin{definition}\label{def:contracting_vertebra_edge_of_multicurve_spine}
Let $\mathscr{G} = (i,j,k: H \rightarrow H)$ be a $B$-marked multicurve spine, and suppose $e = (h_1 \,\, h_2)$ is a vertebra edge. The \textit{contraction} of $\mathscr{G}$ along $e$ is the multicurve spine ${\mathscr{G}/e = (i', j', k': H' \rightarrow H')}$ defined according to the following two cases. 
\begin{enumerate}[label={(\roman*)}]

\item\label{item:contracting_non_loop_vertebra_edge} If $e$ is not a loop, then $\mathscr{G}/e$ is given by naive edge contraction: $j$ can be written ${j = (h_1 \, x_1 \, x_2 \, \ldots )(h_2 \, y_1 \, y_2 \, \ldots) \ldots}$, with $h_1$ and $h_2$ starting their respective cycles. Set $H' = H \smallsetminus \{h_1, h_2\}$, $i' = i|_{H'}$, ${j' = (x_1 \, x_2 \ldots \, y_1 \, y_2 \, \ldots) \ldots}$, and $k' = k|_{H'}$.

\item\label{item:contracting_loop_vertebra_edge} If $e$ is a loop, then ${j = (h_1 \, x_1 \, x_2 \, \ldots \, h_2 \, y_1 \, y_2 \, \ldots) \ldots}$. Set ${H' = H \sqcup \{l, l'\}}$ and $i' = (l \,\, l') \, \circ \, i$ (that is, add two new half-edges that form an edge), and set ${j' = (l \,\, h_1 \,\, l' \, x_1 \, x_2 \, \ldots \, h_2 \, y_1 \, y_2 \ldots) \ldots}$, and $k' = (l)(l')(h_1\,\, h_2) \,\circ \, k$. 
\end{enumerate}
\end{definition}
\end{sloppypar}

\begin{figure}[ht]
\centering
\includegraphics[scale=1]{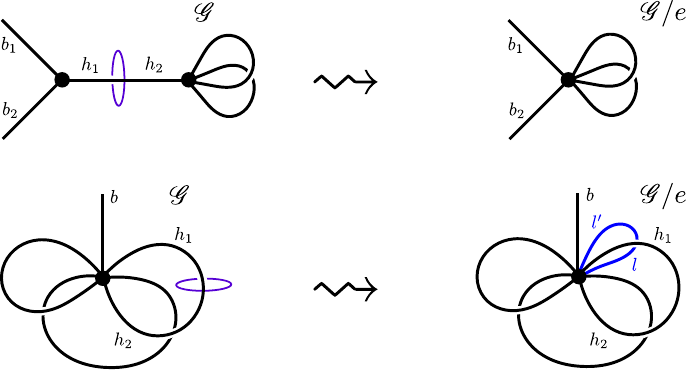}
\caption{Contractions of multicurve spines along a vertebra edge $e=(h_1 \, h_2)$, case \labelcref{item:contracting_non_loop_vertebra_edge} (top) and case \labelcref{item:contracting_loop_vertebra_edge} (bottom).}
\label{fig:contracting_spines_cases_i_and_ii}
\end{figure}

It is straightforward to check that the contraction of a multicurve spine along a vertebra edge is again a multicurve spine. Examples are given in \Cref{fig:contracting_spines_cases_i_and_ii}.

Contraction induces the expected map on the spine surfaces.

\begin{proposition}\label{prop:homeomorphism_from_spine_contraction}
Let $\mathscr{G}$ be a multicurve spine. Suppose $e$ is a vertebra edge and $\delta \in \Delta_{\mathscr{G}}$ is its vertebra. Then there is a homeomorphism $\phi_{\mathscr{G}/e}: (Y_{\mathscr{G}}, B) \rightarrow (Y_{\mathscr{G}/e}, B)$ taking $\Delta_{\mathscr{G}} \smallsetminus \delta$ to $\Delta_{\mathscr{G} / e}$.
\end{proposition}

\begin{proof}
The intuitive picture is presented in \Cref{fig:contracting_vertebra_edge_homeomorphism_i_and_ii}: if we perform the contraction operation on $\op{top}(\mathscr{G})$ as it sits embedded in $Y_{\mathscr{G}}$, then we obtain an embedding of $\op{top}(\mathscr{G}/e)$ in $Y_{\mathscr{G}}$. The complement $Y_{\mathscr{G}} \smallsetminus \op{top}(\mathscr{G}/e)$ consists of polygons and realises $Y_{\mathscr{G}} \cong Y_{\mathscr{G}/e}$. We omit a precise description using the language of \Cref{def:ribbon_surface_with_legs} -- it is similar to the one given in the proof of \Cref{prop:homeomorphic_spine_surfaces_and_multicurves_implies_slide_equivalent}.
\qedhere

\begin{figure}[ht]
\centering
\includegraphics[scale=1]{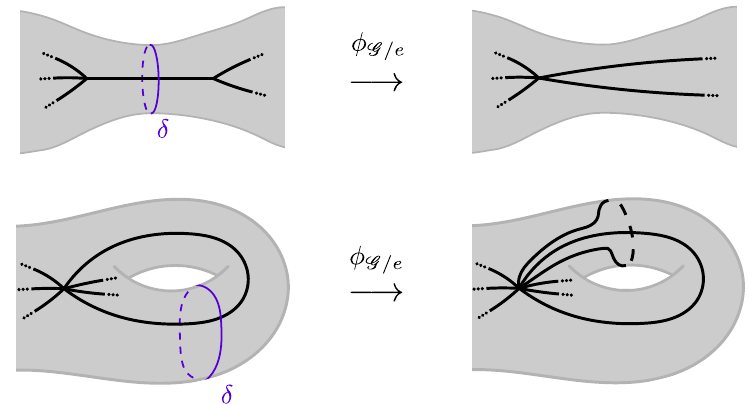}
\caption{The local picture of the homeomorphism $\phi_{\mathscr{G}/e}$ from Proposition \ref{prop:homeomorphism_from_spine_contraction}, for contractions of vertebra edges in case \ref{item:contracting_non_loop_vertebra_edge} (top) and case \ref{item:contracting_loop_vertebra_edge} (bottom).}
\label{fig:contracting_vertebra_edge_homeomorphism_i_and_ii}
\end{figure}
\end{proof}

\begin{remark}
Contractions of vertebra edges that are loops (case \labelcref{item:contracting_loop_vertebra_edge}) are not uniquely defined: the order of $h_1$, $h_2$ matters. However, the resulting multicurve spines are slide equivalent, which is all that matters for our purposes; using the ordering $h_2$, $h_1$ instead yields the multicurve spine $(\mathscr{G}/e)_{l^+,\, l'^{-}}$. 
\end{remark}

\newpage
\section{Embedded multicurve spines}\label{sec:graph_of_multicurve_spines_is_connected}
\noindent We devote this section to the proof of \Cref{prop:graph_of_multicurve_spines_is_connected}. Informally, the result describes precisely when a multicurve spine embedded on a surface can be transformed to another multicurve spine embedded on the surface by \textit{embedded} slide moves, as depicted in \Cref{fig:embedded_slide_move_example}.

Our proof strategy resembles that of Disarlo--Parlier in their proof that the flip graph of a surface is connected, and we take inspiration from their ideas and notation \cite{disarlo2019geometry}.

\subsection{Notation}\label{subsec:connectedness_proof_notation}
\begin{itemize}
\item For $\mathscr{G}$ a multicurve spine, an \textit{endpoint} of $\op{top}(\mathscr{G})$ is a point that, locally, does not look like an interior point of an arc; in other words, a point that is not `locally valence 2'. The set of endpoints $\op{Endpts}(\op{top}(\mathscr{G})) \subset Y_{\mathscr{G}}$ comprises the vertices (valence at least 3), the points of $B$ (valence 1) and the intersection points of a vertebra with its vertebra edge (valence 4).

\item As in the statement of \Cref{prop:graph_of_multicurve_spines_is_connected}, suppose $\mathscr{G}$ and $\mathscr{G}'$ are multicurve spines, and that ${\phi: (Y_{\mathscr{G}}, B) \rightarrow (Y_{\mathscr{G}'}, B)}$ is a homeomorphism satisfying $\phi(\Delta_{\mathscr{G}}) = \Delta_{\mathscr{G}'}$. We work on the surface $Y_{\mathscr{G}}$ throughout this section, and so we set some shorthand for the following natural embeddings of multicurve spines in $Y_{\mathscr{G}}$:
\begin{itemize}
\item $G := \op{top}(\mathscr{G})$,
\item $G' := \phi^{-1}(\op{top}(\mathscr{G}'))$,
\item $G_{h_1^\pm, \ldots, h_l^\pm} := \phi_{h_1^\pm, \ldots, h_l^\pm}^{-1}(\op{top}(\mathscr{G}_{h_1^\pm, \ldots, h_l^\pm}))$.
\end{itemize}
$G_{h_1^\pm, \ldots, h_l^\pm}$ is the embedding of $\op{top}(\mathscr{G}_{h_1^\pm, \ldots, h_l^\pm})$ obtained by performing embedded slide moves as suggested by \Cref{fig:embedded_slide_move_example}. When we refer to legs, edges, endpoints, polygons or other features of $G$, $G'$ or $G_{h_1^\pm, \ldots, h_l^\pm}$, we mean the corresponding subsets of $Y_{\mathscr{G}}$.

\item For our purposes, an \textit{arc} in $Y_{\mathscr{G}}$ is a simple path with endpoints in $\op{Endpts}(G)$. A \textit{multiarc} is a union of arcs whose interiors are pairwise disjoint.

\item The \textit{intersection number} $\iota(s,t)$ of two arcs $s$, $t$ is the minimum number of intersections in $Y_{\mathscr{G}} \smallsetminus \op{Endpts}(G)$ between an isotopy representative of $s$ and an isotopy representative of $t$, where isotopy is rel. $\op{Endpts}(G)$. The \textit{intersection number} $\iota(S,T)$ of two multiarcs $S$ and $T$ is $$\iota(S,T) := \sum_{s \in S} \sum_{t \in T} \iota(s,t).$$
\end{itemize}

\subsection{The proof}
With the notation above, \Cref{prop:graph_of_multicurve_spines_is_connected} reads as follows.
\begin{repeatconnectednessproposition}
Let $\mathscr{G}$ and $\mathscr{G}'$ be multicurve spines. If there is a homeomorphism ${\phi: (Y_{\mathscr{G}}, B) \rightarrow (Y_{\mathscr{G}'}, B)}$ satisfying $\phi(\Delta_{\mathscr{G}}) = \Delta_{\mathscr{G}'}$, then there exist half-edges $h_1, \ldots, h_N$ such that $G_{h_1^\pm, \ldots, h_N^\pm}$ and $G'$ are isotopic in $Y_{\mathscr{G}}$ rel. $B$.
\end{repeatconnectednessproposition}

\begin{figure}[ht]
\centering
\includegraphics[scale=1]{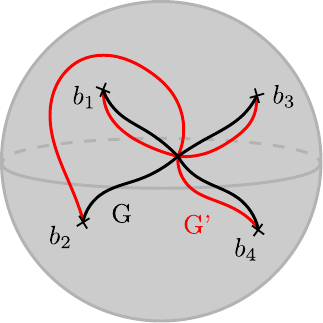}
\caption{$G$ and $G'$ satisfy $\iota(G, G')=0$, but are not isotopic rel. $B$. In particular, the cyclic orderings around the central vertex are different.}
\label{fig:non_intersecting_but_non_isoptic}
\end{figure}

\begin{sloppypar}
The result follows from two lemmas. \Cref{lemma:reducing_intersection_number_with_slide_moves} tells us that there exists a half-edge $h$ so that some number of slide moves of $h$ reduces the intersection number. We apply this lemma repeatedly to find half-edges $h_1, \ldots, h_M$ with $\iota(G_{h_1^\pm, \ldots, h_M^\pm},\, G') = 0$. Once we have removed all intersections, it is not necessarily true that $G_{h_1^\pm, \ldots, h_M^\pm}$ and $G'$ are isotopic \mbox{rel. $B$}; \Cref{fig:non_intersecting_but_non_isoptic} shows a simple counterexample. However, \Cref{lemma:correct_legs_and_edges} tells us that we can always perform some final slide moves to correct this.
\end{sloppypar}

\begin{remark}\label{rk:embspine_and_flip_graph}
We may interpret \Cref{prop:graph_of_multicurve_spines_is_connected} as implying the connectedness of a certain graph $\op{EmbSpine}_{(Y,B)}(\Delta)$: a vertex is an isotopy class of embedded multicurve spine $G \subset Y$ with vertebrae isotopic to $\Delta$. An edge connects the vertices $G$ and $G_{h^+}$, and another connects $G$ and $G_{h^-}$. From this perspective, \Cref{prop:graph_of_multicurve_spines_is_connected} is equivalent to the connectedness of $\op{EmbSpine}_{(Y,B)}(\Delta)$.

With this in mind, \Cref{prop:graph_of_multicurve_spines_is_connected} resembles the result that the \textit{flip graph} $\mathcal{F}(S)$ of a marked surface $S$ is connected. A vertex of the flip graph is also an embedded graph -- specifically, a triangulation of the surface -- and two vertices are connected by an edge if the corresponding graphs differ by a simple transformation, called a \textit{flip} (which swaps the diagonal of a quadrilateral formed by two triangles). In fact, certain flips can be expressed as the composition of two slide moves.
\end{remark}

\begin{lemma}\label{lemma:reducing_intersection_number_with_slide_moves}
Let $\mathscr{G}$ and $\mathscr{G}'$ be multicurve spines. Suppose ${\phi: (Y_{\mathscr{G}}, B) \rightarrow (Y_{\mathscr{G}'}, B)}$ is a homeomorphism satisfying $\phi(\Delta_{\mathscr{G}}) = \Delta_{\mathscr{G}'}$ and $\op{Endpts}(G) = \op{Endpts}(G')$, and suppose $\iota(G, G') > 0$. Then there exists a half-edge $h$ of $\mathscr{G}$ so that 
$$\iota(G_{h^+,\, h^+,\, \ldots,\, h^+},\, G') < \iota(G,\, G') \quad\text{or}\quad \iota(G_{h^-,\, h^-,\, \ldots,\, h^-},\, G') < \iota(G,\, G').$$
That is, some number of anticlockwise or clockwise slide moves of $h$ reduces the intersection number. 
\end{lemma}

\begin{proof}
\begin{sloppypar}
Isotope $G'$ to sit transverse to $G$ and to remove any bigons, so that ${\iota(G, G') = |G \cap G'|}$. Let $t$ be an arc of $G'$ with $\iota(G, t) > 0$. Suppose $t$ starts at a corner of the polygon $Q$ of $G$, and that its first intersection point with $G$ is along the half-edge $h$ of $G$. Replace $h$ with an arc $\overline{h}$ as in \Cref{fig:reduce_intersections}, according to whether $h$ is a marked leg (left), a vertebra half-edge (middle), or a non-leg non-vertebra half-edge (right). This removes the intersection without introducing any new ones, no matter where the remaining arcs of $G'$ sit in the picture. The result $\overline{G} = (G \smallsetminus h) \cup \overline{h}$ is isotopic rel. $\op{Endpts}(G)$ to 
$$G_{\scriptstyle h^+,\, h^+,\, \ldots,\, h^+} \quad\text{or}\quad G_{\scriptstyle h^-,\, h^-,\, \ldots,\, h^-},$$
where we have performed slide moves until the endpoint of $h$ coincides with that of $t$, using clockwise or anticlockwise slide moves as appropriate. 
\qedhere
\end{sloppypar}

\begin{figure}[ht]
\centering
\includegraphics[scale=1]{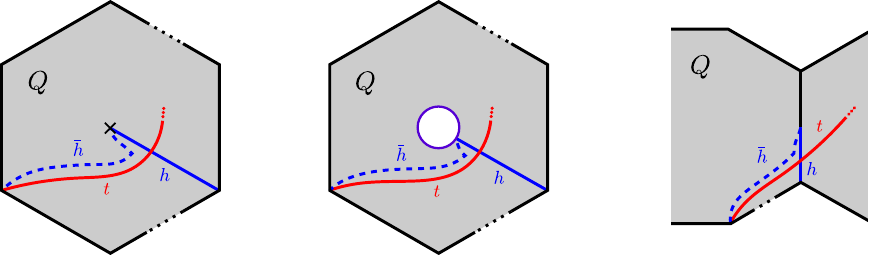}
\caption{We transform $h$ to $\overline{h}$ by repeated slide moves of $h$, reducing the intersection number, for $h$ a marked leg (left), a vertebra half-edge (middle), or a non-leg non-vertebra half-edge (right). The polygon $Q$ is drawn partially glued.}
\label{fig:reduce_intersections}
\end{figure}
\end{proof}

\begin{lemma}\label{lemma:correct_legs_and_edges}
\begin{sloppypar}
Let $\mathscr{G}$ and $\mathscr{G}'$ be multicurve spines. Suppose ${\phi: (Y_{\mathscr{G}}, B) \rightarrow (Y_{\mathscr{G}'}, B)}$ is a homeomorphism satisfying $\phi(\Delta_{\mathscr{G}}) = \Delta_{\mathscr{G}'}$ and $\op{Endpts}(G) = \op{Endpts}(G')$, and suppose ${\iota(G,\, G') = 0}$. Then there exist half-edges $h_1, \ldots, h_N$ so that $G_{h_1^\pm,\, \ldots,\, h_N^\pm}$ and $G'$ are isotopic rel. $\op{Endpts}(G)$ (and thus rel. $B$). 
\end{sloppypar}
\end{lemma}

\begin{proof}
\begin{sloppypar}
Isotope $G'$ to sit transverse to $G$ and to remove any bigons, so that ${\iota(G, G') = |G \cap G'|}$. First, we use slide moves to `correct' the legs. Let $h$, $h'$ be the legs of $G$, $G'$, respectively, to the marked point $b \in B$, and suppose $h$ and $h'$ are not isotopic. Let $Q$ be the polygon on $G$ incident with $b$. Because $\iota(G,G')=0$, $Q$ contains $h'$. Replace $h$ by an arc $\overline{h}$ as in \Cref{fig:correct_arcs} (left). The resulting graph $\overline{G} = (G \smallsetminus h) \cup \overline{h}$ is isotopic rel. $\op{Endpts}(G)$ to
$$G_{\scriptstyle h^+,\, h^+,\, \ldots,\, h^+}.$$ 
Repeat with all non-isotopic pairs of legs $h$, $h'$ to the same marked point. Next, we correct the vertebra half-edges similarly, according to \Cref{fig:correct_arcs} (middle).
\end{sloppypar}

\begin{figure}[ht]
\centering
\includegraphics[scale=1]{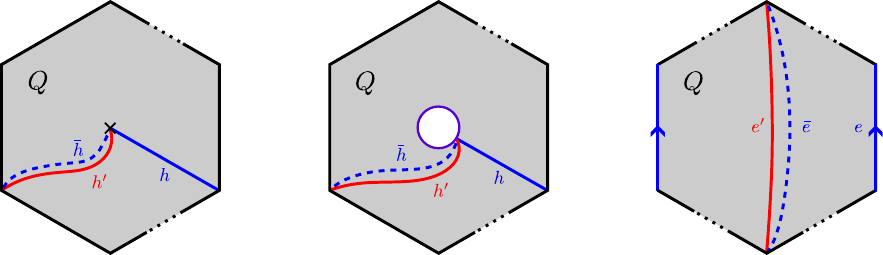}
\caption{If $G$ and $G'$ satisfy $\iota(G,G')=0$ but are not isotopic, then we use slide moves to correct each leg $h$ of $G$ to the corresponding leg of $G'$ (left). Similarly, we correct each vertebra half-edge $h$ (middle) and each edge $e$ (right). The polygon $Q$ is drawn partially glued.}
\label{fig:correct_arcs}
\end{figure}

Finally, we use slide moves to correct the remaining edges. Let $e'$ be an edge of $G'$ that is not isotopic to an edge of $G$ -- if no such edge exists, then $G$ and $G'$ are isotopic. (Two edges of $G$ cannot be isotopic to the same edge of $G'$, or else $G$ has two faces in that component of $Y_{\mathscr{G}} \smallsetminus \Delta_{\mathscr{G}}$, violating the one-face-one-vertex condition.) Suppose $e'$ lies inside a face $Q$ of $G$. There exists an edge $e$ of $G$ so that the two sides of $Q$ that glue to $e$ lie in opposite connected components of $Q \smallsetminus e'$. (If not, then $e'$ cuts this component of $Y_{\mathscr{G}} \smallsetminus \Delta_{\mathscr{G}}$ into two faces, so $G'$ has two faces here, violating the one-face-one-vertex condition.) Replace $e$ with an arc $\overline{e}$, as in \Cref{fig:correct_arcs} (right). The resulting graph $\overline{G} = (G \smallsetminus e) \cup \overline{e}$ is isotopic rel. $\op{Endpts}(G)$ to 
$$G_{\scriptstyle h_1^+,\, \ldots,\, h_1^+,\, h_2^-,\, \ldots,\, h_2^-},$$
where $h_1$, $h_2$ are the two half-edges of $e$.
\end{proof}

The proof of \Cref{prop:graph_of_multicurve_spines_is_connected} now follows.

\begin{sloppypar}
\begin{proof}[Proof of \Cref{prop:graph_of_multicurve_spines_is_connected}]
Suppose $\mathscr{G}$, $\mathscr{G}'$ and $\phi$ are as described. In order to apply the lemmas in this section, we require $\op{Endpts}(G)=\op{Endpts}(G')$. Recall that the endpoints comprise the points marked by $B$, the vertices, and the points of intersection of a vertebra with its vertebra edge. By assumption, the points of $G$ and $G'$ that are marked $b \in B$ coincide. The corresponding vertices of $G$ and $G'$ lie in the same connected component of $Y_{\mathscr{G}} \smallsetminus \Delta_{\mathscr{G}}$, so if they do not coincide, then we may isotope $G$ rel. $B$ (keeping $\Delta_{\mathscr{G}}$ fixed) to correct this, one vertex at a time. For any remaining pairs of corresponding endpoints of $G$ and $G'$, both points lie on the same curve of $\Delta_{\mathscr{G}}$, so if they do not coincide, then we may isotope $G$ rel. $B$ (keeping $\Delta_{\mathscr{G}}$ fixed setwise) to correct this, one endpoint at a time.

Assume that ${\op{Endpts}(G) = \op{Endpts}(G')}$ (without loss of generality, by the previous paragraph). \Cref{lemma:reducing_intersection_number_with_slide_moves} identifies half-edges $h_1, \ldots, h_M$ so that $\iota(G_{h_1^\pm,\, \ldots,\, h_M^\pm}, G') = 0$. \Cref{lemma:correct_legs_and_edges} identifies half-edges $h_{M+1}, \ldots, h_N$ so that $G_{h_1^\pm,\, \ldots,\, h_N^\pm}$ is isotopic to $G'$ rel. $\op{Endpts}(G)$, and thus rel. $B$, as required.
\end{proof}
\end{sloppypar}

\newpage
\section{\texorpdfstring{$P$}{P}-decorated graphs}\label{sec:decorated_graphs}
\noindent Suppose $\mathcal{H}(P)$ is a Hurwitz space with defining portrait $P$, parametrising maps with target genus $g$ arbitrary. Our goal is to describe the strata of $\overline{\mathcal{H}}(P)$. In view of the topological description of the strata of $\overline{\mathcal{H}}(P)$ from \Cref{sec:hurwitz_spaces}, we aim to identify a combinatorial type that encodes a branched cover $f:(X,A) \rightarrow (Y,B)$ with portrait $P$ and a multicurve $\Delta \subset (Y,B)$. With the technology of multicurve spines added to our toolkit, we can now define the \textit{$P$-decorated graph}, which achieves this encoding.

There are two layers of information to a $P$-decorated graph $\mathscr{G}^{\mu, \tau}$. The first is a multicurve spine $\mathscr{G}$: as we have seen, it encodes a multicurve $\Delta \subset (Y,B)$. The second is the \textit{decoration} of every half-edge $h$ by a \textit{monodromy permutation} $\mu(h)$ and every vertebra half-edge $h$ by a \textit{transition permutation} $\tau(h)$. The decoration encodes a branched cover $f: (X,A) \rightarrow (Y,B)$ with portrait $P$.

In the second half of the section, we define \textit{Hurwitz equivalence} of $P$-decorated graphs and show that two $P$-decorated graphs determine the same stratum if and only if they are Hurwitz equivalent.

\subsection{Marked permutations}
Before defining $P$-decorated graphs, it will be useful to introduce \textit{marked permutations}. (This is necessary only for dealing with portraits where the set $A$ of source marks is non-empty.)

\begin{definition}
\begin{sloppypar}
Let $S$ be a finite set. An \textit{$S$-marked permutation} is a pair \mbox{$(\sigma,\, \iota: S \hookrightarrow \op{Cycles}(\sigma))$}, where $\sigma$ is a permutation in some symmetric group $S_d$ and $\iota$ is an injection to the set of disjoint cycles of $\sigma$. Let $\overline{S}_d$ be the set of all marked permutations $(\sigma, \iota)$ with $\sigma \in S_d$.

\textit{Conjugation} of a marked permutation $(\sigma, \iota) \in \overline{S}_d$ by $\tau \in S_d$ is defined as ${\tau \circ (\sigma, \iota) \circ \tau^{-1} := (\tau \circ \sigma \circ \tau^{-1}, \iota')}$, where $\iota'(a) = \tau \circ \iota(a) \circ \tau^{-1}$. Otherwise, when taking products of marked permutations with marked or unmarked permutations, we forget markings.
\end{sloppypar}
\end{definition}

\begin{sloppypar}
We write marked permutations with overset notation, for example ${\overset{a_1}{(1\,2)}(3\,4\,5)\overset{a_2}{(6)}}$. Conjugating this marked permutation by $\tau=(1\,6)$ yields the marked permutation ${\overset{a_1}{(6\,2)}(3\,4\,5)\overset{a_2}{(1)}}$. Precomposing the marked permutation with $\tau=(1\,6)$ yields the unmarked permutation ${(1 \, 6 \, 2)(3 \, 4 \, 5)}$.
\end{sloppypar}

\subsection{\texorpdfstring{\boldmath $P$}{P}-decorated graphs}
A $P$-decorated graph $\mathscr{G}^{\mu, \tau}$ is a multicurve spine $\mathscr{G}$ where each half-edge $h$ has been decorated with a \textit{monodromy permutation} $\mu(h)$ (possibly with some cycles marked) and each vertebra half-edge $h$ has been decorated with a \textit{transition permutation} $\tau(h)$, subject to some combinatorial conditions.

For motivation, the multicurve spine encodes a surface $Y_{\mathscr{G}}$ with a distinguished multicurve $\Delta_{\mathscr{G}}$. The monodromy permutations $\mu(h)$ and the transition permutations $\tau(h)$ encode a branched cover $f: (X,A) \rightarrow (Y_{\mathscr{G}}, B)$ with portrait $P$. Under the branched cover, $\mu(h)$ is the monodromy permutation of a loop $\alpha_h$ associated to $h$, and $\tau(h)$ is the transition permutation (\Cref{def:transition_permutation}) of a path $\beta_h$ associated to $h$. We make this precise (and construct the branched cover) in \Cref{subsec:P_decorated_graphs_to_branched_covers}. Thus, by \Cref{prop:augteich_quotient}, a $P$-decorated graph determines a stratum of $\overline{\mathcal{H}}(P)$.

In diagrams, we write $\mu(h)$ beside $h$. If $h$ is a vertebra half-edge, then we write $\tau(h)$ beside $h$ and distinguish it by underlining it.

\begin{definition}\label{def:decorated_graphs}
\begin{sloppypar}
Let $P = (g, h, d, F: A \rightarrow B, \op{ram}, \op{br})$ be a portrait. A \textit{$P$-decorated graph} $\mathscr{G}^{\mu, \tau}$ is a multicurve spine $\mathscr{G} = (i,j,k: H \rightarrow H)$ in $\op{Spine}_{g,B}$, together with a \textit{monodromy} function $\mu: H \rightarrow \overline{S}_d$ to the set of marked permutations and a \textit{transition} function $\tau: H \rightarrow S_d$ (which is $\op{Id}$ on non-vertebra half-edges), satisfying the following conditions.
\begin{enumerate}[label=(\roman*)]
\item\label{item:P_decorated_graph_product_condition} For each face $(h_1 \, h_2 \, \ldots \, h_k)$ of $\mathscr{G}$, $\,\,\mu(h_k) \circ \ldots \circ \mu(h_2) \circ \mu(h_1) = \op{Id} \in S_d.$

\item\label{item:P_decorated_graph_leg_condition} For each $b \in B$, $\mu(b)$ is an $F^{-1}(b)$-marked permutation with cycle type $\op{br}(b)$, and ${a \in F^{-1}(b)}$ marks a cycle of length $\op{ram}(a)$.

\item\label{item:P_decorated_graph_non_vertebra_edge_condition} For each non-vertebra edge $(h_1 \,\, h_2)$, $\,\,\mu(h_1) = \mu(h_2)^{-1}.$

\item\label{item:P_decorated_graph_vertebra_edge_condition} For each vertebra edge $(h_1\,\, h_2)$, $\,\tau(h_1) = \tau(h_2)^{-1}$ and $$\tau(h_1) \circ \mu(h_1) \circ \tau(h_1)^{-1} = \mu(h_2)^{-1}.$$

\item\label{item:P_decorated_graph_transitivity_condition} Let $\overline{\mathscr{G}}^{\overline{\mu}, \overline{\tau}}$ be the $P$-decorated graph obtained by contracting all vertebra edges (\Cref{subsec:contracting_vertebra_edges_of_P_decorated_graphs}). The subgroup $\langle \overline{\mu}(h) \rangle_{h \in \overline{H}} \leq S_d$ generated by the monodromy permutations acts transitively on $\{1, \ldots, d\}$. 
\end{enumerate}
For $h$ a half-edge, $\mu(h)$ is its \textit{monodromy permutation} and $\tau(h)$ is its \textit{transition permutation}. Two $P$-decorated graphs  $\mathscr{G}^{\mu, \tau}$,  $\mathscr{G}'^{\,\mu', \tau'}$ are \textit{isomorphic} if there is an isomorphism $\alpha$ of multicurve spines from $\mathscr{G}$ to $\mathscr{G}'$ so that $\mu = \mu' \circ \alpha$ and $\tau = \tau' \circ \alpha$. We write $\op{Spine}_{g,B}(P)$ for the set of isomorphism classes of $P$-decorated graphs with multicurve spine in $\op{Spine}_{g,B}$. 
\end{sloppypar}
\end{definition}

\begin{figure}[ht]
\centering
\includegraphics[scale=1]{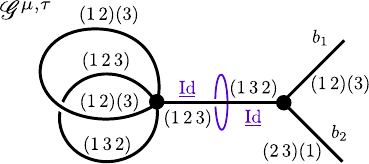}
\caption[$P$-decorated graph example]{A $P$-decorated graph, where $P$ has target genus $g=1$, source genus $h=2$, degree $d=3$, no source marks, target marks $\{b_1, b_2\}$ and branch profiles ${\op{br(b_1)} =\op{br}(b_2) = (2,1)}$. Transition permutations are underlined.}
\label{fig:P_decorated_graph_example}
\end{figure}

An example is shown in \Cref{fig:P_decorated_graph_example}.

\begin{sloppypar}
\end{sloppypar}

\begin{sloppypar}
\begin{remark}\label{rk:P_decorated_graphs_remark}
~
\begin{itemize}
\item In light of \Cref{rk:reading_ribbon_graph_structure}, verifying condition \labelcref{item:P_decorated_graph_product_condition} is straightforward: with $\op{top}(\mathscr{G})$ drawn immersed in the plane, walk a loop around the graph, keeping it on your left. The \textit{outgoing} half-edges hit, in order, form a face of $\mathscr{G}$; their monodromy permutations must multiply to $\op{Id}$.

\item Condition \labelcref{item:P_decorated_graph_transitivity_condition} ensures -- via \Cref{prop:source_connected_iff_monodromy_group_transitive} -- that the branched cover associated to $\mathscr{G}^{\mu, \tau}$ (\Cref{subsec:P_decorated_graphs_to_branched_covers}) has connected source surface. Note that if any $\mu(h)$ is a \mbox{$d$-cycle}, then the condition is automatically met. If we relax this condition, then the resulting combinatorial object encodes a branched cover ${f:(X,A) \rightarrow (Y_{\mathscr{G}}, B)}$ with possibly disconnected source surface (see \cite[Theorem 7.3.2]{cavalieri2016}). Continuing with these combinatorial objects in place of $P$-decorated graphs, we would obtain a description of the strata of $\overline{\mathcal{H}}^{\op{disc}}(P)$ -- the space of \mbox{$(A,B)$-marked} holomorphic maps realising $P$ with possibly disconnected source surface (where the genus of a disconnected surface with component genera $h_1, \ldots, h_n$ is ${h_1 + \ldots + h_n + (1 -n)}$, \cite[Definition 6.1.8]{cavalieri2016}).
\end{itemize}
\end{remark}
\end{sloppypar}

\subsection{\texorpdfstring{\boldmath $P$}{P}-decorated graphs to branched covers}\label{subsec:P_decorated_graphs_to_branched_covers}
\begin{sloppypar}
In \Cref{def:branched_cover_associated_to_P_decorated_graph} we explain how, given a \mbox{$P$-decorated} graph $\mathscr{G}^{\mu, \tau}$, we construct a branched cover to $Y_{\mathscr{G}}$ with portrait $P$. The idea behind the construction is an extension of the `Ikea approach' presented by Cavalieri and Miles \cite{cavalieri2016}. Recall that $Y_{\mathscr{G}} = \bigsqcup_{F} Q_F \,\big/ \sim$ is a union of polygons $Q_F$ (one for each face $F$ of $\mathscr{G}$) glued along their sides by isometries. To construct the source surface $X_{\mathscr{G}}^{\mu, \tau}$, we start with a disjoint union $\bigsqcup_F (Q_F^1 \sqcup \ldots \sqcup Q_F^d)$ of $d$ copies of each polygon $Q_F$, and then interpret the permutations $\mu(h)$ and $\tau(h)$ as instructions for gluing the sides of the $Q_F^i$. The result is a closed oriented surface $X_{\mathscr{G}}^{\mu, \tau}$, and the map taking each $Q_F^i$ to $Q_F$ by the identity descends to a well-defined branched cover $f_{\mathscr{G}}^{\mu, \tau} : (X_{\mathscr{G}}^{\mu, \tau},A) \rightarrow (Y_{\mathscr{G}},B)$ with portrait $P$.

As further motivation before giving the details of the construction, we highlight some special loops and paths on $Y_{\mathscr{G}}$.

\begin{definition} Let $\mathscr{G}$ be a multicurve spine, and define the following paths on $Y_{\mathscr{G}}$.
\begin{itemize}
\item For $h$ a half-edge, its \textit{monodromy loop} $\alpha_h$ follows $h$, starting at the vertex, and continues following $\op{top}(\mathscr{G})$ on its left until it returns to the vertex. (In the notation of \Cref{def:ribbon_surface_with_legs}, $\alpha_h$ is the side $s_h$, oriented going clockwise around its polygon $Q_F$, and perturbed into the interior of $Q_F$.)

\item For $h$ a vertebra half-edge, its \textit{transition path} $\beta_h$ follows $h \cup k(h)$ on its left, from the vertex of $h$ to the vertex of $k(h)$. (In the notation of \Cref{def:ribbon_surface_with_legs}, $\beta_h$ is a small perturbation of $s_{h, \op{out}} \cup s_{k(h), \op{in}}$.)
\end{itemize}
\end{definition}

\begin{figure}[ht]
\centering
\includegraphics[scale=1]{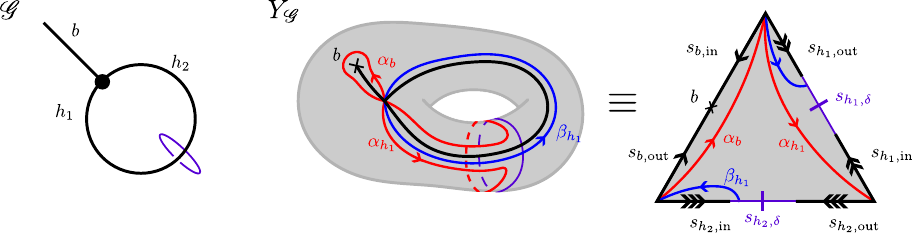}
\caption[Monodromy loops and transition paths on spine surface]{Examples of loops $\alpha_h$ (red) and paths $\beta_h$ (blue) on the spine surface $Y_{\mathscr{G}}$.}
\label{fig:loops_alpha_and_paths_beta}
\end{figure}

Examples are shown in \Cref{fig:loops_alpha_and_paths_beta}. We will build the branched cover $f_{\mathscr{G}}^{\mu, \tau} : X_{\mathscr{G}}^{\mu, \tau} \rightarrow Y_{\mathscr{G}}$ precisely so that the loop $\alpha_h$ has monodromy permutation $\mu(h)$ and the path $\beta_h$ has transition permutation $\tau(h)$. The construction is illustrated in \Cref{fig:decorated_graph_to_branched_cover_construction_example_1,fig:decorated_graph_to_branched_cover_construction_example_2}. 
\end{sloppypar}

\begin{sloppypar}
\begin{definition}\label{def:branched_cover_associated_to_P_decorated_graph}
Let $\mathscr{G}^{\mu, \tau}$ be a $P$-decorated graph. Its \textit{associated branched cover} is
$$f_{\mathscr{G}}^{\mu, \tau}: (X_{\mathscr{G}}^{\mu, \tau},A) \rightarrow (Y_{\mathscr{G}}, B),$$
where $(Y_{\mathscr{G}}, B)$ is the spine surface of $\mathscr{G}$, and $(X_{\mathscr{G}}^{\mu, \tau},A)$ and $f_{\mathscr{G}}^{\mu, \tau}$ are constructed as follows. 
\begin{enumerate}[label=\arabic*.]
\item Let $\widetilde{X}_{\mathscr{G}}^{\mu, \tau} = \bigsqcup_{F} (Q_F^1 \sqcup \ldots \sqcup Q_F^d)$ be a disjoint union of $d$ copies of each polygon $Q_F$, where $F$ ranges over the faces of $\mathscr{G}$. Let $\widetilde{f}_{\mathscr{G}}^{\mu, \tau}: \widetilde{X}_{\mathscr{G}}^{\mu, \tau} \rightarrow Y_{\mathscr{G}}$ be the map that takes each copy $Q_F^i$ to $Q_F$ by the identity.

\item\label{item:choose_labelling_of_preimage_of_corner} For each face $F$ of $\mathscr{G}$, choose some corner of $Q_F$. (Recall that by the one-face-one-vertex condition, all corners of $Q_F$ glue to a single vertex on $Y_{\mathscr{G}}$. Call that vertex $v_F$, or simply $v$ while $F$ is understood.) The corner has $d$ preimages in $\widetilde{X}^{\mu, \tau}_{\mathscr{G}}$. Label them $v_1, \ldots, v_d$, in any order. Suppose $F=(h_1\, \ldots\, h_k)$, and that the chosen corner of $Q_F$ is the one incident with $s_{h_1, \op{out}}$. Going clockwise from the preimage labelled $v_x$, label the next corner $v_{\mu(h_1)(x)}$, then $v_{\mu(h_2)\, \circ \,\mu(h_1)(x)}$, and so on, eventually looping back around to $v_{\mu(h_k) \, \circ \, \ldots \, \circ \, \mu(h_1)(x)} = v_x$ (this follows from condition \labelcref{item:P_decorated_graph_product_condition}). After this step, all corners of $\widetilde{X}_{\mathscr{G}}^{\mu, \tau}$ are labelled. In particular, for any corner of $Q_F$, the $d$ preimages are labelled $v_1, \ldots, v_d$.

\item  Let $s_{h, \op{out}}^{v_x}$, $s_{h, \op{in}}^{v_x} \subset \widetilde{X}_{\mathscr{G}}^{\mu, \tau}$ be the lifts of $s_{h, \op{out}}$, $s_{h, \op{in}} \subset Q_F$, respectively, that are incident with $v_x$. Glue $s_{h, \op{out}}^{v_x} \sim s_{i(h), \op{in}}^{v_x}$ by an orientation-reversing isometry.

\item For each vertebra half-edge $h$, let $s_{h, \delta}^{v_x}$ be the lift of $s_{h, \delta}$ incident with $s_{h, \op{out}}^{v_x}$. (In other words, the lift clockwise from $v_x$.) For each vertebra edge $(h_1 \,\, h_2)$, with $h_1$, $h_2$ incident with vertices $v$, $w$, respectively, glue $s_{h_1, \delta}^{v_x} \sim s_{h_2, \delta}^{w_{y}}$, where ${y= \tau(h_1) \circ \mu(h_1) (x)}$. Set ${{X}_{\mathscr{G}}^{\mu, \tau}:= \widetilde{X}_{\mathscr{G}}^{\mu, \tau}/\sim}$.

\item Suppose $a \in A$ marks the cycle $(i_1 \, i_2 \, \ldots \, i_N)$ of $\mu(b)$. By the previous steps of the construction, there is a preimage of $b$ in ${X}_{\mathscr{G}}^{\mu, \tau}$ connected by arcs (going anticlockwise) to $v_{i_1}, v_{i_2}, \ldots, v_{i_N}$. Label it $a$.
\end{enumerate}

\begin{figure}[ht]
\centering
\includegraphics[scale=1]{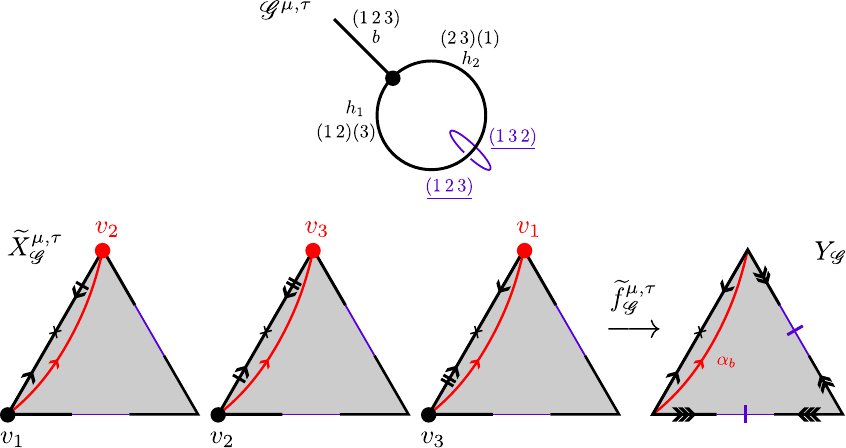}
\caption[Construction of branched cover from $P$-decorated graph]{The multicurve spine $\mathscr{G}$ has one face, $F=(b \,\, h_1 \, h_2)$. To construct the branched cover $f_{\mathscr{G}}^{\mu, \tau}$, we start with $d=3$ disjoint copies of the polygon $Q_F$ and label the preimages of the bottom-left corner $v_1, v_2, v_3$ as shown (black). We label the next set of corners going clockwise (red) precisely so that $\alpha_b$ has monodromy permutation $\mu(b)$. After labelling all corners in $\widetilde{X}_{\mathscr{G}}^{\mu, \tau}$, there is a unique way to lift the side gluings of $Q_F$ (black arrows) to ensure that all the corners labelled $v_x$ glue to a single point of $X_{\mathscr{G}}^{\mu, \tau}$.}
\label{fig:decorated_graph_to_branched_cover_construction_example_1}
\end{figure}

\begin{figure}[ht]
\centering
\includegraphics[scale=1]{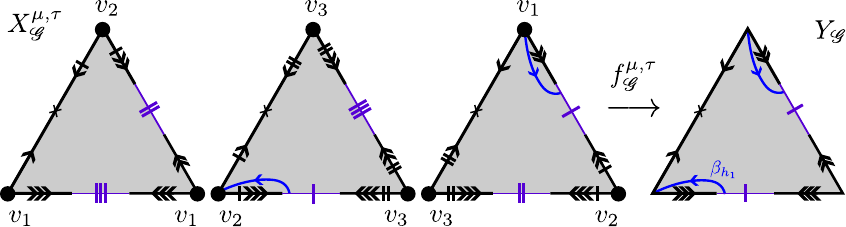}
\caption[Construction of branched cover from $P$-decorated graph]{To complete the construction of $f_{\mathscr{G}}^{\mu, \tau}$, we glue the sides of $\widetilde{X}_{\mathscr{G}}^{\mu, \tau}$ precisely so that $\alpha_h$ has monodromy permutation $\mu(h)$ and $\beta_h$ has transition permutation $\tau(h)$. For example, $\beta_{h_1}$ (blue) lifts to a path from $v_1$ to $v_2$, as prescribed by $\tau(h_1) = (1\,2\,3)$. }
\label{fig:decorated_graph_to_branched_cover_construction_example_2}
\end{figure}

With these gluings, $\widetilde{f}_{\mathscr{G}}^{\mu, \tau}$ descends to a well-defined map $f_{\mathscr{G}}^{\mu, \tau}: (X_{\mathscr{G}}^{\mu, \tau},A) \rightarrow (Y_{\mathscr{G}},B)$. 
\end{definition}
\end{sloppypar}

\begin{lemma}
If $\mathscr{G}^{\mu, \tau}$ is a $P$-decorated graph, then
$$f_{\mathscr{G}}^{\mu, \tau}: (X_{\mathscr{G}}^{\mu, \tau},A) \rightarrow (Y_{\mathscr{G}}, B)$$
is an $(A,B)$-marked branched cover with portrait $P$.
\end{lemma}

\begin{proof}
Condition \labelcref{item:P_decorated_graph_product_condition} ensures that the construction is well defined. Because the gluings in $\widetilde{X}_{\mathscr{G}}^{\mu, \tau}$ are lifts of the gluings of the $Q_F$, the map $\widetilde{f}_{\mathscr{G}}^{\mu, \tau}$ descends to a well-defined map $f_{\mathscr{G}}^{\mu, \tau}: X_{\mathscr{G}}^{\mu, \tau} \rightarrow Y_{\mathscr{G}}$.

The map is a degree-$d$ branched cover: it becomes an honest degree-$d$ covering map when we remove $\op{Endpts}(\op{top}(\mathscr{G}))$ (which, recall from \Cref{subsec:connectedness_proof_notation}, contains (1) the vertices of $\op{top}(\mathscr{G})$, (2) the points of $B$ and (3) the intersection points of a vertebra with its vertebra edge) and (4) the midpoints of non-vertebra edges. This is because, away from this finite set, the points of $X_{\mathscr{G}}^{\mu, \tau}$ are interior points of polygons (mapping homeomorphically to interior points of polygons of $Y_{\mathscr{G}}$), or points at which precisely two sides of polygons are glued (mapping homeomorphically to points at which precisely two sides of polygons of $Y_{\mathscr{G}}$ are glued).

We claim that the only branch points among (1)-(4) are in $B$, and that $b \in B$ has branch profile $\op{br}_{f_{\mathscr{G}}^{\mu, \tau}}(b) = \op{br}(b)$ as prescribed by the portrait. We also claim that $f_{\mathscr{G}}^{\mu, \tau}|_A=F$ and that $a \in A$ has ramification $\op{ram}_{f_{\mathscr{G}}^{\mu, \tau}}(a) = \op{ram}(a)$. Our main tool here is \Cref{prop:keyhole_loop_monodromy}, which relates the monodromy of a keyhole loop about a point and the branching above that point.

\begin{enumerate}[label=(\arabic*)]
\item A vertex $v$ of $\op{top}(\mathscr{G})$ has precisely $d$ preimages, labelled $v_1, \ldots, v_d$, and so is not a branch point.

\begin{sloppypar}
\item For each $b \in B$, $\alpha_b$ is a keyhole loop with monodromy permutation $\mu(b)$ (with respect to the labelling of the preimage $\{v_1,\ldots, v_d\}$). By Condition \labelcref{item:P_decorated_graph_leg_condition}, $\mu(b)$ has cycle type $\op{br}(b)$, so by \Cref{prop:keyhole_loop_monodromy}, $b$ has branch profile ${\op{br}_{f_{\mathscr{G}}^{\mu, \tau}}(b) = \op{br}(b)}$. By construction, $f_{\mathscr{G}}^{\mu, \tau}|_A = F: A\rightarrow B$, and $a \in A$ has ramification ${\op{ram}_{f_{\mathscr{G}}^{\mu, \tau}}(a) = \op{ram}(a)}$.
\end{sloppypar}

\item If $h_1 \cup h_2$ is a vertebra edge, then the loop $\beta_{h_2} \cdot \beta_{h_1}$ (concatenating right-to-left) is a keyhole loop for the intersection point. Its monodromy permutation is $\tau(h_2) \circ \tau(h_1)$, which by Condition \labelcref{item:P_decorated_graph_vertebra_edge_condition} is $\op{Id}$.

\item If $h_1 \cup h_2$ is a non-vertebra edge, then the loop $\alpha_{h_2} \cdot \alpha_{h_1}$ is a keyhole loop for its midpoint. Its monodromy permutation is $\mu(h_2) \circ \mu(h_1)$, which by Condition \labelcref{item:P_decorated_graph_non_vertebra_edge_condition} is $\op{Id}$. 
\end{enumerate}

\begin{sloppypar}
We will see in \Cref{subsec:contracting_vertebra_edges_of_P_decorated_graphs} that contracting all vertebra edges leaves us with a $B$-marked multicurve spine $\overline{\mathscr{G}}$ whose loops $\alpha_h$ generate the fundamental group ${\pi_1(Y_{\overline{\mathscr{G}}} \smallsetminus B) \cong \pi_1(Y_{\mathscr{G}} \smallsetminus B)}$ and so the monodromy permutations $\overline{\mu}(h)$ generate the monodromy group $\op{Mon}_{f_{\mathscr{G}}^{\mu, \tau}}$. Condition \labelcref{item:P_decorated_graph_transitivity_condition} plus \Cref{prop:source_connected_iff_monodromy_group_transitive} then ensure that $X_{\mathscr{G}}^{\mu, \tau}$ is connected. By the Riemann--Hurwitz formula satisfied by $P$, the genus of $X_{\mathscr{G}}^{\mu, \tau}$ is $h$. Thus, the portrait induced by $f_{\mathscr{G}}^{\mu, \tau}$ is \mbox{$P(f_{\mathscr{G}}^{\mu, \tau}) = P$}.
\qedhere
\end{sloppypar}
\end{proof}

\subsection{Hurwitz equivalence of \texorpdfstring{\boldmath $P$}{P}-decorated graphs}\label{subsec:Hurwitz_equivalence_of_P_decorated_graphs}
\begin{sloppypar}
Let $\mathscr{G}^{\mu, \tau}$ be a $P$-decorated graph. In general, there are many other $P$-decorated graphs $\mathscr{G}'^{\,\,\mu', \tau'}$ that yield the same stratum of $\overline{\mathcal{H}}(P)$ as $\mathscr{G}^{\mu, \tau}$, because the associated branched covers $f_{\mathscr{G}}^{\mu,\tau}$ and $f_{\mathscr{G}'}^{\mu', \tau'}$ are topologically equivalent via homeomorphisms $\phi$, $\widetilde{\phi}$ satisfying \mbox{$\phi(\Delta_{\mathscr{G}}) = \Delta_{\mathscr{G}'}$}. 
\end{sloppypar}

\begin{sloppypar}
One transformation of $\mathscr{G}^{\mu, \tau}$ that preserves the topological picture is a \textit{local conjugation}, which amounts to choosing a different labelling of $v_1, \ldots, v_d$ in \Cref{def:branched_cover_associated_to_P_decorated_graph}. Another is a \textit{slide move (of $P$-decorated graphs)}: given a half-edge $h$ of $\mathscr{G}$, a slide move at $h$ transforms the multicurve spine by a slide move (of multicurve spines) to $\mathscr{G}_h$, and updates $\mu$ and $\tau$ appropriately. We now define these two transformations, and declare that two \mbox{$P$-decorated} graphs are \textit{Hurwitz equivalent} if there is a sequence of local conjugations and slide moves transforming one to the other.
\end{sloppypar}

\begin{definition}\label{def:local_conjugations_of_P_decorated_graphs}
\begin{sloppypar}
Suppose $\mathscr{G}^{\mu, \tau} \in \op{Spine}_{g,B}(P)$ is a $P$-decorated graph. Let $v$ be a vertex of $\mathscr{G}$ and let $\sigma \in S_d$. We define $(\mathscr{G}^{\mu,\tau})^{(\sigma, v)} := \mathscr{G}^{\mu', \tau'}$ to be the \textit{local conjugation} of $\mathscr{G}^{\mu, \tau}$ by $\sigma$ at $v$, where $\mu'$ and $\tau'$ are defined as follows. 
\begin{itemize}
\item For all half-edges $h$ incident with $v$, set $\mu'(h) = \sigma \circ \mu(h) \circ \sigma^{-1}$. For all other half-edges $h$, set $\mu'(h) = \mu(h)$.

\item For every vertebra edge $(h_1\,\,h_2)$: if both $h_1$ and $h_2$ are incident with $v$, then set ${\tau'(h_1) = \sigma \circ \tau(h_1) \circ \sigma^{-1}}$ and $\tau'(h_2) = \sigma \circ \tau(h_2) \circ \sigma^{-1}$. If only $h_1$ is incident with $v$, then set $\tau'(h_1) = \tau(h_1) \circ \sigma^{-1}$ and $\tau'(h_2) = \sigma \circ \tau(h_2)$. For all other half-edges $h$, set ${\tau'(h) = \tau(h)}$.
\end{itemize}
\end{sloppypar}
\end{definition}

\begin{figure}[ht]
\centering
\includegraphics[scale=1]{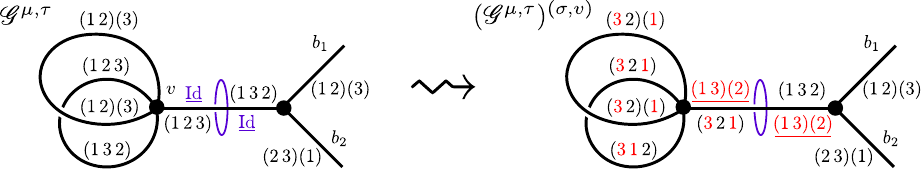}
\caption[Local conjugation of a $P$-decorated graph]{A local conjugation of $\mathscr{G}^{\mu, \tau}$ at the left vertex $v$ by \mbox{$\sigma=(13)(2)$} yields the $P$-decorated graph $(\mathscr{G}^{\mu, \tau})^{(\sigma, v)}$.}
\label{fig:local_conjugation_example}
\end{figure}

\begin{sloppypar}
The formulas describe precisely how the monodromy permutation of $\alpha_h$ and the transition permutation of $\beta_h$ change when the preimages $v_1, \ldots, v_d$ are relabelled to $v_{\sigma(1)}, \ldots, v_{\sigma(d)}$ in \Cref{def:branched_cover_associated_to_P_decorated_graph}. It is straightforward to check that a local conjugation yields a \mbox{$P$-decorated} graph. See \Cref{fig:local_conjugation_example} for an example.
\end{sloppypar}

\begin{definition}\label{def:slide_moves_of_P_decorated_graphs}
Let $\mathscr{G}^{\mu, \tau} \in \op{Spine}_{g,B}(P)$ be a $P$-decorated graph, and $h$ a half-edge. We say that the $P$-decorated graph $(\mathscr{G}^{\mu, \tau})_h := (\mathscr{G}_h)^{\mu_h, \tau_h}$ is obtained by an \textit{anticlockwise slide move (of $P$-decorated graphs)} at $h$, where $\mathscr{G}_h$ is the multicurve spine obtained from $\mathscr{G}$ by an anticlockwise slide move (of multicurve spines) at $h$, and $\mu_h$ and $\tau_h$ are defined as follows. First set $\mu_h = \mu$ and $\tau_h = \tau$, and then
\begin{itemize}
\item precompose $\mu_h(h)$ by $\mu(j(h))^{-1}$ and postcompose $\mu_h(k \circ i(h))$ by $\mu(j(h))$, and

\item precompose $\tau_h(h)$ by $\mu(j(h))^{-1}$ and postcompose $\tau_h(k(h))$ by $\mu(j(h))$.
\end{itemize}
\end{definition}

\begin{figure}[ht]
\centering
\includegraphics[scale=1]{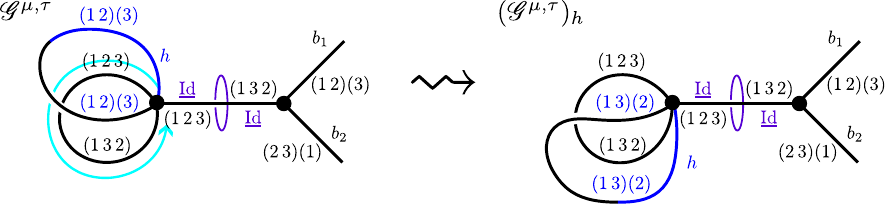}
\caption[Slide move of $P$-decorated graph]{A slide move of $\mathscr{G}^{\mu, \tau}$ at the half-edge $h$ yields the $P$-decorated graph $(\mathscr{G}^{\mu, \tau})_h$.}
\label{fig:slide_move_of_P_decorated_graphs_example}
\end{figure}

The formulas describe precisely how the monodromy permutation of $\alpha_l$ and the transition permutation of $\beta_l$ under $f_{\mathscr{G}}^{\mu, \tau}$ change when we perform an embedded slide move at $h$. Again, it is straightforward to check that the result of a slide move is a $P$-decorated graph. See \Cref{fig:slide_move_of_P_decorated_graphs_example} for an example. Clockwise slide moves are defined similarly.

We define \textit{Hurwitz equivalence} to be the equivalence relation on $\op{Spine}_{g,B}(P)$ generated by local conjugations and slide moves.

\begin{definition}\label{def:hurwitz_equivalence_of_P_decorated_graphs}
Two $P$-decorated graphs $\mathscr{G}^{\mu, \tau}$ and $\mathscr{G}'^{\,\,\mu', \tau'}$ are \textit{Hurwitz equivalent} if there exists a sequence of local conjugations and slide moves transforming $\mathscr{G}^{\mu, \tau}$ to a $P$-decorated graph isomorphic to $\mathscr{G}'^{\,\,\mu', \tau'}$. We set $\op{Stab}_{g,B}(P) := \op{Spine}_{g,B}(P)/ \sim$ to be the set of Hurwitz equivalence classes of $P$-decorated graphs. 
\end{definition}

As mentioned, if we transform $\mathscr{G}^{\mu, \tau}$ by a local conjugation or a slide move, then the resulting $P$-decorated graph encodes the same topological picture. That is the content of the following proposition.

\begin{sloppypar}
\begin{proposition}\label{prop:hurwitz_equivalent_P_decorated_graphs_give_topologically_equivalent_branched_covers_and_multicurves}
Suppose $\mathscr{G}^{\mu, \tau}$ and $\mathscr{G}'^{\,\,\mu', \tau'}$ are Hurwitz equivalent $P$-decorated graphs. Then $f_{\mathscr{G}}^{\mu, \tau}$ and $f_{\mathscr{G}'}^{\mu', \tau'}$ are topologically equivalent via homeomorphisms $\phi, \widetilde{\phi}$ such that ${\phi(\Delta_{\mathscr{G}}) = \Delta_{\mathscr{G}'}}$. 
\end{proposition}
\end{sloppypar}

\begin{proof}
\begin{sloppypar}
Suppose first that $\mathscr{G}'^{\,\mu', \tau'}$ is isomorphic to a local conjugation of $\mathscr{G}^{\mu, \tau}$ by $\sigma \in S_d$ at vertex $v$. The two multicurve spines are isomorphic; let $\phi: Y_{\mathscr{G}} \rightarrow Y_{\mathscr{G}'}$ be the induced homeomorphism taking $\op{top}(\mathscr{G})$ to $\op{top}(\mathscr{G}')$. In particular, $\phi(\Delta_{\mathscr{G}}) = \Delta_{\mathscr{G}'}$. Suppose $Q_F$ is the polygon whose corners glue to the vertex $v$ on $Y_{\mathscr{G}}$ (in the notation of \Cref{def:ribbon_surface_with_legs}). Let ${\widetilde{\Phi}: \widetilde{X}_{\mathscr{G}}^{\mu, \tau} \rightarrow \widetilde{X}_{\mathscr{G}'}^{\,\mu', \tau'}}$ be the map that permutes the $d$ copies of $Q_F$ according to $\sigma$ (taking corner $v_x$ to corner $v_{\sigma(x)}$) and fixes the remaining polygons (taking corner $w_y$ to corner $w_y$). We defined local conjugation precisely so that $\widetilde{\Phi}$ descends to a map ${\widetilde{\phi}: (X_{\mathscr{G}}^{\mu, \tau},A) \rightarrow (X_{\mathscr{G}'}^{\,\mu', \tau'},A)}$. 
\end{sloppypar}

\begin{sloppypar}
Suppose next that $\mathscr{G}'^{\,\mu', \tau'}$ is isomorphic to a slide move $(\mathscr{G}_h)^{\mu_h, \tau_h}$ of $\mathscr{G}^{\mu, \tau}$ at half-edge $h$. Let ${\phi=\phi_h: Y_{\mathscr{G}} \rightarrow Y_{\mathscr{G}'} \cong Y_{\mathscr{G}_h}}$ be the homeomorphism induced by the slide move (\Cref{def:slide_moves_of_multicurve_spines}, \Cref{fig:slide_move_homeomorphism_all_cases}). In particular, $\phi(\Delta_{\mathscr{G}}) = \Delta_{\mathscr{G}'}$. We defined $\mu_h$ and $\tau_h$ precisely so that $\phi_h$ lifts to a homeomorphism $\widetilde{\phi}_h$, as shown in \Cref{fig:lift_of_slide_move_homeomorphism} for the case that $h$ is a non-leg non-vertebra half-edge. For example, going clockwise around the polygon of $X_{\mathscr{G}'}^{\mu', \tau'}$ in \Cref{fig:lift_of_slide_move_homeomorphism} from $v_x$ (along $j(h)$), we hit $v_{\mu'(j(h))(x)} = v_{\mu(j(h))(x)}$, then $v_{\mu'(h)(\mu(j(h))(x))} = v_{\mu(h)(x)}$. This matches the labellings of the corners of $X_{\mathscr{G}'}^{\mu', \tau'}$ as defined in \Cref{def:branched_cover_associated_to_P_decorated_graph}. The other cases are similar. 
\end{sloppypar}

\begin{figure}[ht]
\centering
\includegraphics[scale=1]{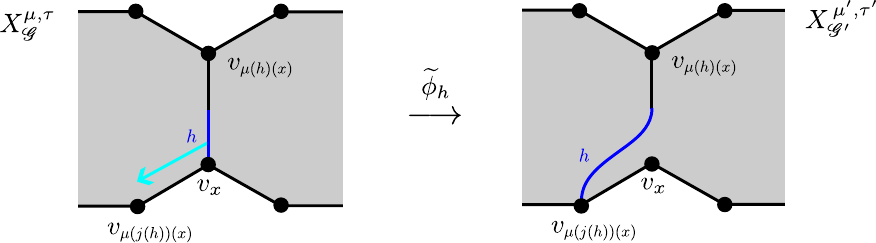}
\caption[Lift of homeomorphism induced by slide move of $P$-decorated graphs]{If $\mathscr{G}'^{\,\mu', \tau'}$ is obtained by a slide move of $\mathscr{G}^{\mu, \tau}$ at the non-leg non-vertebra half-edge $h$, then the homeomorphism $\phi_h$ lifts to a homeomorphism $\widetilde{\phi}_h$.}
\label{fig:lift_of_slide_move_homeomorphism}
\end{figure}

If $\mathscr{G}'^{\,\mu', \tau'}$ is isomorphic to a \textit{sequence} of local conjugations and slide moves of $\mathscr{G}^{\mu, \tau}$, then we let $\phi$ and $\widetilde{\phi}$ be the appropriate compositions of the homeomorphisms just described. 
\end{proof}

The converse is also true.

\begin{proposition}\label{prop:topologically_equivalent_branched_covers_and_multicurves_give_hurwitz_equivalent_P_decorated_graphs}
Let $\mathscr{G}^{\mu, \tau}$ and $\mathscr{G}'^{\,\,\mu', \tau'}$ be $P$-decorated graphs, and suppose $f_{\mathscr{G}}^{\mu, \tau}$ and $f_{\mathscr{G}'}^{\mu', \tau'}$ are topologically equivalent via homeomorphisms $\phi, \widetilde{\phi}$ satisfying $\phi(\Delta_{\mathscr{G}}) = \Delta_{\mathscr{G}'}$. Then $\mathscr{G}^{\mu, \tau}$ and $\mathscr{G}'^{\,\mu', \tau'}$ are Hurwitz equivalent. 
\end{proposition}

\begin{proof}
\begin{sloppypar}
By \Cref{prop:graph_of_multicurve_spines_is_connected}, there exist half-edges $h_1, \ldots, h_k$ for which \mbox{$G_{h_1^\pm,\, \ldots,\, h_k^\pm} :={\phi_{h_1^\pm,\, \ldots,\, h_k^\pm}^{-1}(\op{top}(\mathscr{G}_{h_1^\pm,\, \ldots,\, h_k^\pm}))}$} is isotopic to $G':=\phi^{-1}(\op{top}(\mathscr{G}'))$ on $Y_{\mathscr{G}}$ \mbox{rel. $B$}. Transforming $Y_{\mathscr{G}}$ by $\phi_{h_1^\pm,\, \ldots,\, h_k^\pm}$ (which lifts by the previous proposition), we may assume that $G$ is isotopic to $G'$ rel. $B$, and by following with an isotopy rel. $B$, that $G=G'$. In particular, $\mathscr{G}$ and $\mathscr{G}'$ are isomorphic as multicurve spines.

For every vertex $v$, if $\widetilde{\phi}$ does not take $v_i \in X_{\mathscr{G}}^{\mu, \tau}$ to $v_i \in X_{\mathscr{G}'}^{\mu', \tau'}$, then perform a local conjugation of $\mathscr{G}^{\mu, \tau}$ at $v$ to correct this. We argue that $\mathscr{G}^{\mu, \tau}$ and $\mathscr{G}'^{\,\mu', \tau'}$ are now equal. For every vertex $v$, the homeomorphism $\widetilde{\phi}$ now preserves the labellings of the two preimages $(f_{\mathscr{G}}^{\mu, \tau})^{-1}(v)$, $(f_{\mathscr{G}'}^{\mu', \tau'})^{-1}(v)$ as $v_1, \ldots, v_d$. Because $\widetilde{\phi}$ also lifts $\phi$, the (marked) monodromy permutation of $\alpha_h$ under $f_{\mathscr{G}}^{\mu, \tau}$ is equal to its (marked) monodromy permutation under $f_{\mathscr{G}'}^{\,\mu', \tau'}$. These marked monodromy permutations are $\mu(h)$ and $\mu'(h)$, respectively, so $\mu(h) = \mu'(h)$. Replacing $\alpha_h$ with $\beta_h$ gives us $\tau(h) = \tau'(h)$. 
\qedhere
\end{sloppypar}
\end{proof}

\subsection{Contracting vertebra edges of \texorpdfstring{\boldmath $P$}{P}-decorated graphs}\label{subsec:contracting_vertebra_edges_of_P_decorated_graphs}
Let $\mathscr{G}^{\mu, \tau}$ be a $P$-decorated graph. We now define a notion of contraction for $P$-decorated graphs based on contraction of multicurve spines (\Cref{def:contracting_vertebra_edge_of_multicurve_spine}).

\begin{definition}\label{def:contraction_of_P_decorated_graphs}
Let $\mathscr{G}^{\mu, \tau}$ be a $P$-decorated graph with $H$ its set of half-edges, and let $e=(h_1\, h_2)$ be a vertebra edge of $\mathscr{G}$. The \textit{contraction} of $\mathscr{G}^{\mu, \tau}$ along $e$ is the $P$-decorated graph $(\mathscr{G}^{\mu, \tau})/e := (\mathscr{G}/e)^{\,\,\mu', \tau'}$, where $\mathscr{G}/e$ is the contraction of $\mathscr{G}$ along $e$, and $\mu', \tau'$ are defined according to the following two cases.
\begin{enumerate}[label={(\roman*)}]
\item\label{item:contracting_non_loop_vertebra_edge_of_P_decorated_graph} Suppose $e$ is not a loop. If $\tau(h_1), \tau(h_2) \neq \op{Id}$, then perform a local conjugation at the vertex of $h_1$ by $\tau(h_1)$, so that $\tau(h_1) = \tau(h_2) = \op{Id}$. Set $H' = H \smallsetminus \{h_1, h_2\}$, $\mu' = \mu|_{H'}$ and $\tau' =  \tau|_{H'}$.

\item\label{item:contracting_loop_vertebra_edge_of_P_decorated_graph} If $e$ is a loop, then $\mathscr{G}/e$ has extra half-edges $l,l'$. Set 
$$\mu'(h_1) = \tau(h_1),\,\,\,\,\, \mu'(h_2) = \tau(h_2),\,\,\,\,\, \mu'(l) = \mu(h_1), \,\,\,\,\, \mu'(l') = \mu(h_1)^{-1},$$
and
$$\tau'(h_1) = \tau'(h_2) = \tau'(l) = \tau'(l') = \op{Id}.$$
For all other half-edges $h$, set $\mu'(h) = \mu(h)$ and $\tau'(h) = \tau(h)$. 
\end{enumerate}
\end{definition}

\begin{figure}[ht]
\centering
\includegraphics[scale=1]{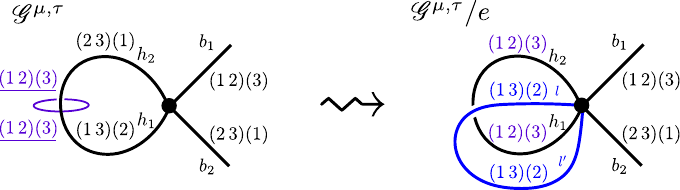}
\caption[Contraction of a $P$-decorated graph]{Contracting the vertebra edge $e=(h_1\,h_2)$ according to case \labelcref{item:contracting_loop_vertebra_edge_of_P_decorated_graph} yields the $P$-decorated graph $\mathscr{G}^{\mu, \tau}/e$.}
\label{fig:P_decorated_graph_contraction_example}
\end{figure}

It is straightforward to check that the contraction of a $P$-decorated graph along a vertebra edge is again a $P$-decorated graph. As in \Cref{def:contracting_vertebra_edge_of_multicurve_spine}, the choice of ordering of $h_1, h_2$ matters, but a different choice yields a Hurwitz equivalent $P$-decorated graph. An example is shown in \Cref{fig:P_decorated_graph_contraction_example}.

To conclude the section, we observe that contraction of $P$-decorated graphs descends to a well-defined notion of contraction for their Hurwitz equivalence classes.

\begin{proposition}
Suppose $\mathscr{G}_1^{\mu_1, \tau_1}$ and $\mathscr{G}_2^{\mu_2, \tau_2}$ are Hurwitz equivalent $P$-decorated graphs. Let $e_1$ be a vertebra edge of $\mathscr{G}_1$, and let $e_2$ be the corresponding vertebra edge of $\mathscr{G}_2$ (under a sequence of slide moves for which $\mathscr{G}_1$ is isomorphic to $\mathscr{G}_2$). Then $\mathscr{G}_1^{\mu_1, \tau_1}/e_1$ and $\mathscr{G}_2^{\mu_2, \tau_2}/e_2$ are Hurwitz equivalent. 
\end{proposition}

\begin{proof}
If a local conjugation of $\mathscr{G}_1^{\mu_1, \tau_1}$ is isomorphic to $\mathscr{G}_2^{\mu_2, \tau_2}$, then a local conjugation of $\mathscr{G}_1^{\mu_1, \tau_1}/e$ is isomorphic to $\mathscr{G}_2^{\mu_2, \tau_2}/e$. If a slide move of $\mathscr{G}_1^{\mu_1, \tau_1}$ at $h$ is isomorphic to $\mathscr{G}_2^{\mu_2, \tau_2}$, then a slide move (or possibly a sequence of slide moves) of $\mathscr{G}_1^{\mu_1, \tau_1}/e$ is isomorphic to $\mathscr{G}_2^{\mu_2, \tau_2}/e$.
\end{proof}

We conclude with the corresponding topological statement, which follows immediately from \Cref{prop:hurwitz_equivalent_P_decorated_graphs_give_topologically_equivalent_branched_covers_and_multicurves,prop:topologically_equivalent_branched_covers_and_multicurves_give_hurwitz_equivalent_P_decorated_graphs}.

\begin{proposition}\label{prop:contraction_of_Hurwitz_equivalence_classes_and_topological_equivalence}
The Hurwitz equivalence class $[\mathscr{G}'^{\,\mu', \tau'}]$ contracts to the Hurwitz equivalence class $[\mathscr{G}^{\,\mu, \tau}]$ if and only if $f_{\mathscr{G}}^{\mu, \tau}$ and $f_{\mathscr{G}'}^{\mu', \tau'}$ are topologically equivalent via homeomorphisms $\phi: (Y_{\mathscr{G}},B) \rightarrow (Y_{\mathscr{G}'}, B)$, $\widetilde{\phi}: (X_{\mathscr{G}}^{\mu,\tau}, A) \rightarrow (X_{\mathscr{G}'}^{\mu', \tau'},A)$ satisfying $\phi(\Delta_{\mathscr{G}}) \subset \Delta_{\mathscr{G}'}$. 
\end{proposition}

\begin{remark}\label{rk:P_decorated_trees_to_P_decorated_graphs}
For $P$ a portrait with target genus $g=0$, the author has previously introduced a combinatorial type describing the strata of $\overline{\mathcal{H}}(P)$: the $P$-decorated \textit{tree}, up to an analogous notion of Hurwitz equivalence \cite{glynn2025boundary}. We may convert a $P$-decorated tree to a $P$-decorated graph by declaring all its edges to be vertebra edges and setting all transition permutations to $\op{Id}$. It follows from a straightforward argument that the set of Hurwitz equivalence classes of $P$-decorated trees is in bijection with the set of Hurwitz equivalence classes of $P$-decorated graphs. 
\end{remark}

\newpage
\section{Proof of \texorpdfstring{\Cref{thm:main_theorem}}{main theorem}}\label{sec:proof_of_main_theorem}
\begin{sloppypar}
\noindent In this section, we prove the bijection of \Cref{thm:main_theorem}. Throughout, fix a portrait ${P=(g,h,d,F:A \rightarrow B,\op{ram},\op{br})}$ and let $\mathcal{H}(P)$ be the associated Hurwitz space. Recall that a branched cover ${f: (X,A) \rightarrow (Y,B)}$ with portrait $P$ together with a multicurve $\Delta$ on $(Y,B)$ determines a stratum $\alpha_f(\Delta)$ of $\overline{\mathcal{H}}(P)$ (\Cref{def:function_from_multicurves_to_strata}). 
\end{sloppypar}

\begin{definition}
Define
\begin{align*}
\overline{\alpha}_P: \op{Stab}_{g,B}(P) &\longrightarrow \op{Strata}(\overline{\mathcal{H}}(P))\\
[\mathscr{G}^{\mu, \tau}] &\longmapsto \alpha_{f_{\mathscr{G}}^{\mu, \tau}}(\Delta_{\mathscr{G}}),
\end{align*}
where $[\mathscr{G}^{\mu, \tau}]$ is a Hurwitz equivalence class of $P$-decorated graphs.
\end{definition}

\begin{proposition}\label{prop:alphaP_well_defined_and_injective}
The function $\overline{\alpha}_P$ is well defined and injective.
\end{proposition}

\begin{proof}
\Cref{prop:relating_the_bijections_to_strata_of_H} implies that $\alpha_{f_{\mathscr{G}}^{\mu, \tau}}(\Delta_{\mathscr{G}}) = \alpha_{f_{\mathscr{G}'}^{\mu', \tau'}}(\Delta_{\mathscr{G}'})$ if and only if $f_{\mathscr{G}}^{\mu, \tau}$ and $f_{\mathscr{G}'}^{\mu', \tau'}$ are topologically equivalent via homeomorphisms $\phi$, $\widetilde{\phi}$ satisfying $\phi(\Delta_{\mathscr{G}}) = \Delta_{\mathscr{G}'}$. With this in mind, \Cref{prop:hurwitz_equivalent_P_decorated_graphs_give_topologically_equivalent_branched_covers_and_multicurves} implies that $\overline{\alpha}_P$ is well defined and \Cref{prop:topologically_equivalent_branched_covers_and_multicurves_give_hurwitz_equivalent_P_decorated_graphs} implies that $\overline{\alpha}_P$ is injective.
\end{proof}

\begin{proposition}\label{prop:alphaP_surjective}
The function $\overline{\alpha}_P$ is surjective.
\end{proposition}

\begin{proof}
By \Cref{prop:augteich_quotient}, every stratum of $\overline{\mathcal{H}}(P)$ can be written $\alpha_f(\Delta)$ for some branched cover $f: (X,A) \rightarrow (Y,B)$ with portrait $P$ and some multicurve $\Delta$ on $(Y,B)$. We use $f$ and $\Delta$ to construct a $P$-decorated graph $\mathscr{G}^{\mu, \tau}$ for which $f_{\mathscr{G}}^{\mu, \tau}$ and $f$ are topologically equivalent via homeomorphisms $\phi, \widetilde{\phi}$ satisfying $\phi(\Delta_{\mathscr{G}}) = \Delta$. Then, by \Cref{prop:relating_the_bijections_to_strata_of_H}, 
$$\overline{\alpha}_P([\mathscr{G}^{\mu, \tau}]) := \alpha_{f_{\mathscr{G}}^{\mu, \tau}}(\Delta_{\mathscr{G}}) = \alpha_f(\Delta).$$

First, we construct an embedded multicurve spine $G$ on $(Y,B)$ with vertebrae $\Delta$. Start with $G = \Delta$ and add disjoint subsets iteratively as follows. 
\begin{itemize}
\item  For each connected component $C$ of $Y \smallsetminus \Delta$, add a vertex $v_C$ in the interior of $C$. 
\item For each curve $\delta \in \Delta$, let $C$ and $C'$ be the connected components incident with $\delta$ (possibly $C=C'$). Add an arc (a vertebra edge) from $v_C$ to $v_{C'}$ that intersects $\Delta$ at a single point of $\delta$. 
\item For each marked point $b \in B$ in the component $C$, add an arc from $v_C$ to $b$.
\item If $Y \smallsetminus G$ is not already a union of disks, then add non-disconnecting and disjoint embedded loops at the vertices of $G$ until this is the case. 
\end{itemize}
$Y \smallsetminus G$ is a union of polygons glued along their sides -- one polygon $Q_C$ for each connected component $C$, with the corners of $Q_C$ gluing to $v_C$. Let $\mathscr{G} = (i,j,k: H \rightarrow H)$ record the combinatorial structure of $G$, as in \Cref{def:multicurve_spine}. Observe that $\mathscr{G}$ is a multicurve spine. We obtain a homeomorphism $\phi: Y_{\mathscr{G}} \rightarrow Y$ by taking polygons to polygons (in a manner respecting the gluings).

For each vertex $v \in G$, label its preimage $f^{-1}(v) = \{v_1, \ldots, v_d\}$. Set $\mu(h)$ to be the monodromy permutation induced by $\phi(\alpha_h)$, and set $\tau(h)$ to be the transition permutation induced by $\phi(\beta_h)$, with respect to this labelling. The preimage $f^{-1}(\op{int}(Q_C))$ is a union of $d$ copies of $\op{int}(Q_C)$ (because $f$ is a covering map here, and a degree-$d$ cover of a disk is $d$ disjoint copies of the disk). Thus, $X$ is a union of $d$ copies of each $Q_C$, and their sides are glued according to $\mu(h)$, $\tau(h)$. The polygons of $X_{\mathscr{G}}^{\mu, \tau}$ are also glued according to $\mu(h)$, $\tau(h)$ by definition. Thus, $\phi$ lifts to a homeomorphism $\widetilde{\phi}: X_{\mathscr{G}}^{\mu, \tau} \rightarrow X$.

Finally, we show that $\mathscr{G}^{\mu, \tau}$ is indeed a $P$-decorated graph. If $(h_1\, \ldots \, h_k)$ is a face of $\mathscr{G}$, then the concatenation $\alpha_{h_k} \cdot \ldots \cdot \alpha_{h_1}$ can be isotoped to a point of $Q_F$, so its monodromy permutation $\mu(h_k) \circ \ldots \circ \mu(h_1)$ is $\op{Id}$ and Condition \labelcref{item:P_decorated_graph_product_condition} is satisfied. The maps $f_{\mathscr{G}}^{\mu, \tau}$ and $f$ induce the same portrait $P$ because they are topologically equivalent. It follows from \Cref{prop:keyhole_loop_monodromy} that conditions \labelcref{item:P_decorated_graph_leg_condition,item:P_decorated_graph_non_vertebra_edge_condition,item:P_decorated_graph_vertebra_edge_condition} are satisfied. The surface $X_{\mathscr{G}}^{\mu, \tau}$ is connected because $X$ is connected; condition \labelcref{item:P_decorated_graph_transitivity_condition} then follows from \Cref{prop:source_connected_iff_monodromy_group_transitive}.
\end{proof}

The main theorem now follows.

\begin{sloppypar}
\begin{repeatmaintheorem}
Let $\mathcal{H}(P)$ be the Hurwitz space with defining portrait $P$. The function
$$\overline{\alpha}_P: \op{Stab}_{g,B}(P) \longrightarrow \op{Strata}(\overline{\mathcal{H}}(P))$$
is a bijection, where $g$ is the target genus and $B$ is the target mark set of $P$. Furthermore, the closure of $\overline{\alpha}_P([\mathscr{G}^{\mu, \tau}])$ contains $\overline{\alpha}_P([\mathscr{G}'^{\,\mu', \tau'}])$ if and only if $[\mathscr{G}'^{\,\mu', \tau'}]$ contracts along vertebra edges to $[\mathscr{G}^{\mu, \tau}]$.
\end{repeatmaintheorem}
\end{sloppypar}

\begin{proof}
\Cref{prop:alphaP_well_defined_and_injective,prop:alphaP_surjective} establish that $\overline{\alpha}_P$ is a bijection. Recall from \Cref{prop:containment_of_strata_in_H_topological_statement} that the closure of the stratum $\alpha_{f_{\mathscr{G}}^{\mu, \tau}}(\Delta_{\mathscr{G}})$ contains the stratum $\alpha_{f_{\mathscr{G}'}^{\mu', \tau'}}(\Delta_{\mathscr{G}'})$ if and only if $f_{\mathscr{G}}^{\mu, \tau}$ and $f_{\mathscr{G}'}^{\mu', \tau'}$ are topologically equivalent via $\phi$, $\widetilde{\phi}$ satisfying $\phi(\Delta_{\mathscr{G}}) \subset \Delta_{\mathscr{G}'}$, and thus (by \Cref{prop:contraction_of_Hurwitz_equivalence_classes_and_topological_equivalence}) if and only if $[\mathscr{G}'^{\,\mu', \tau'}]$ contracts along vertebra edges to $[\mathscr{G}^{\mu, \tau}]$.
\end{proof}

\newpage
\section{Tropical Hurwitz space}\label{sec:tropical_hurwitz_space}
\begin{sloppypar}
\noindent In this section, for $\mathcal{H}(P)$ a Hurwitz space, we apply our description of the stratification of $\overline{\mathcal{H}}(P)$ to tropical geometry. As the inclusion of the complement of a normal crossings divisor in a smooth Deligne--Mumford stack, the inclusion ${\mathcal{H}(P) \subset \overline{\mathcal{H}}(P)}$ is a toroidal embedding of Deligne--Mumford stacks\footnote{Strictly speaking, we work with $\overline{\mathcal{H}}(P)$ as the complex orbifold associated to the smooth Deligne--Mumford stack, but the stratifications of the orbifold and stack are the same and we may apply the results of \cite{abramovich2015tropicalization}.}. In this setting, Abramovich, Caporaso and Payne interpret the \textit{skeleton} $\overline{\Sigma}(\overline{\mathcal{H}}(P))$ as the tropicalisation of $\overline{\mathcal{H}}(P)$. The skeleton is a \textit{generalised extended cone complex} \cite[Section 2]{abramovich2015tropicalization} that lives inside the \textit{Berkovich analytification} $\overline{\mathcal{H}}(P)^{\op{an}}$ as the image of a canonically defined retraction map $p_{\overline{\mathcal{H}}(P)}: \overline{\mathcal{H}}(P)^{\op{an}} \rightarrow \overline{\mathcal{H}}(P)^{\op{an}}$. 
\end{sloppypar}

Abramovich, Caporaso and Payne develop tools for studying the skeleta of toroidal embeddings of Deligne--Mumford stacks, extending work of Thuillier \cite{thuillier2007geometrie}. In particular, they provide a decomposition of the skeleton in terms of the stratification \cite[Proposition 6.2.6]{abramovich2015tropicalization}.

We begin the section by constructing a generalised extended cone complex $\overline{\mathcal{H}}(P)^{\op{trop}}$ using $P$-decorated graphs. We then use the decomposition result to show that it is isomorphic to the skeleton $\overline{\Sigma}(\overline{\mathcal{H}}(P))$.

Afterwards, we make a connection between $\overline{\mathcal{H}}(P)^{\op{trop}}$ and the moduli space of \textit{tropical admissible covers} $\overline{\mathcal{H}}(P)^{\op{trop}}_{\op{CMR}}$ studied by Cavalieri, Markwig and Ranganathan \cite{cavalieri2016tropicalizing}.

\subsection{Tropical Hurwitz space}
We construct $\overline{\mathcal{H}}(P)^{\op{trop}}$ as a colimit of a diagram of cones and cone morphisms. This is analogous to the construction of $\overline{\mathcal{M}}_{g,n}^{\op{trop}}$ (\Cref{subsec:tropicalising_moduli_space}), with stable graphs replaced by $P$-decorated graphs.

\begin{definition}
Let $\mathscr{G}^{\mu, \tau}$ be a $P$-decorated graph. Its associated \textit{extended cone} is
$$\overline{\sigma}_{\mathscr{G}^{\mu, \tau}} := (\mathbb{R}_{\geq 0} \cup \{\infty\})^{\op{VE}(\mathscr{G})},$$ 
where $\op{VE}(\mathscr{G})$ is the set of vertebra edges of $\mathscr{G}$, together with the standard integer lattice.
\end{definition}

For the rest of this section, as in \Cref{subsec:tropicalising_moduli_space}, \textit{cone} means \textit{extended cone with integral structure}. Note that $\overline{\sigma}_{\mathscr{G}^{\mu, \tau}}$ is naturally identified with the cone $\overline{\sigma}_{\mathscr{G}^{\op{stab}}}$ from that section (where $\mathscr{G}^{\op{stab}}$ is the stable graph associated to $\mathscr{G}$), since $\mathscr{G}^{\op{stab}}$ forgets the non-vertebra edges of $\mathscr{G}$. An isomorphism, slide move or local conjugation induces an isomorphism of the associated cones. (In addition, a slide move or local conjugation induces the identity map on $\overline{\sigma}_{\mathscr{G}^{\op{stab}}}$.) A contraction (along vertebra edges) of $P$-decorated graphs induces a face inclusion of the associated cones, in the reverse direction. We define $\overline{\mathcal{H}}(P)^{\op{trop}}$ as the gluing of all cones $\overline{\sigma}_{\mathscr{G}^{\mu, \tau}}$ along all such morphisms.

\begin{definition}
Let $\mathcal{H}(P)$ be the Hurwitz space with defining portrait $P$. The \textit{tropical Hurwitz space} is the colimit
$$\overline{\mathcal{H}}(P)^{\op{trop}} := \underset{\longrightarrow}{\lim}\,\, \overline{\sigma}_{\mathscr{G}^{\mu, \tau}},$$
where $\mathscr{G}^{\mu, \tau}$ ranges over all $P$-decorated graphs and the cone morphisms are induced by isomorphisms, slide moves, local conjugations and contractions of $P$-decorated graphs. 
\end{definition}

Just as for $\overline{\mathcal{M}}_{g,n}^{\op{trop}}$, the tropical Hurwitz space $\overline{\mathcal{H}}(P)^{\op{trop}}$ is not in general an extended cone complex but rather a \textit{generalised} extended cone complex; certain self-gluings of cones are induced by the colimit. In particular, consider the following subgroup $H_{\mathscr{G}^{\mu, \tau}}$ of $\op{Aut}(\overline{\sigma}_{\mathscr{G}^{\mu, \tau}})$.

\begin{definition}\label{def:induced_automorphisms_of_combinatorial_admissible_cover}
\begin{sloppypar}
Let $\mathscr{G}^{\mu, \tau}$ be a $P$-decorated graph, and let $f: (X, A) \rightarrow (Y,B) \supset \Delta$ be its associated branched cover and multicurve. If ${\phi:(Y,B) \rightarrow (Y,B)}$ is a liftable homeomorphism preserving $\Delta$ setwise (but not necessarily taking each curve to itself), then it induces an automorphism of $\op{dual}_{(Y,B)}(\Delta) = \mathscr{G}^{\op{stab}}$. The corresponding cone automorphism 
$$\alpha_{\phi}: \overline{\sigma}_{\mathscr{G}^{\op{stab}}} \equiv \overline{\sigma}_{\mathscr{G}^{\mu, \tau}} \longrightarrow \overline{\sigma}_{\mathscr{G}^{\mu, \tau}}$$
of $\overline{\sigma}_{\mathscr{G}^{\mu, \tau}}$ is called a \textit{realisable automorphism}. Set $H_{\mathscr{G}^{\mu, \tau}}$ to be the subgroup of $\op{Aut}(\overline{\sigma}_{\mathscr{G}^{\mu, \tau}})$ consisting of realisable automorphisms. 
\end{sloppypar}
\end{definition}

\begin{proposition}\label{prop:decomposition_of_tropical_Hurwitz_space}
Let $\mathcal{H}(P)$ be the Hurwitz space with defining portrait $P$. The tropical Hurwitz space decomposes as 
$$\overline{\mathcal{H}}(P)^{\op{trop}} = \bigsqcup_{[\mathscr{G}^{\mu, \tau}] \in \op{Stab}_{g,B}(P)} \overline{\sigma}_{\mathscr{G}^{\mu, \tau}}^\circ / H_{\mathscr{G}^{\mu, \tau}},$$
where $\overline{\sigma}_{\mathscr{G}^{\mu, \tau}}^\circ$ is the relative interior of the cone $\overline{\sigma}_{\mathscr{G}^{\mu, \tau}}$ and containment of faces is given by contraction of Hurwitz equivalence classes of $P$-decorated graphs.
\end{proposition}

\begin{proof}
\begin{sloppypar}
Consider the diagram of cones and morphisms with one cone $\overline{\sigma}_{\mathscr{G}^{\mu, \tau}}$ for each \textit{Hurwitz equivalence class} ${[\mathscr{G}^{\mu, \tau}] \in \op{Stab}_{g,B}(P)}$, and cone morphisms  given by automorphisms in $H_{\mathscr{G}^{\mu, \tau}}$ or induced by contractions of $P$-decorated graphs. We claim that this diagram is a \textit{reduced diagram} for $\overline{\mathcal{H}}(P)^{\op{trop}}$ \cite[Section 2.6]{abramovich2015tropicalization}. Indeed, we chose one representative for each isomorphism class of cone in $\overline{\mathcal{H}}(P)^{\op{trop}}$. A sequence of isomorphisms, slide moves and local conjugations of $P$-decorated graphs induces an automorphism in $H_{\mathscr{G}^{\mu, \tau}}$ by \Cref{prop:hurwitz_equivalent_P_decorated_graphs_give_topologically_equivalent_branched_covers_and_multicurves}. Also, by \Cref{prop:topologically_equivalent_branched_covers_and_multicurves_give_hurwitz_equivalent_P_decorated_graphs}, every automorphism in $H_{\mathscr{G}^{\mu, \tau}}$ arises in this way.
\qedhere
\end{sloppypar}
\end{proof}

\subsection{The skeleton of the compactification}\label{subsec:the_skeleton_of_Hurwitz_space}
As with $\overline{\Sigma}(\overline{\mathcal{M}}_{g,n})$ (\Cref{subsec:tropicalising_moduli_space}), the skeleton $\overline{\Sigma}(\overline{\mathcal{H}}(P))$ decomposes by \cite[Proposition 6.2.6]{abramovich2015tropicalization} as 
\begin{equation}\label{eq:decomposition_of_skeleton_result}
\overline{\Sigma}(\overline{\mathcal{H}}(P)) \cong \bigsqcup_{W \in \op{Strata}(\overline{\mathcal{H}}(P))} \overline{\sigma}_{W}^\circ / H_W, 
\end{equation}
where $\overline{\sigma}_{W}$ is the cone associated to the stratum $W$ and $H_W \leq \op{Aut}(\overline{\sigma}_{W})$ is the \textit{stratum monodromy group}. Containment of faces is given by containment of closures of strata.

The cone $\overline{\sigma}_W$ and the monodromy group $H_W$ have the following interpretation. Let $W$ be the stratum determined by the $P$-decorated graph $\mathscr{G}^{\mu, \tau}$, and let $w$ be a point of $W$. Suppose $\pi_{\op{tgt}}(w)$ is a nodal marking of a nodal Riemann surface $\mathcal{Y}$. Label the nodes $y_1, \ldots, y_s$. Let $W_1, \ldots, W_s$ be the loci in a neighbourhood of $w$ where the $i$th node of the target persists. $W_i$ is a branch of a boundary divisor. The cone $\overline{\sigma}_W$ is identified with the $s$-dimensional cone $\prod_{i=1}^s (\mathbb{R}_{\geq 0} \cup \{\infty\})$. Because the nodes of $\mathcal{Y}$ are in bijection with the edges of $\mathscr{G}^{\op{stab}}$, there is an identification $\overline{\sigma}_W \equiv \overline{\sigma}_{\mathscr{G}^{\op{stab}}} \equiv \overline{\sigma}_{\mathscr{G}^{\mu, \tau}}$.

Some $W_i$ may belong to the same divisor, and walking a loop in $W$ based at $w$ may permute the labelling of the $W_i$. This induces an action of $\pi_1^{\op{et}}(W,w)$ on $\overline{\sigma}_W$. The monodromy group $H_W$ is defined as the image of the action in $\op{Aut}(\overline{\sigma}_W)$. We now show that $H_W$ is the group $H_{\mathscr{G}^{\mu, \tau}}$ defined in the previous section.

\begin{proposition}\label{prop:monodromy_group_of_stratum}
\begin{sloppypar}
Let $\mathscr{G}^{\mu, \tau}$ be a $P$-decorated graph. The monodromy group of the stratum of $\overline{\mathcal{H}}(P)$ indexed by $[\mathscr{G}^{\mu, \tau}] \in \op{Stab}_{g,B}(P)$ is $H_{\mathscr{G}^{\mu, \tau}} \leq \op{Aut}(\overline{\sigma}_{\mathscr{G}^{\mu, \tau}})$. 
\end{sloppypar}
\end{proposition}

\begin{proof}
\begin{sloppypar}
Let $W$ be the stratum. As in \cite[Proposition 7.2.1]{abramovich2015tropicalization}, we construct a Galois cover of $W$ that trivialises the monodromy of the stratum and has Galois group $H_{\mathscr{G}^{\mu, \tau}}$. It follows that the monodromy group of the stratum is $H_W = H_{\mathscr{G}^{\mu, \tau}}$.

Let $f:(X,A) \rightarrow (Y,B) \supset\Delta$ be the branched cover and multicurve associated to $\mathscr{G}^{\mu, \tau}$. Define $\op{LMod}_f^{\Delta} \leq \op{LMod}_f$ to be the subgroup fixing $\Delta$ setwise (but not necessarily taking each curve to itself), and define $\op{LMod}_f^{\Delta, \op{eltwise}} \leq \op{LMod}_f$ to be the subgroup fixing $\Delta$ elementwise (taking each curve to itself). Let $\overline{\mathcal{T}}^\Delta_{(Y,B)}$ be the stratum of augmented Teichm\"uller space indexed by the multicurve $\Delta$. By \Cref{prop:augteich_quotient}, $W \cong \overline{\mathcal{T}}_{(Y,B)}^\Delta/ \op{LMod}_f^{\Delta}$. The desired Galois cover is 
$$\overline{\mathcal{T}}^\Delta_{(Y,B)} / \op{LMod}_f^{\Delta,\op{eltwise}} \longrightarrow \overline{\mathcal{T}}_{(Y,B)}^\Delta/ \op{LMod}_f^{\Delta} \cong W,$$
with Galois group $\op{LMod}_f^{\Delta}/ \op{LMod}_f^{\Delta, \op{eltwise}} \cong H_{\mathscr{G}^{\mu, \tau}}$. 
\qedhere
\end{sloppypar}
\end{proof}

The isomorphism to the skeleton now follows from \Cref{thm:main_theorem} and the decomposition formula \labelcref{eq:decomposition_of_skeleton_result}.
\begin{repeatcorollarytropicalhurwitzspacedescription} 
Let $\mathcal{H}(P)$ be the Hurwitz space with defining portrait $P$. Then 
$$\overline{\mathcal{H}}(P)^{\op{trop}} \cong \overline{\Sigma}(\overline{\mathcal{H}}(P))$$
as generalised extended cone complexes with integral structure.
\end{repeatcorollarytropicalhurwitzspacedescription}

\subsection{Connection to combinatorial admissible covers}
We now explain the connection between $P$-decorated graphs and \textit{combinatorial admissible covers}, and between the tropical Hurwitz space $\overline{\mathcal{H}}(P)^{\op{trop}}$ and the moduli space of \textit{tropical admissible covers} $\overline{\mathcal{H}}(P)^{\op{trop}}_{\op{CMR}}$ \cite{cavalieri2016tropicalizing, caporaso2014gonality}.

\begin{definition}\label{def:combinatorial_admissible_cover}
\begin{sloppypar}
A \textit{combinatorial admissible cover} is a morphism of marked graphs \mbox{$\Theta: \widetilde{\mathscr{G}} \rightarrow \mathscr{G}$}, with $\mathscr{G}$ stable, together with a labelling of the edges and legs of $\widetilde{\mathscr{G}}$ by positive-integer \textit{expansion factors}, satisfying a \textit{harmonicity} condition \cite[Section 2.2.1]{cavalieri2016tropicalizing}. An \textit{automorphism} of $\Theta$ consists of automorphisms of the source graph and target graph (preserving expansion factors and markings) commuting with $\Theta$. 
\end{sloppypar}
\end{definition}

\begin{figure}[ht]
\centering
\includegraphics[scale=1]{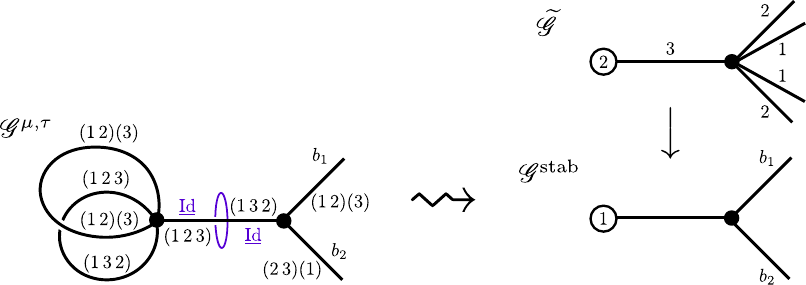}
\caption[Combinatorial admissible cover induced by a $P$-decorated graph]{The combinatorial admissible cover associated to $\mathscr{G}^{\mu, \tau}$ is \mbox{$\Theta_{\mathscr{G}}^{\mu, \tau}: \widetilde{\mathscr{G}} \rightarrow \mathscr{G}^{\op{stab}}$}, with expansion factors shown.}
\label{fig:P_decorated_graph_to_combinatorial_admissible_cover_example}
\end{figure}

\Cref{fig:P_decorated_graph_to_combinatorial_admissible_cover_example} (right) shows an example. We omit the harmonicity condition, as the combinatorial admissible covers we encounter in this section all arise from $P$-decorated graphs (as described in \Cref{def:combinatorial_admissible_cover_from_P_decorated_graph}) and thus automatically satisfy the harmonicity condition.

Just as a tropical curve is a metrisation of a stable graph (\Cref{subsec:tropicalising_moduli_space}), a tropical admissible cover is a certain metrisation of a combinatorial admissible cover.

\begin{definition}\label{def:tropical_admissible_cover}
A \textit{tropical admissible cover} $\Theta: (\widetilde{\mathscr{G}}, \widetilde{\ell}) \rightarrow (\mathscr{G}, \ell)$ is a combinatorial admissible cover $\Theta: \widetilde{\mathscr{G}} \rightarrow \mathscr{G}$ together with metrisations $\widetilde{\ell}, \ell$ of the source and target respectively so that if edge $e$ maps to edge $\Theta(e)$ with expansion factor $c_e$, then $c_e \cdot \widetilde{\ell}(e) = \ell(\Theta(e))$. An isomorphism is an isomorphism of the underlying combinatorial admissible covers that preserves the metrisations. 
\end{definition}

\subsubsection{The moduli space of tropical admissible covers}\label{subsubsec:moduli_space_of_tropical_admissible_covers}
\begin{definition}
Let $\Theta: \widetilde{\mathscr{G}} \rightarrow \mathscr{G}$ be a combinatorial admissible cover. Its \textit{associated extended cone} is
$$\overline{\sigma}_{\Theta}:= (\mathbb{R}_{\geq 0} \cup \{\infty\})^{E(\mathscr{G})}.$$
\end{definition}

Given a combinatorial admissible cover $\Theta: \widetilde{\mathscr{G}} \rightarrow \mathscr{G}$ and a metrisation $\ell$ of $\mathscr{G}$, there is a unique metrisation $\widetilde{\ell}$ of $\widetilde{\mathscr{G}}$ for which $\Theta: (\widetilde{\mathscr{G}}, \widetilde{\ell}) \rightarrow (\mathscr{G}, \ell)$ is a tropical admissible cover \cite[Lemma 17]{cavalieri2016tropicalizing}. The metrisation $\widetilde{\ell}$ is defined by the equations $c_e \cdot \widetilde{\ell}(e) = \ell(\Theta(e))$, $e \in E(\widetilde{\mathscr{G}})$. The tropical admissible cover associated to the point $(x_e)_{e \in E(\mathscr{G})}$ of the cone $\overline{\sigma}_{\Theta}$ is $\Theta: (\widetilde{\mathscr{G}}, \widetilde{\ell}) \rightarrow (\mathscr{G}, \ell)$, where the target lengths are given by $\ell(e) = L(e)\, x_e$, with $L(e)$ the least common multiple of the expansion factors on edges mapping under $\Theta$ to $e$. The factor $L(e)$ comes from examining the target (branch) map in local coordinates \cite[Section 5.4]{cavalieri2016tropicalizing}.

An isomorphism of combinatorial admissible covers induces an isomorphism of cones, and a contraction of combinatorial admissible covers (meaning simultaneous contraction of edges of the target and their preimage edges in the source) induces a face inclusion of cones. The moduli space of tropical admissible covers is constructed analogously to the moduli space of tropical curves, with the caveat that we only consider \textit{realisable} combinatorial admissible covers $\Theta$, meaning the ones that actually arise from strata of $\overline{\mathcal{H}}(P)$ (in the sense of \Cref{def:combinatorial_admissible_cover_from_P_decorated_graph}). Isomorphisms and contractions of combinatorial admissible covers preserve realisability.

\begin{definition}\label{def:moduli_space_of_tropical_admissible_covers}
\textnormal{\textbf{\cite[Section 3.2.5]{cavalieri2016tropicalizing}}} The \textit{moduli space of tropical admissible covers} is the colimit
$$\overline{\mathcal{H}}(P)^{\op{trop}}_{\op{CMR}} := \underset{\rightarrow}{\lim}\, \overline{\sigma}_{\Theta},$$
where $\Theta$ ranges over the realisable combinatorial admissible covers of $\overline{\mathcal{H}}(P)$, and cone morphisms are induced by isomorphisms and contractions of combinatorial admissible covers.
\end{definition}

$\overline{\mathcal{H}}(P)^{\op{trop}}_{\op{CMR}}$ is a generalised extended cone complex that decomposes as 
\begin{equation}\label{eq:decomposition_of_moduli_space_of_tropical_admissible_covers}
\overline{\mathcal{H}}(P)^{\op{trop}}_{\op{CMR}} = \bigsqcup \overline{\sigma}_{\Theta}^\circ / \op{Aut}(\Theta),
\end{equation}
where the disjoint union takes one combinatorial admissible cover $\Theta$ in each isomorphism class of realisable combinatorial admissible covers, and containment of faces is given by contraction of combinatorial admissible covers \cite[Section 4.2.3]{cavalieri2016tropicalizing}.

\subsubsection{Combinatorial admissible covers from \texorpdfstring{$P$}{P}-decorated graphs}\label{subsec:combinatorial_admissible_covers_from_P_decorated_graphs}
\begin{sloppypar}
A $P$-decorated graph $\mathscr{G}^{\mu, \tau}$, via its associated branched cover, determines a combinatorial admissible cover $\Theta_{\mathscr{G}}^{\mu, \tau}$. 
\end{sloppypar}

\begin{definition}\label{def:combinatorial_admissible_cover_from_P_decorated_graph}
Let $\mathscr{G}^{\mu, \tau}$ be a $P$-decorated graph. Its \textit{combinatorial admissible cover} is
$$\Theta_{\mathscr{G}}^{\mu, \tau}: \op{dual}_{(X,f^{-1}(B))}(f^{-1}(\Delta)) \longrightarrow \op{dual}_{(Y,B)}(\Delta),$$
where $f: (X,A) \rightarrow (Y,B) \supset \Delta$ are the branched cover and multicurve, determined by $\mathscr{G}^{\mu, \tau}$, and each edge (resp. leg) of the source graph is labelled by the local degree of $f$ at the corresponding curve of $f^{-1}(\Delta)$ (resp. point of $f^{-1}(B)$). 
\end{definition}

Note that $\op{dual}_{(Y,B)}(\Delta)$ is the stable graph $\mathscr{G}^{\op{stab}}$ (\Cref{def:stable_graph_of_multicurve_spine}). It follows from \Cref{prop:hurwitz_equivalent_P_decorated_graphs_give_topologically_equivalent_branched_covers_and_multicurves,prop:topologically_equivalent_branched_covers_and_multicurves_give_hurwitz_equivalent_P_decorated_graphs} that Hurwitz equivalent $P$-decorated graphs induce isomorphic combinatorial admissible covers. As in \cite[Section 7.2]{glynn2025boundary}, there is also a purely combinatorial algorithm for constructing $\Theta_{\mathscr{G}}^{\mu, \tau}$ from $\mathscr{G}^{\mu, \tau}$.

We now define a morphism of cones from $\overline{\sigma}_{\mathscr{G}^{\mu, \tau}}$ to $\overline{\sigma}_{\Theta_{\mathscr{G}}^{\mu, \tau}}$. These morphisms induce a morphism from the tropical Hurwitz space to the moduli space of tropical admissible covers.

\begin{definition}\label{def:morphism_Htrop_to_HtropCMR}
Let $\mathscr{G}^{\mu, \tau}$ be a $P$-decorated graph. Define
$$\op{forget}: \overline{\mathcal{H}}(P)^{\op{trop}} \longrightarrow \overline{\mathcal{H}}(P)^{\op{trop}}_{\op{CMR}}$$
to be the morphism of generalised cone complexes induced by taking $\overline{\sigma}_{\mathscr{G}^{\mu, \tau}}$ to $\overline{\sigma}_{\Theta_{\mathscr{G}}^{\mu, \tau}}$ by the identity. 
\end{definition}

An element of $H_{\mathscr{G}^{\mu, \tau}}$ acts naturally on $\overline{\sigma}_{\Theta_{\mathscr{G}}^{\mu, \tau}}$. It follows that the morphism of generalised extended cone complexes is well defined and takes $\overline{\sigma}_{\mathscr{G}^{\mu, \tau}} / H_{\mathscr{G}^{\mu, \tau}}$ (from \Cref{prop:decomposition_of_tropical_Hurwitz_space}) surjectively to $\overline{\sigma}_{\Theta_{\mathscr{G}}^{\mu, \tau}} / \op{Aut}(\Theta_{\mathscr{G}}^{\mu, \tau})$ (from \labelcref{eq:decomposition_of_moduli_space_of_tropical_admissible_covers}).

\begin{remark}\label{rk:non_realised_automorphisms_of_combinatorial_admissible_cover}
We emphasise that not every automorphism of a combinatorial admissible cover $\Theta_{\mathscr{G}}^{\mu,\tau}$ is realisable. Consider the $P$-decorated graph in \Cref{fig:non_realisable_automorphism_for_P_decorated_graph} (left). Its combinatorial admissible cover (right) has an automorphism $\alpha$ given by reflection in the vertical line. However, there is no liftable homeomorphism that induces this automorphism: such a homeomorphism would induce a topological equivalence between the two component maps $f_1:(X_1, A_1) \rightarrow (Y_1, B_1)$, $f_2: (X_2, A_2) \rightarrow (Y_2, B_2)$ (obtained from $f: (X,A) \rightarrow (Y,B) \supset \Delta$, the branched cover and multicurve associated to $\mathscr{G}^{\mu, \tau}$, by pinching each curve of $\Delta$ and $f^{-1}(\Delta)$ to a node and then separating into two points), but it can be verified by examining their monodromy permutations that $f_1$ and $f_2$ are not topologically equivalent. In general, an automorphism of  $\Theta_{\mathscr{G}}^{\mu, \tau}$ cannot be induced by a liftable homeomorphism if it exchanges vertices of $\mathscr{G}^{\op{stab}}$ whose component maps are not topologically equivalent.

Just as it is essential to consider only the combinatorial admissible covers that arise topologically in describing the skeleton, it is essential to consider only the \textit{automorphisms} of combinatorial admissible covers that arise topologically.

\begin{figure}[ht]
\centering
\includegraphics[scale=1]{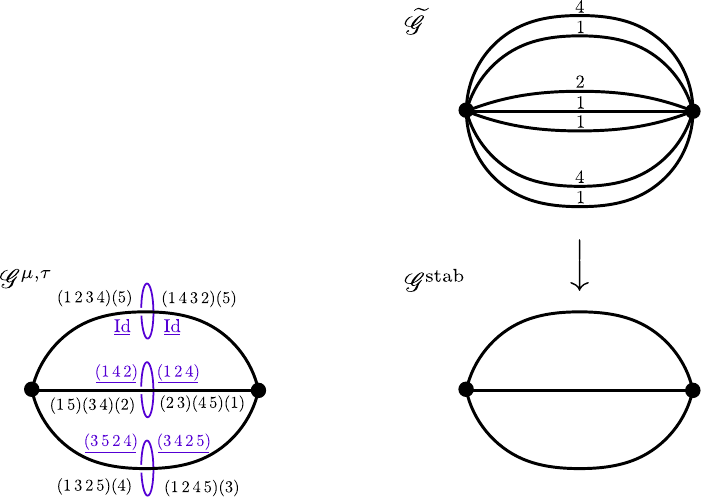}
\caption[$P$-decorated graph with a non-realisable automorphism]{The $P$-decorated graph $\mathscr{G}^{\mu,\tau}$ induces the combinatorial admissible cover ${\Theta_{\mathscr{G}}^{\mu, \tau}: \widetilde{\mathscr{G}}\rightarrow \mathscr{G}}$. The automorphism of $\Theta_{\mathscr{G}}^{\mu, \tau}$ given by reflection in the vertical is not induced by a liftable homeomorphism.}
\label{fig:non_realisable_automorphism_for_P_decorated_graph}
\end{figure}
\end{remark}

\subsection{Tropical source and target maps}\label{subsec:tropical_source_and_target_maps}
We conclude the section by defining \textit{tropical} target and source maps from the tropical Hurwitz space to the moduli space of tropical curves. Throughout, let $\mathcal{H}(P)$ be the Hurwitz space with defining portrait $P$. Assume that the source genus $h$ and the source marks $A$ satisfy $2 - 2h - |A| < 0$, so that the tropical source map is well defined.

\begin{definition}\label{def:tropical_target_map}
The \textit{tropical target map} $\pi_{\op{tgt}}^{\op{trop}}: \overline{\mathcal{H}}(P)^{\op{trop}} \rightarrow \overline{\mathcal{M}}_{g,B}^{\op{trop}}$ is defined on cones as 
\begin{align*}
\overline{\sigma}_{\mathscr{G}^{\mu, \tau}} &\longrightarrow \overline{\sigma}_{\mathscr{G}^{\op{stab}}}\\
(x_e)_{e \in \op{VE}(\mathscr{G})} &\longmapsto (L(e) \, x_e)_{e \in \op{E}(\mathscr{G}^{\op{stab}})},
\end{align*}
where $L(e)$ is the least common multiple of the expansion factors on edges mapping under $\Theta_{\mathscr{G}}^{\mu, \tau}$ to $e$.
\end{definition}

Note that every nontrivial automorphism in $H_{\mathscr{G}^{\mu, \tau}}$ induces a nontrivial automorphism of $\overline{\sigma}_{\mathscr{G}^{\op{stab}}}$. It follows that $\pi_{\op{tgt}}^{\op{trop}}$, viewed as a morphism of cone stacks, is representable.

\begin{definition}\label{def:tropical_source_map}
The \textit{tropical source map} $\pi_{\op{src}}^{\op{trop}}: \overline{\mathcal{H}}(P)^{\op{trop}} \rightarrow \overline{\mathcal{M}}_{h,A}^{\op{trop}}$ is defined on cones as 
\begin{align*}
\overline{\sigma}_{\mathscr{G}^{\mu, \tau}} &\longrightarrow \overline{\sigma}_{\mathscr{G}'}\\
(x_e)_{e \in \op{VE}(\mathscr{G})} &\longmapsto (y_{e'})_{e' \in \op{E}(\mathscr{G}')},
\end{align*}
where $\mathscr{G}' \in \op{Stab}_{h,A}$ is the stabilisation of the source graph of $\Theta_{\mathscr{G}}^{\mu, \tau}:  \widetilde{\mathscr{G}} \rightarrow \mathscr{G}$ (after deleting any unmarked legs), and $y_{e'}$ is defined as follows: recall that the metrisation $(L(e)\, x_e)_{e \in \op{VE}(\mathscr{G})}$ induces a metrisation on $\widetilde{\mathscr{G}}$ (\Cref{subsubsec:moduli_space_of_tropical_admissible_covers}), and that an edge $e'$ of the stabilisation $\mathscr{G}'$ can be viewed as a path of edges of $\widetilde{\mathscr{G}}$ (\Cref{def:stabilisation_of_graph}). We set $y_{e'}$ to be the length of this path.
\end{definition}

We have defined these tropical target and source maps precisely so they factor through the tropical target and source maps $\pi_{\op{tgt, CMR}}^{\op{trop}}$, $\pi_{\op{src, CMR}}^{\op{trop}}$ defined on the moduli space of tropical admissible covers $\overline{\mathcal{H}}(P)^{\op{trop}}_{\op{CMR}}$ \cite[Section 5]{cavalieri2016tropicalizing} as 
$$\pi_{\op{tgt}}^{\op{trop}} = \pi_{\op{tgt, CMR}}^{\op{trop}} \circ \op{forget}: \overline{\mathcal{H}}(P)^{\op{trop}} \longrightarrow \overline{\mathcal{M}}_{g,B}^{\op{trop}}$$
and
$$\pi_{\op{src}}^{\op{trop}} = \pi_{\op{src, CMR}}^{\op{trop}} \circ \op{forget}: \overline{\mathcal{H}}(P)^{\op{trop}} \longrightarrow \overline{\mathcal{M}}_{h,A}^{\op{trop}}.$$

\newpage 
\bibliographystyle{amsalpha}
\bibliography{{../../references}}

\providecommand{\bysame}{\leavevmode\hbox to3em{\hrulefill}\thinspace}
\providecommand{\MR}{\relax\ifhmode\unskip\space\fi MR }
\providecommand{\MRhref}[2]{%
  \href{http://www.ams.org/mathscinet-getitem?mr=#1}{#2}
}
\providecommand{\href}[2]{#2}
\begin{thebibliography}{KKMSD06}

\bibitem[ACP15]{abramovich2015tropicalization}
Dan Abramovich, Lucia Caporaso, and Sam Payne, \emph{The tropicalization of the
  moduli space of curves}, Ann. Sci. {\'E}c. Norm. Sup{\'e}r. (4) \textbf{48}
  (2015), no.~4, 765--809.

\bibitem[ACV03]{abramovich2003twisted}
Dan Abramovich, Alessio Corti, and Angelo Vistoli, \emph{Twisted bundles and
  admissible covers}, Communications in Algebra \textbf{31} (2003), no.~8,
  3547--3618.

\bibitem[BBM11]{bertrand2011tropical}
Beno{\^\i}t Bertrand, Erwan Brugall{\'e}, and Grigory Mikhalkin, \emph{Tropical
  open {H}urwitz numbers}, Rendiconti del Seminario Matematico della
  Universit{\`a} di Padova \textbf{125} (2011), 157--171.

\bibitem[BCK24]{brandt2024weight}
Madeline Brandt, Melody Chan, and Siddarth Kannan, \emph{On the weight zero
  compactly supported cohomology of {${\mathcal{H}}_{g,n}$}}, Forum of
  Mathematics, Sigma \textbf{12} (2024), e67.

\bibitem[Ber74]{bers1974spaces}
Lipman Bers, \emph{Spaces of degenerating {R}iemann surfaces}, Discontinuous
  groups and Riemann surfaces (Proc. Conf., Univ. Maryland, College Park, Md.,
  1973), 1974, pp.~43--55.

\bibitem[Cap14]{caporaso2014gonality}
Lucia Caporaso, \emph{Gonality of algebraic curves and graphs}, Algebraic and
  Complex Geometry: In Honour of Klaus Hulek's 60th Birthday, Springer, 2014,
  pp.~77--108.

\bibitem[CGP21]{chan2021tropical}
Melody Chan, S{\o}ren Galatius, and Sam Payne, \emph{Tropical curves, graph
  complexes, and top weight cohomology of $\mathcal{M}_g$}, Journal of the
  American Mathematical Society \textbf{34} (2021), no.~2, 565--594.

\bibitem[CJM10]{cavalieri2010tropical}
Renzo Cavalieri, Paul Johnson, and Hannah Markwig, \emph{Tropical {H}urwitz
  numbers}, Journal of Algebraic Combinatorics \textbf{32} (2010), no.~2,
  241--265.

\bibitem[CM16]{cavalieri2016}
Renzo Cavalieri and Eric Miles, \emph{{R}iemann {S}urfaces and {A}lgebraic
  {C}urves: {A} {F}irst {C}ourse in {H}urwitz {T}heory}, London Mathematical
  Society Student Texts, Cambridge University Press, 2016.

\bibitem[CMR16]{cavalieri2016tropicalizing}
Renzo Cavalieri, Hannah Markwig, and Dhruv Ranganathan, \emph{Tropicalizing the
  space of admissible covers}, Mathematische Annalen \textbf{364} (2016),
  1275--1313.

\bibitem[DM69]{deligne1969irreducibility}
Pierre Deligne and David Mumford, \emph{The irreducibility of the space of
  curves of given genus}, Publications Math{\'e}matiques de l'IHES \textbf{36}
  (1969), 75--109.

\bibitem[DP19]{disarlo2019geometry}
Valentina Disarlo and Hugo Parlier, \emph{The geometry of flip graphs and
  mapping class groups}, Transactions of the American Mathematical Society
  \textbf{372} (2019), no.~6, 3809--3844.

\bibitem[EKS84]{edmonds1984}
Allan~L. Edmonds, Ravi~S. Kulkarni, and Robert~E. Stong, \emph{{R}ealizability
  of {B}ranched {C}overings of {S}urfaces}, Transactions of the American
  Mathematical Society \textbf{282} (1984), no.~2, 773--790.

\bibitem[ELSV01]{ekedahl2001hurwitz}
Torsten {Ekedahl}, Sergei {Lando}, Michael {Shapiro}, and Alek {Vainshtein},
  \emph{{Hurwitz numbers and intersections on moduli spaces of curves}},
  Inventiones Mathematicae \textbf{146} (2001), no.~2, 297--327.

\bibitem[EVW16]{ellenberg2016homological}
Jordan~S Ellenberg, Akshay Venkatesh, and Craig Westerland, \emph{{H}omological
  stability for {H}urwitz spaces and the {C}ohen-{L}enstra conjecture over
  function fields}, Annals of Mathematics (2016), 729--786.

\bibitem[FM12]{farb2012primer}
Benson Farb and Dan Margalit, \emph{{A} {P}rimer on {M}apping {C}lass
  {G}roups}, Princeton University Press, Princeton, 2012.

\bibitem[Fri77]{fried1977fields}
Mike Fried, \emph{Fields of definition of function fields and {H}urwitz
  families—groups as {G}alois groups}, Communications in Algebra \textbf{5}
  (1977), no.~1, 17--82.

\bibitem[Ful69]{fulton69}
William Fulton, \emph{{H}urwitz {S}chemes and {I}rreducibility of {M}oduli of
  {A}lgebraic {C}urves}, Annals of Mathematics \textbf{90} (1969), no.~3,
  542--575.

\bibitem[FV91]{fried1991inverse}
Michael~D Fried and Helmut V{\"o}lklein, \emph{The inverse {G}alois problem and
  rational points on moduli spaces}, Mathematische Annalen \textbf{290} (1991),
  no.~1, 771--800.

\bibitem[Gly25]{glynn2025boundary}
Darragh Glynn, \emph{Boundary stratifications of {H}urwitz spaces}, arXiv
  preprint arXiv:2503.05688 (2025).

\bibitem[Hat91]{hatcher1991triangulations}
Allen Hatcher, \emph{On triangulations of surfaces}, Topology and its
  Applications \textbf{40} (1991), no.~2, 189--194.

\bibitem[HK14]{hubbard2014analytic}
John~H. Hubbard and Sarah Koch, \emph{An analytic construction of the
  {D}eligne-{M}umford compactification of the moduli space of curves}, Journal
  of Differential Geometry \textbf{98} (2014), no.~2, 261--313.

\bibitem[HM82]{harris1982kodaira}
Joe Harris and David Mumford, \emph{On the {K}odaira {D}imension of the
  {M}oduli {S}pace of {C}urves}, Inventiones mathematicae \textbf{67} (1982),
  23--86.

\bibitem[Hur91]{hurwitz1891}
Adolf Hurwitz, \emph{Ueber {R}iemann'sche {F}lächen mit gegebenen
  {V}erzweigungspunkten}, Mathematische Annalen \textbf{39} (1891), 1--61
  (ger).

\bibitem[HV10]{hinich2010augmented}
Vladimir Hinich and Arkady Vaintrob, \emph{{A}ugmented {T}eichm{\"u}ller spaces
  and orbifolds}, Selecta Mathematica \textbf{16} (2010), no.~3, 533--629.

\bibitem[HZ86]{harer1986euler}
John Harer and Don Zagier, \emph{The {E}uler characteristic of the moduli space
  of curves}, Inventiones mathematicae \textbf{85} (1986), 457--485.

\bibitem[KKMSD06]{kempf2006toroidal}
George Kempf, Finn Knudsen, David Mumford, and Bernard Saint-Donat,
  \emph{Toroidal embeddings 1}, Springer, 2006.

\bibitem[Koc13]{koch2013}
Sarah Koch, \emph{{T}eichmüller theory and critically finite endomorphisms},
  Advances in Mathematics \textbf{248} (2013), 573--617.

\bibitem[Kon92]{kontsevich1992intersection}
Maxim Kontsevich, \emph{{I}ntersection theory on the moduli space of curves and
  the matrix {A}iry function}, Communications in mathematical physics
  \textbf{147} (1992), no.~1, 1--23.

\bibitem[LL25]{landesman2025homological}
Aaron Landesman and Ishan Levy, \emph{Homological stability for {H}urwitz
  spaces and applications}, arXiv preprint arXiv:2503.03861 (2025).

\bibitem[LUZ24]{len2024abelian}
Yoav Len, Martin Ulirsch, and Dmitry Zakharov, \emph{Abelian tropical covers},
  Mathematical Proceedings of the Cambridge Philosophical Society \textbf{176}
  (2024), no.~2, 395–416.

\bibitem[LZ03]{lando2003graphs}
Sergei~K Lando and Alexander~K Zvonkin, \emph{Graphs on surfaces and their
  applications}, vol. 141, Springer Science \& Business Media, 2003.

\bibitem[Mat91]{matzat1991zopfe}
B.H. Matzat, \emph{{Z}öpfe und {G}aloissche {G}ruppen}, Journal für die reine
  und angewandte Mathematik \textbf{1991} (1991), no.~420, 99--160.

\bibitem[MS15]{maclagan2015}
Diane Maclagan and Bernd Sturmfels, \emph{Introduction to {T}ropical
  {G}eometry}, Graduate Studies in Mathematics, American Mathematical Society,
  2015.

\bibitem[OP09]{okounkov2009gromov}
Andrei Okounkov and Rahul Pandharipande, \emph{{G}romov-{W}itten theory,
  {H}urwitz numbers, and matrix models}, I, Proc. Symposia Pure Math, vol.~80,
  2009, pp.~325--414.

\bibitem[Pak09]{pakovich2009}
Fedor Pakovich, \emph{{S}olution of the {H}urwitz problem for {L}aurent
  polynomials}, Journal of Knot Theory and Its Ramifications \textbf{18}
  (2009), no.~02, 271--302.

\bibitem[Pen87]{penner1987decorated}
Robert~C Penner, \emph{The decorated {T}eichm{\"u}ller space of punctured
  surfaces}, Communications in Mathematical Physics \textbf{113} (1987), no.~2,
  299--339.

\bibitem[Ram17]{ramadas2017}
Rohini Ramadas, \emph{{D}ynamics on the {M}oduli {S}pace of {P}ointed
  {R}ational {C}urves}, Ph.D. thesis, 2017.

\bibitem[Ram24]{ramadas2024moduli}
Rohini Ramadas, \emph{Moduli spaces of quadratic maps: arithmetic and
  geometry}, International Mathematics Research Notices \textbf{2024} (2024),
  no.~15, 11364--11370.

\bibitem[Sev21]{severi1921}
Francesco Severi, \emph{Die algebraischen {F}unktionen als analytische
  {F}unktionen. {R}iemannsche {F}l{\"a}chen}, Vorlesungen {\"u}ber
  {A}lgebraische {G}eometrie: {G}eometrie auf einer {K}urve {R}iemannsche
  {F}l{\"a}chen {A}belsche {I}ntegrale, Springer, 1921, pp.~197--236.

\bibitem[Thu07]{thuillier2007geometrie}
Amaury Thuillier, \emph{{G}{\'e}om{\'e}trie toro{\"\i}dale et g{\'e}om{\'e}trie
  analytique non archim{\'e}dienne. {A}pplication au type d’homotopie de
  certains sch{\'e}mas formels}, Manuscripta Mathematica \textbf{123} (2007),
  no.~4, 381--451.

\end{thebibliography}
\end{document}